\documentclass[reqno,colorlinks=true,citecolor=magenta,linkcolor=blue]{amsart}
\usepackage{graphicx} 

\usepackage{hyperref,times,titletoc} 
\usepackage{mathrsfs,amsmath}
\usepackage[numbers,compress,sort]{natbib}
\usepackage{amssymb,extarrows}
\usepackage{enumerate}
\usepackage[T1]{fontenc}   

\newtheorem{thm}{Theorem}[section]
\newtheorem{prop}[thm]{Proposition}
\newtheorem{cor}[thm]{Corollary}
\newtheorem{lem}[thm]{Lemma}

\theoremstyle{definition}
\newtheorem{defn}[thm]{Definition}
\newtheorem{rem}[thm]{Remark}
  
\newcommand{\be}{\begin{equation}\begin{aligned}}
\newcommand{\ee}{\end{aligned}\end{equation}}
\newcommand{\ben}{\begin{equation}\nonumber\begin{aligned}}

 \newcommand{\R}{\mathbb{R}}

\newcommand{\E}{\mathbb{E}}

\newcommand{\Z}{\mathbb{Z}}

\renewcommand{\leq}{\leqslant}
\renewcommand{\geq}{\geqslant}

\usepackage[mathlines]{lineno}

\title[MCKEAN-VLASOV STOCHASTIC DELAY LATTICE SYSTEMS]
{PULLBACK MEASURE ATTRACTORS AND LIMITING BEHAVIORS OF MCKEAN-VLASOV STOCHASTIC  LATTICE SYSTEMS WITH INFINITE DELAY} 

\author{}
\date{September 29, 2026}


\begin{document}

 \maketitle
 
\centerline{\scshape Wei Liu, Dingshi Li, Tianhao Zeng \footnote{Corresponding author:
zengtianhao123@swjtu.edu.cn (T. Zeng).}}
\smallskip
{\footnotesize 
 \centerline{School of Mathematics, Southwest Jiaotong University,}
 \centerline{ Chengdu, 610031, P. R. China}}
 \medskip

\begin{abstract} 
This paper investigates pullback measure attractors for non-autonomous McKean--Vlasov stochastic lattice systems with infinite delay. We first establish the well-posedness of solutions and then prove the existence of a unique pullback measure attractor in the space of probability measures on \(\mathcal C_r\). The key point is to derive suitable uniform estimates for solution segments with infinite memory, including tail estimates and tightness arguments in the weighted history space. We further obtain the singleton property and exponential mixing of invariant measures in the autonomous case. Finally, we prove the upper semicontinuity of pullback measure attractors under small perturbations.

\end{abstract}

\numberwithin{equation}{section}
\newtheorem{theorem}{Theorem}[section]
\newtheorem{main}{Main Theorem}
\newtheorem{lemma}[theorem]{Lemma}
\newtheorem{proposition}[theorem]{Proposition}
\newtheorem{corollary}[theorem]{Corollary}

\theoremstyle{definition}
\newtheorem{definition}[theorem]{Definition}

\newtheorem{assumption}{Assumption}
\newtheorem{example}[theorem]{Example}

\theoremstyle{remark}
\newtheorem{remark}[theorem]{Remark}

\setcounter{tocdepth}{2}
\tableofcontents

\section{Introduction}
\setcounter{equation}{0}

We study pullback measure attractors for a non-autonomous
McKean--Vlasov stochastic lattice system with infinite delay. The
evolution on the integer lattice $\mathbb{Z}$ is governed by
\be
\begin{aligned} \label{eu1}
du_i(t)
&-\vartheta\bigl(u_{i-1}(t)-2u_i(t)+u_{i+1}(t)\bigr)dt
+\lambda u_i(t)dt\\
&=
f_i\bigl(t,u_i(t),\mathcal L_{u_i(t)}\bigr) dt
+
F_i\bigl(t,u_{i,t},\mathcal L_{u_i(t)}\bigr) dt
+
g_i(t)dt\\
&\quad
+\sigma_i\bigl(t,u_i(t),u_{i,t},\mathcal L_{u_i(t)}\bigr)dW_i(t),
\qquad t>\tau,\quad i\in\mathbb Z,
\end{aligned}
\ee
with initial history
\be
(u_i)_\tau(s) = \zeta_i(s), \quad \forall s\in(-\infty,0],  \label{eu2}
\ee
where $u=(u_i)_{i\in\mathbb{Z}}$ is the unknown lattice process and
$\zeta=(\zeta_i)_{i\in\mathbb{Z}}$ is a given initial history. The parameters $\vartheta$ and $\lambda$ are positive. For $s\in(-\infty,0]$, we set $u_{i,t}(s)=u_i(t+s)$, so that $u_{i,t}$ denotes the history segment of the $i$th component at time $t$. We write $\mathcal{L}_{u_i(t)}$ for the law of $u_i(t)$. The nonlinear part of the drift is split into $f_i$, which depends on the current state and its law, and $F_i$, which depends on the history segment and the law of the current state. The function $\sigma_i$ is the nonlinear diffusion coefficient, and $g(t)=(g_i(t))_{i\in\mathbb{Z}}$ is a given time-dependent forcing. The processes $(W_i)_{i\in\mathbb{Z}}$ are independent standard two-sided real-valued Wiener processes on a complete filtered probability space
$(\Omega,\mathcal{F},\{\mathcal{F}_t\}_{t\in\mathbb{R}},\mathbb{P})$.

Lattice models are used to study problems such as pattern formation,
the propagation of nerve pulses, and the dynamics of electrical
circuits. These applications in physics, biology, and engineering have
motivated extensive work on solutions and their long-time behavior,
both for deterministic lattice systems
\cite{BC,BCC,BLW2001,BP,CMS,GK,LHLZ,W2006,XZ} and for stochastic lattice
systems \cite{BLL,BLW2014,CMV2012,HSZ,W2019,WLX,WZ}.

In models of memory and animal growth, past states may affect the
current evolution. Delay terms account for this dependence in lattice
systems. Results on solutions and long-time dynamics for deterministic
lattice systems with delay can be found in \cite{CMV2014,CZZ,HK,WB}.
For the corresponding stochastic systems, see \cite{WLW,YLJ,ZZ2017,ZH,ZW}.

The evolution of probability laws is another aspect of stochastic
lattice dynamics, including the case of systems with delay. The
existence, ergodicity, and mixing of invariant measures have been
studied in \cite{CW2023,CYZ2024-2,CYZ2025,LWW2021,LWW2022,WYW}.
Large deviation principles for these systems have also been
investigated in \cite{CYZ2024-1,W2024}.

In a McKean--Vlasov stochastic differential equation (MVSDE), the
coefficients depend on both the state of the solution and its
probability law. These equations were introduced in \cite{M1966,V}
and arise naturally in the study of interacting particle systems
\cite{BH,DV,FG,S}. The transition probabilities generally depend on
the initial law through its subsequent evolution. This dependence
limits the direct use of the usual Markov semigroup methods on the
state space \cite{W2018}.

The solution theory for MVSDEs includes existence results
\cite{AD,FHSY,GHL,HDS,RZ,W2018} and Bismut formulas \cite{B,RW}.
Averaging principles and large deviation results have been obtained
in \cite{LWX,RSX} and \cite{CW,HLL,LSZZ}, respectively. In finite
dimensions, the long-time theory includes results on the existence
and ergodicity of invariant measures \cite{BSY,HW,HWW,LMW,W2023-1,W2023-2,Z}
and on periodic measures \cite{RSW}. For MVSDEs with delay, existence
and uniqueness of solutions have been studied in both finite- and
infinite-dimensional state spaces \cite{H,HRW}.

For McKean--Vlasov stochastic lattice systems with finite delay, the
analysis in \cite{SSL} uses the history space $C([-r,0];\ell^2)$ to
construct pullback measure attractors. Some applications require
memory extending arbitrarily far into the past. Following the
treatment of infinite delay in \cite{LLZ,LW}, we work in the weighted
history space $\mathcal{C}_r$, whose elements are defined on
$(-\infty,0]$. The unbounded history interval introduces an additional
difficulty in proving compactness. In particular, we need estimates on
the remote past of solution segments and must adapt the arguments for
pullback absorption and pullback asymptotic compactness.

The notion of a measure attractor originated in the study of the
stochastic Navier--Stokes equations \cite{S1991}. Subsequent work
established existence results for measure attractors of stochastic
differential equations \cite{M1992,S1997}. Pullback measure
attractors for non-autonomous stochastic differential equations were
introduced in \cite{LW2024}. Further results on their existence can
be found in \cite{CWZ25,LKL25,MLL24,MLZ,SSL,SSLW}.

Our first objective is to prove the existence and uniqueness of the
pullback measure attractor for \eqref{eu1}. By weak uniqueness, the
initial law determines the law of the solution segment at each later
time. This yields the two-parameter family of operators $P^*_{\tau,t}$
defined in \eqref{P1}, whose composition property gives a non-autonomous
dynamical system on $\mathcal{P}_4(\mathcal{C}_r)$. A key step is to
prove continuity in the weak topology on sets of initial laws with
uniformly bounded fourth moments. On such sets, the Skorokhod
representation theorem and the Vitali convergence theorem allow us
to pass from weak convergence to convergence in the $2$-Wasserstein
distance. The estimate in Lemma \ref{lem2} then yields weak continuity
of the evolution operators for fixed times, as shown in
Corollary \ref{cor1}.

Under further assumptions, we show that each section of the pullback
measure attractor is a singleton. In the autonomous case of
\eqref{eu1}, this gives a unique invariant measure in
$\mathcal{P}_4(\mathcal{C}_r)$. For every initial law in
$\mathcal{P}_2(\mathcal{C}_r)$, the laws of the solution segments
converge to this measure exponentially in the $2$-Wasserstein distance.

Our second objective is to study the behavior of pullback measure
attractors as the distribution dependence of the coefficients vanishes.
We consider a family of systems of the form \eqref{eu1}, parametrized
by $\epsilon\in(0,1)$, with equations given by
\be
\begin{aligned} \label{eu5}
&d u_i^\epsilon(t) - \vartheta(u_{i-1}^\epsilon(t) - 2u_i^\epsilon(t) + u_{i+1}^\epsilon(t)) dt + \lambda u_i^\epsilon(t) dt \\
=& \bigl(f_i^\epsilon(t, u_i^\epsilon(t), \mathcal{L}_{u_i^\epsilon(t)}) + F_i^\epsilon(t,  u_{i,t}^\epsilon, \mathcal{L}_{u_i^\epsilon(t)}) + g_i(t)\bigr) dt \\
&+ \sigma_i^\epsilon(t, u_i^\epsilon(t), u_{i,t}^\epsilon, \mathcal{L}_{u_i^\epsilon(t)}) dW_i(t), \quad t>\tau.
\end{aligned}
\ee
Under suitable assumptions, we prove upper semicontinuity as
$\epsilon \rightarrow 0$ in the following sense. At each fixed time, the Hausdorff
semi-distance from the pullback measure attractor of \eqref{eu5} to
that of the limiting system tends to zero as $\epsilon\to0^+$. The
limiting system is the distribution-independent stochastic lattice
system with infinite delay given by
\be
\begin{aligned} \label{eu6}
&d u_i(t) - \vartheta(u_{i-1}(t) - 2u_i(t) + u_{i+1}(t)) dt + \lambda u_i(t) dt \\
&= \bigl(f_i(t, u_i(t) ) + F_i(t, u_{i,t}) + g_i(t)\bigr) dt + \sigma_i(t, u_i(t), u_{i,t}) dW_i(t), \quad t>\tau.
\end{aligned}
\ee

Section 2 recalls the basic concepts and states the assumptions.
Section 3 establishes well-posedness for \eqref{eu1}--\eqref{eu2}.
The uniform estimates in Section 4, including the tail estimates, are
used in Section 5 to prove the existence and uniqueness of the
pullback measure attractor. Section 6 establishes the singleton
property under further assumptions and proves exponential mixing in
the autonomous case. Section 7 proves upper semicontinuity of the
pullback measure attractors for \eqref{eu5} as $\epsilon\to0^+$.

Throughout the paper, $\|\cdot\|$ and $(\cdot,\cdot)$ denote the norm
and inner product on $\ell^2$, respectively. The norm on $\ell^p$ is
denoted by $\|\cdot\|_p$.

\section{Preliminaries}
\setcounter{equation}{0}

We first specify the history space and the metric on probability measures used for  pullback attraction. We then state the hypotheses on the coefficients of \eqref{eu1} and write  \eqref{eu1}--\eqref{eu2} as an evolution equation in $\ell^2$.

We use the sequence space
\[
\ell^{ 2}  = \left\{ {u = \left\{ {u_i } \right\}_{i \in \mathbb Z} | u_i\in \mathbb R, \sum\limits_{i \in \mathbb Z}
 {\left| {u_i } \right|^2  < \infty } } \right\}
\]
equipped with the inner product and norm
\[
\left( {u,v} \right) = \sum\limits_{i \in \mathbb Z} {u_i  {v_i } } ,\quad
\left\| u \right\|^2  = \left( {u,u} \right),\quad u,v \in \ell^2 .
\]

Write $C((-\infty, 0]; \ell^2)$ for the space of continuous functions from $(-\infty, 0]$ into $\ell^2$. For $r>0$,  define
\[
\mathcal C_r  = \left\{ {\varphi  \in C{(\left( { - \infty ,0} \right];\ell^2) } :\exists \mathop
{\lim }\limits_{s \to  - \infty } e^{r s} \varphi \left( s \right) \in \ell^2} \right\}
\]
which is Polish under the norm
\[
\left\| \varphi  \right\|_r : = \mathop {\sup }\limits_{s \in \left( { - \infty ,0}
 \right]} e^{r s} \left\| {\varphi \left( s \right)} \right\|.
\]
The corresponding scalar history space is
\[
 C_r  = \left\{ {\varphi  \in C{(\left( { - \infty ,0} \right];\R) } :\exists \mathop
{\lim }\limits_{s \to  - \infty } e^{r s} \varphi \left( s \right) \in \R} \right\}.
\]

Let $\mathcal M_0$ consist of the probability measures on $(-\infty, 0]$, so that $\int_{ - \infty }^0 {\nu \left( {d\theta } \right)}  = 1$ for each $\nu\in \mathcal M_0$. For $\varkappa > 0$, define the exponential-moment subclass $\mathcal M_\varkappa$ by
\[
{\mathcal M_\varkappa }: = \left\{ {\nu  \in {\mathcal M_0}|{\nu ^{\left( \varkappa   \right)}}: = \int_{ - \infty }^0
 {{e^{ - \varkappa  \theta }}\nu \left( {d\theta } \right)}  < \infty } \right\}.
\]

For example, take $\beta>0$ and $\nu(d\theta) = \beta e^{\beta\theta} d \theta $. For $\varkappa<\beta$, we
have 
\[
{\nu ^{\left( \varkappa  \right)}}: = \beta \int_{ - \infty }^0 {{e^{ - \varkappa \theta }}{e^{\beta \theta }}d\theta }  = \frac{\beta }{{\beta  - \varkappa }} < \infty ,
\] 
and hence $\nu \in \mathcal M_\varkappa$ for any $\varkappa<\beta$.

Consider a separable Banach space $X$ with norm $\|\cdot\|_X$, and write $\mathcal{B}(X)$ for its Borel $\sigma$-algebra. Let $C_b(X)$ consist of the bounded continuous functions $\xi: X \to \mathbb{R}$. For the bounded Lipschitz functions $\xi: X \to \mathbb{R}$, we use the space $L_b(X)$ with norm $\|\cdot\|_{L_b(X)}$ given by
\ben
\|\xi\|_{L_b(X)} = \sup_{x\in X} |\xi(x)| + \sup_{x_1,x_2\in X,\,x_1\neq x_2} \frac{|\xi(x_1)-\xi(x_2)|}{\|x_1-x_2\|_X}.
\ee

Write $\mathcal{P}(X)$ for the space of probability measures on $(X,\mathcal{B}(X))$. For $\mu,\mu_n \in \mathcal{P}(X)$, weak convergence of $\{\mu_n\}_{n=1}^\infty$ to $\mu$ means that, for each $\xi\in C_b(X)$, $\int_X \xi(x)\mu_n(dx) \to \int_X \xi(x)\mu(dx)$. The metric below induces the weak topology on $\mathcal{P}(X)$:
\ben
d_{\mathcal{P}(X)}(\mu_1,\mu_2) = \sup_{\xi\in L_b(X),\ \|\xi\|_{L_b}\leq 1} \left|\int_X \xi d\mu_1 - \int_X \xi d\mu_2\right|, \quad \forall \mu_1,\mu_2\in\mathcal{P}(X).
\ee

The metric space $(\mathcal{P}(X),d_{\mathcal{P}(X)})$ is Polish. Convergence of $\{\mu_n\}_{n=1}^\infty \subseteq \mathcal{P}(X)$ to $\mu$ in $(\mathcal{P}(X),d_{\mathcal{P}(X)})$ is equivalent to weak convergence of $\{\mu_n\}_{n=1}^\infty$ to $\mu$. For $p\geq 1$, let $(\mathcal{P}_p(X),\mathbb{W}_p^X)$ denote the Polish space defined by
\ben
\mathcal{P}_p(X) = \left\{ \mu\in\mathcal{P}(X):\ \mu(\|\cdot\|_X^p):= \int_X \|x\|_X^p \mu(dx) < \infty \right\}
\ee
and
\ben
\mathbb{W}_p^X(\mu,\nu) = \inf_{\pi\in\Pi(\mu,\nu)} \left( \int_{X\times X} \|x-y\|_X^p \pi(dx,dy) \right)^{\frac{1}{p}}, \quad \forall \mu,\nu\in\mathcal{P}_p(X),
\ee
where $\Pi(\mu,\nu)$ is the collection of couplings of $\mu$ and $\nu$. The metric $\mathbb{W}_p^X$ is called the Wasserstein distance.

For $r>0$,  denote
\ben
B_{\mathcal{P}_p(X)}(r) = \left\{ \mu\in\mathcal{P}_p(X):\ \left( \int_X \|x\|_X^p \mu(dx) \right)^{\frac{1}{p}} \leq r \right\}.
\ee
We call $S\subseteq\mathcal{P}_p(X)$ bounded when $S\subseteq B_{\mathcal{P}_p(X)}(r)$ for some $r>0$. For $S$ bounded in $\mathcal{P}_p(X)$, set
\[
\|S\|_{\mathcal{P}_p(X)} = \sup_{\mu\in S} \left( \int_X \|x\|_X^p \mu(dx) \right)^{\frac{1}{p}}.
\]

The  space $(\mathcal{P}_p(X),\mathbb{W}_p^X)$ is Polish, while $(\mathcal{P}_p(X),d_{\mathcal{P}(X)})$ is not complete. For each $r>0$, however, $B_{\mathcal{P}_p(X)}(r)$ is closed in $\mathcal{P}(X)$ relative to $d_{\mathcal{P}(X)}$. It follows that $(B_{\mathcal{P}_p(X)}(r),d_{\mathcal{P}(X)})$ is complete for all $r>0$.

Next, we recall the definition of non-autonomous dynamical systems in the metric space $(\mathcal{P}_p(X),d_{\mathcal{P}(X)})$ along with some related concepts.

\begin{defn} \label{def1}
Let $\Phi = \{\Phi(t,\tau):\ t\in\mathbb{R}^+,\ \tau\in\mathbb{R}\}$ be a family of maps from $(\mathcal{P}_p(X),d_{\mathcal{P}(X)})$ into $(\mathcal{P}_p(X),d_{\mathcal{P}(X)})$. This family is a non-autonomous dynamical system on $(\mathcal{P}_p(X),d_{\mathcal{P}(X)})$ if $\Phi$ satisfies the identities below for every $\tau\in\mathbb{R}$ and $t,s\in\mathbb{R}^+$:
\begin{enumerate}[(i)]
\item $\Phi(0,\tau)=I$, where $I$ is the identity operator on $(\mathcal{P}_p(X),d_{\mathcal{P}(X)})$;
\item $\Phi(t+s,\tau)=\Phi(t,s+\tau)\circ\Phi(s,\tau)$.
\end{enumerate}
\end{defn}

Let $\Phi$ be a non-autonomous dynamical system on $(\mathcal{P}_p(X),d_{\mathcal{P}(X)})$. If for every bounded subset $S\subseteq\mathcal{P}_p(X)$, $\Phi$ is continuous from $(S,d_{\mathcal{P}(X)})$ to $(\mathcal{P}_p(X),d_{\mathcal{P}(X)})$, we say that $\Phi$ is continuous on bounded subsets of $\mathcal{P}_p(X)$.

Consider a collection $\mathcal{D}$ of families of nonempty bounded sets $D(\tau)\subseteq\mathcal{P}_p(X)$ indexed by $\tau\in\mathbb{R}$. Inclusion closure of $\mathcal{D}$ means that, whenever $D=\{D(\tau):\tau\in\mathbb{R}\}\in\mathcal{D}$, every family $\tilde{D}=\{\tilde{D}(\tau):\emptyset\neq\tilde{D}(\tau)\subseteq D(\tau),\ \forall\tau\in\mathbb{R}\}$ belongs to $\mathcal{D}$.

\begin{defn} \label{def2}
A family $K=\{K(\tau):\tau\in\mathbb{R}\}\in\mathcal{D}$ is called a $\mathcal{D}$-pullback absorbing set for $\Phi$ if for each $\tau\in\mathbb{R}$ and $D\in\mathcal{D}$, there exists $T=T(\tau,D)>0$ such that
\[
\Phi(t,\tau-t)D(\tau-t)\subseteq K(\tau),\quad \forall t\ge T.
\]
\end{defn}

\begin{defn} \label{def3}
A non-autonomous dynamical system $\Phi$ defined on $(\mathcal{P}_p(X),d_{\mathcal{P}(X)})$ is said to be $\mathcal{D}$-pullback asymptotically compact if for each $\tau\in\mathbb{R}$, $\{\Phi(t_n,\tau-t_n)\mu_n\}_{n=1}^\infty$ has a convergent subsequence in $\mathcal{P}_p(X)$ whenever $t_n\to\infty$ and $\mu_n\in D(\tau-t_n)$ with $D\in\mathcal{D}$.
\end{defn}

\begin{defn}\label{def4}
A family $\mathcal{A}=\{\mathcal{A}(\tau):\tau\in\mathbb{R}\}\in\mathcal{D}$ is a $\mathcal{D}$-pullback measure attractor for $\Phi$ when it has the following three properties:
\begin{enumerate}[(i)]
\item $\mathcal{A}(\tau)$ is compact in $\mathcal{P}_p(X)$ for each $\tau\in\mathbb{R}$;
\item $\mathcal{A}(\tau)$ is invariant, namely, $\Phi(t,\tau)\mathcal{A}(\tau)=\mathcal{A}(\tau+t)$ for all $\tau\in\mathbb{R}$ and $t\in\mathbb{R}^+$;
\item $\mathcal{A}(\tau)$ attracts every set in $\mathcal{D}$, namely, for each $D=\{D(\tau):\tau\in\mathbb{R}\}\in\mathcal{D}$,
\[
\lim_{t\to\infty} d_{\mathcal{P}_p(X)}(\Phi(t,\tau-t)D(\tau-t),\mathcal{A}(\tau))=0,
\]
where $d_{\mathcal{P}_p(X)}(\cdot,\cdot)$ denotes the Hausdorff semi-metric between any two subsets of $\mathcal{P}_p(X)$.
\end{enumerate}
\end{defn}

The metric structure of $(\mathcal{P}_p(X),d_{\mathcal{P}(X)})$ lets us apply Theorem 2.23 (more specifically Proposition 3.6) and Theorem 2.25 of \cite{W2012}. They give the following existence and uniqueness criterion.

\begin{prop} \label{prop1}
Let $\mathcal{D}$ be an inclusion-closed collection of families of nonempty bounded subsets of $\mathcal{P}_p(X)$, and $\Phi$ be a non-autonomous dynamical system on $(\mathcal{P}_p(X),d_{\mathcal{P}(X)})$. Suppose $\Phi$ is continuous on bounded subsets of $\mathcal{P}_p(X)$. If $\Phi$ has a closed $\mathcal{D}$-pullback absorbing set $K\in\mathcal{D}$ and is $\mathcal{D}$-pullback asymptotically compact in $(\mathcal{P}_p(X),d_{\mathcal{P}(X)})$, then $\Phi$ has a unique $\mathcal{D}$-pullback measure attractor $\mathcal{A}\in\mathcal{D}$ in $(\mathcal{P}_p(X),d_{\mathcal{P}(X)})$.
\end{prop}

From now, throughout this paper, we assume that $\nu \in \mathcal M_{2r}$. For the nonlinear mappings $f_i, F_i, \sigma_i$ and $g_i$ ($i\in\mathbb{Z}$), appearing in equation \eqref{eu1}, we assume that

\noindent\textbf{(H1)}  
For every $i \in \mathbb{Z}, f_i:\mathbb{R}\times\mathbb{R}\times\mathcal{P}_2(\mathbb{R})\to\mathbb{R}$ is continuous. In addition, $f_i(t,0,\delta_0) = 0,$ and the following inequalities hold for $t, u, u_1, u_2\in\mathbb R$ and $\mu, \mu_1,\mu_2 \in \mathcal{P}_2(\mathbb{R})$:
\be \label{f1}
f_i(t,u,\mu)u \le -\lambda_1 |u|^2 + \psi_{1,i}(t)\left(1+|u|^2 + \mathbb{W}_2^{\mathbb{R}}(\mu,\delta_0)^2\right)
\ee
and
\be \label{f2}
\left|f_i(t,u_1,\mu_1) - f_i(t,u_2,\mu_2)\right| \le \psi_{2,i}(t)|u_1-u_2| + \psi_{3,i}(t)\, \mathbb{W}_2^{\mathbb{R}}(\mu_1,\mu_2),
\ee
and
\be \label{f3}
\begin{aligned}
&\bigl(f_i(t,u_1,\mu_1)-f_i(t,u_2,\mu_2)\bigr)(u_1-u_2)
 \le -\lambda_2|u_1-u_2|^2+
\psi_{4,i}(t)\bigl(|u_1-u_2|^2+ \mathbb{W}_2^{\R}(\mu_1,\mu_2)^2\bigr),
\end{aligned}
\ee
where \(\delta_0\) denotes the Dirac measure concentrated at \(0\), $ \lambda_1 >0, \lambda_2 >0,$ and   
\[
\begin{aligned}
&\psi_1(t)= (\psi_{1,i}(t))_{i \in \Z} \in L^\infty(\mathbb{R};\ell^2) \cap L^1_{\mathrm{loc}}(\mathbb{R};\ell^1),  
\psi_2(t)= (\psi_{2,i}(t))_{i \in \Z} \in L^\infty_{\mathrm{loc}}(\mathbb{R};\ell^\infty), \\
&\psi_3(t)= (\psi_{3,i}(t))_{i \in \Z} \in L^\infty_{\mathrm{loc}}(\mathbb{R};\ell^2), \psi_4(t)= (\psi_{4,i}(t))_{i \in \Z} \in L^\infty(\mathbb{R};\ell^1).
\end{aligned}
\]

\noindent\textbf{(H2)}
For every $i \in \mathbb{Z},$ the  map  $ F_i:\mathbb{R}\times C_r \times \mathcal{P}_2(\mathbb{R})\to\mathbb{R}$  is  continuous and  there is a function $L_{F,i} : \mathbb{R} \longrightarrow [0,\infty) $ such that for all $\phi_1, \phi_2 \in C_r$ and $\mu_1, \mu_2 \in \mathcal{P}_2(\mathbb{R})$,
\be \label{F1}
\left|F_i(t,\phi_1,\mu_1) - F_i(t,\phi_2,\mu_2)\right| 
\le L_{F,i}(t) \left[\left(\int_{-\infty}^0 |\phi_1(\theta)-\phi_2(\theta)|^2 \nu(d\theta) \right)^{\frac12} + \mathbb{W}_2^{\mathbb{R}}(\mu_1,\mu_2)\right],
\ee
where $L_F(t) = (L_{F,i}(t))_{i \in \mathbb{Z}} \in L^\infty(\mathbb{R};\ell^2) $.  In addition, we set $F_{0,i}(t):=F_i(t,0,\delta_0)$ and assume  that $F_0(\cdot) := (F_{0,i}(\cdot))_{i \in \mathbb{Z}} \in L^\infty(\mathbb{R};\ell^2) $.

\noindent\textbf{(H3)} 
For every $i \in \Z$, assume the map $\sigma_i:\mathbb{R}\times\mathbb{R}\times C_r \times\mathcal{P}_2(\mathbb{R})\to\mathbb{R}$ is continuous, and there exists a $\chi(\cdot)=(\chi_i(\cdot))_{i\in\mathbb{Z}}\in L^\infty(\mathbb{R},\ell^2)$ such that for any $t,u_1,u_2 \in \mathbb{R},  \phi_1,\phi_2 \in C_r$, $\mu_1, \mu_2 \in \mathcal{P}_2(\mathbb{R})$,
\be \label{s1}
\begin{aligned}
&|\sigma_i(t,u_1,\phi_1,\mu_1)-\sigma_i(t,u_2,\phi_2,\mu_2)| \\
&\le \chi_i(t) \left[|u_1-u_2|+ \left(\int_{-\infty}^0 |\phi_1(\theta)-\phi_2(\theta)|^2 \nu(d\theta) \right)^\frac{1}{2} + \mathbb{W}_2^{\mathbb{R}}(\mu_1,\mu_2) \right]
\end{aligned}
\ee
and
\be \label{k}
\kappa(\cdot)=(\kappa_i(\cdot))_{i\in\mathbb{Z}}:=(\sigma_i(t,0,0,\delta_0))_{i\in\mathbb{Z}}\in L^\infty(\mathbb{R},\ell^2).
\ee

\noindent\textbf{(H4) }
$g(\cdot)=(g_i(\cdot))_{i\in\mathbb{Z}}\in L^2_{\text{loc}}(\mathbb{R},\ell^2)$.

The growth estimate in \textbf{(H1)} gives, for $t,u\in\mathbb{R}$ and $\mu\in\mathcal{P}_2(\mathbb{R})$,
\be \label{f4}
|f_i(t,u,\mu)| \le \psi_{2,i}(t)|u| + \psi_{3,i}(t) \mathbb{W}_2^{\mathbb{R}}(\mu,\delta_0).
\ee

The same argument applied to \textbf{(H2)} gives, for $t\in\mathbb R, \phi\in C_r$ and $\mu\in\mathcal P_2(\mathbb R)$,
\be \label{F2}
\begin{aligned}
|F_i(t,\phi,\mu)|
\leq    |F_i(t,0,\delta_0)|  
 +L_{F,i}(t) \left[ \left( \int_{-\infty}^{0}|\phi(\theta)|^2\nu(d\theta) \right)^{\frac{1}{2}} +\mathbb W_2^{\mathbb R}(\mu,\delta_0)
\right].
\end{aligned}
\ee

Moreover, \eqref{s1} and \eqref{k} imply that for $t,u \in \mathbb{R}, \phi \in C_r$ and $\mu\in\mathcal{P}_2(\mathbb{R})$,
\be \label{s2}
|\sigma_i(t,u,\phi,\mu)| \le \chi_i(t) \left[ |u|+ \left(\int_{-\infty}^0 |\phi(\theta)|^2 \nu(d\theta) \right)^\frac{1}{2} 
+ \mathbb{W}_2^{\mathbb{R}}(\mu,\delta_0) \right] + |\kappa_i(t)|.
\ee

Next, we introduce the space
\[
\mathcal{L}^2:=\left\{(\mu_i)_{i\in\mathbb{Z}}:\ \mu_i\in\mathcal{P}_2(\mathbb{R})\text{ for each }i\in\mathbb{Z} \text{ and } \sum_{i\in\mathbb{Z}}\mathbb{W}_2^\mathbb{R}(\mu_i,\delta_0)^2<\infty\right\},
\]
with the metric
\[
\rho(\mu,\varpi):=\left\{\sum_{i\in\mathbb{Z}}\mathbb{W}_2^\mathbb{R}(\mu_i,\varpi_i)^2\right\}^{\frac{1}{2}}
\]
for $\mu=(\mu_i)_{i\in\mathbb{Z}}$, $\varpi=(\varpi_i)_{i\in\mathbb{Z}}\in\mathcal{L}^2$. We have the following.

\begin{lem} \cite{SSL}\label{lem1}
The space $\mathcal{L}^2$ is a complete metric space with the metric
\[
\rho(\mu, \varpi) = \left\{ \sum_{i \in \mathbb{Z}} \mathbb{W}_2^\mathbb{R}(\mu_i, \varpi_i)^2 \right\}^{\frac{1}{2}}, \quad \mu, \varpi \in \mathcal{L}^2.
\]
\end{lem}

As usual, set $\hat{\delta}_0 =(\delta_0)_{i \in \mathbb{Z}} .$  For every $u=(u_i)_{i\in\mathbb{Z}}\in L^2(\Omega,\ell^2)$, we denote $\mathcal{L}_u:=(\mathcal{L}_{u_i})_{i\in\mathbb{Z}}$. Clearly, $\mathcal{L}_u\in\mathcal{L}^2$. Moreover, for any $u=(u_i)_{i\in\mathbb{Z}}$, $v=(v_i)_{i\in\mathbb{Z}}\in L^2(\Omega,\ell^2)$, the following property holds
\be \label{r}
\rho(\mathcal{L}_u,\mathcal{L}_v)^2=\sum_{i\in\mathbb{Z}}\mathbb{W}_2^\mathbb{R}(\mathcal{L}_{u_i},\mathcal{L}_{v_i})^2 
\leq \sum_{i\in\mathbb{Z}}\mathbb{E}(|u_i-v_i|^2)  =\mathbb{E}(\|u-v\|^2).
\ee

To express the lattice system \eqref{eu1}-\eqref{eu2} as a differential equation in $\ell^2$, we define the following linear operators for every $u=(u_i)_{i\in\mathbb{Z}}\in\ell^2$:
\[
(Bu)_i:=u_{i+1}-u_i,\qquad (B^*u)_i:=u_{i-1}-u_i
\]
and
\[
(Au)_i:=-u_{i-1}+2u_i-u_{i+1},\quad \forall i\in\mathbb{Z}.
\]
Note that $A=BB^*=B^*B$ and $(B^*u,v)=(u,Bv)$  for all $u,v\in\ell^2$. Moreover, it can be seen that $A$ is a bounded linear operator from $\ell^2$ to $\ell^2$ with
\be \label{A}
\|Au\|^2 \leq 18\|u\|^2, \quad \forall u \in \ell^2.
\ee

For every $t\in\mathbb{R}, u=(u_i)_{i\in\mathbb{Z}} \in \ell^2, \phi=(\phi_i)_{i\in\mathbb{Z}}\in\mathcal{C}_r$ and $\mu=(\mu_i)_{i\in\mathbb{Z}}\in\mathcal{L}^2$, we denote
\[
f(t,u,\mu)=(f_i(t,u_i,\mu_i))_{i \in \mathbb{Z}},  \quad
F(t,\phi,\mu)=(F_i(t,\phi_i,\mu_i))_{i \in \mathbb{Z}},
\]
and define $\tilde{\sigma}:\mathbb{R}\times\ell^2\times\mathcal{C}_r\times\mathcal{L}^2\to L(\ell^2,\ell^2)$ by
\[
\tilde{\sigma}(t,u,\phi,\mu)w=(\sigma_i(t,u_i,\phi_i,\mu_i)w_i)_{i\in\mathbb{Z}}
\]
for $u=(u_i)_{i\in\mathbb{Z}}, w=(w_i)_{i\in\mathbb{Z}} \in\ell^2$, $\phi=(\phi_i)_{i\in\mathbb{Z}}\in\mathcal{C}_r$ and $\mu=(\mu_i)_{i\in\mathbb{Z}}\in\mathcal{L}^2$.  The vector $e_k \in \ell^2$ has entry $1$ at index $k$ and entry $0$ elsewhere. These vectors form the complete orthogonal basis $\{e_k\}_{k\in\mathbb{Z}}$ of $\ell^2$.

We use $L_2(\ell^2,\ell^2)$ for the Hilbert--Schmidt operators from $\ell^2$ into $\ell^2$, with the norm
\[
\|C\|_{L_2(\ell^2,\ell^2)}:=\left(\sum_{k\in\mathbb{Z}}\|Ce_k\|^2\right)^{\frac{1}{2}},\quad \forall C\in L_2(\ell^2,\ell^2).
\]

For any $t\in \mathbb{R}, u,u_1,u_2 \in \ell^2$ and $\mu,\mu_1,\mu_2 \in \mathcal{L}^2$, by \eqref{f1}-\eqref{f3}, we have 
\be \label{f5}
\begin{aligned}
(f(t,u,\mu),u) \le -\lambda_1 \|u\|^2 + \|\psi_1(t)\|_1 + \|\psi_1(t)\| ( \|u\|^2 + \rho(\mu,\hat{\delta_0})^2).
\end{aligned}
\ee

Moreover,
\be \label{f6}
\begin{aligned}
 \|f(t,u_1,\mu_1)-f(t,u_2,\mu_2)\|^2 
\le  2\|\psi_2(t)\|_{\infty}^2 \|u_1-u_2\|^2 + 2\|\psi_3(t)\|^2 \rho(\mu_1,\mu_2)^2
\end{aligned}
\ee
and
\begin{equation} \label{f7}
\begin{aligned}
&\bigl(f(t, u_1, \mu_1) - f(t, u_2, \mu_2), u_1 - u_2\bigr) 
 \leq -\lambda_2 \|u_1 - u_2\|^2 + \|\psi_4(t)\|_1 \left(\|u_1 - u_2\|^2 + \rho(\mu_1, \mu_2)^2\right).
\end{aligned}
\end{equation}

Using $f_i(t,0,\delta_0)=0$ and \eqref{f4}, we have  
\begin{equation} \label{f8}
\|f(t, u, \mu)\|^2 \leq 2\|\psi_2(t)\|_\infty^2 \|u\|^2 + 2\|\psi_3(t)\|^2 \rho(\mu, \widehat{\delta}_0)^2.
\end{equation}

By \textbf{(H2)}, for any $t \in \R, \phi_1,\phi_2 \in \mathcal{C}_r$ and $\mu_1,\mu_2 \in \mathcal{L}^2$, we obtain
\begin{equation} \label{F3}
\begin{aligned}
&\|F(t, \phi_1, \mu_1) - F(t, \phi_2, \mu_2)\|^2 
 \leq 2\|L_F(t)\|^2 \left( \int_{-\infty}^0\|\phi_1(\theta) - \phi_2(\theta)\|^2 \nu(d\theta)+ \rho(\mu_1, \mu_2)^2\right).
\end{aligned}
\end{equation}
and
\be \label{F4}
\begin{aligned}
\|F(t,\phi,\mu)\|^2 \le 2\|F_0(t)\|^2+ 4\|L_F(t)\|^2 \left(\int_{-\infty}^0 \|\phi(\theta)\|^2\nu(d\theta) + \rho(\mu, \widehat{\delta}_0)^2 \right).
\end{aligned}
\ee

By \textbf{(H3)}, for any $t\in \R, u_1,u_2 \in \ell^2, \phi_1,\phi_2 \in \mathcal{C}_r$ and $\mu_1,\mu_2 \in \mathcal{L}^2$,
\be \label{s3}
\begin{aligned}
&\|\tilde{\sigma}(t,u_1,\phi_1,\mu_1)-\tilde{\sigma}(t,u_2,\phi_2,\mu_2)\|_{L_2(\ell^2,\ell^2)}^2 \\
=& \sum_{k\in\mathbb{Z}} \big\| \big[\tilde{\sigma}(t,u_1,\phi_1,\mu_1)-\tilde{\sigma}(t,u_2,\phi_2,\mu_2)\big]e_k \big\|^2 \\
\le & 3\|\chi(t)\|^2\left( \|u_1-u_2\|^2 + \int_{-\infty}^0 \|\phi_1(\theta)-\phi_2(\theta)\|^2 \nu(d\theta) + \rho(\mu_1,\mu_2)^2 \right).
\end{aligned}
\ee

For all $t\in\mathbb{R}$, $u\in\ell^2 ,\phi\in \mathcal{C}_r$ and $\mu\in\mathcal{L}^2$, using \eqref{s2}, we have that
\be \label{s4}
\begin{aligned}
&\|\tilde{\sigma}(t,u,\phi,\mu)\|_{L_2(\ell^2,\ell^2)}^2
= \sum_{k\in\mathbb{Z}} \|\sigma_k(t,u_k,\phi_k,\mu_k)e_k\|^2 \\
&\le 6\|\chi(t)\|^2\left( \|u\|^2 + \int_{-\infty}^0 \|\phi(\theta)\|^2 \nu(d\theta) + \rho(\mu,\hat{\delta}_0)^2 \right) + 2\|\kappa(t)\|^2.
\end{aligned}
\ee

With the aforementioned preparations, we can reformulate \eqref{eu1}-\eqref{eu2} as follows:
\be
\begin{aligned} \label{eu3}
& du(t) + \vartheta A u(t)dt + \lambda u(t)dt \\
= & \big(f(t,u(t),\mathcal{L}_{u(t)})+ F(t,u_t,\mathcal{L}_{u(t)})+ g(t)\big)dt 
+ \tilde{\sigma}(t,u(t),u_t,\mathcal{L}_{u(t)})dW(t),\quad t>\tau,
\end{aligned}
\ee
with initial condition
\be \label{eu4}
u_\tau(s)=\zeta(s),\quad \forall s\in (-\infty,0],
\ee
where $W$ is a cylindrical $Q$-Wiener process in $\ell^2$, with $Q=I$, on the probability space $(\Omega,\mathcal{F},\mathbb{P})$. Denote the collection of null sets in the completion of $\mathcal{F}$ by $\mathcal{N}$. We use the following normal filtration:
\[
\mathcal{F}_t:=\sigma\{W(u):\tau\leq u\leq t\}\vee\mathcal{N},\quad \forall t\geq\tau.
\]

The segment $u_t$ belongs to $\mathcal{C}_r$. Its value is $u_t(s)=u(t+s)$ when $t+s>\tau$ and $u_t(s)=\zeta(t+s-\tau)$ when $ t+s\leq\tau$. For measures in $\mathcal{P}_p(\mathcal{C}_r)$, we abbreviate the Wasserstein distance $\mathbb{W}_p^{\mathcal{C}_r}(\cdot,\cdot)$ to $\mathbb{W}_p(\cdot,\cdot)$.

We use the following strong-solution formulation of \eqref{eu3}--\eqref{eu4}.

\begin{defn} \label{def5}
Let $\zeta\in L^2(\Omega,\mathcal{C}_r)$ be $\mathcal{F}_\tau$-measurable. A continuous $\ell^2$-valued stochastic process $u(t)$ with $t\in \R$ is  a strong solution of \eqref{eu3} with initial data \eqref{eu4} if $(u_t)_{t\ge\tau}$ is $\mathcal{F}_t$-adapted and $u_\tau = \zeta, u\in L^2(\Omega,C((-\infty,T],\ell^2))$ for every $T>\tau$ and for each $\tau\le t\le T$, $u(t)$ satisfies
\be \label{eu7}
\begin{aligned}
&u(t)+\vartheta\int_\tau^t Au(s)ds+\lambda\int_\tau^t u(s)ds\\
&=\zeta(0)+\int_\tau^t\left[f(s,u(s),\mathcal{L}_{u(s)}) + F(s,u_s,\mathcal{L}_{u(s)}) + g(s)\right]ds \\
&\quad +\int_\tau^t\tilde{\sigma}(s,u(s),u_s,\mathcal{L}_{u(s)})dW(s),\quad \mathbb{P}-\text{a.s.}
\end{aligned}
\ee
\end{defn}

\begin{rem} \label{remark1}
For $\zeta\in L^2(\Omega,\mathcal{C}_r)$, there exists $\mathcal{L}_{\zeta(\cdot)}\in C((-\infty,0],\mathcal{L}^2)$. In fact, for any $\zeta\in L^2(\Omega,\mathcal{C}_r)$, we have $\zeta(t)\in L^2(\Omega,\ell^2)$ for all $t\in(-\infty,0]$. Thus, $\mathcal{L}_{\zeta(t)}\in\mathcal{L}^2$ for every $t\in (-\infty,0]$. Moreover, for any fixed $s\in(-\infty,0]$, we have that $\lim_{t\to s}\|\zeta(t)-\zeta(s)\|^2=0$ for each $\omega\in\Omega$ (Here as $s=0$, $t\to s$ indicates only a unilateral limit). By \eqref{r}, we observe that
\[
\rho(\mathcal{L}_{\zeta(t)},\mathcal{L}_{\zeta(s)})^2\leq\mathbb{E}\|\zeta(t)-\zeta(s)\|^2.
\]
The weighted norm gives $\|\zeta(t)\|^2 \le e^{-2rt}\|\zeta\|_r^2,$ for \(t\le 0\).  For fixed \(s\le 0\) and \(t\in[s-1,0]\) we obtain
\[
\|\zeta(t)-\zeta(s)\|^2
\le 2\|\zeta(t)\|^2+2\|\zeta(s)\|^2
\le 4e^{-2r(s-1)}\|\zeta\|_r^2.
\]
Since \(\mathbb E\|\zeta\|_r^2<\infty\) and \(\zeta\) has continuous
paths, the dominated convergence theorem and the preceding estimate
for \(\rho\) yield
\[
\lim_{t\to s}\rho(\mathcal L_{\zeta(t)},\mathcal L_{\zeta(s)})^2=0.
\]
This proves $\mathcal{L}_{\zeta(\cdot)}\in C((-\infty,0],\mathcal{L}^2)$. Similarly, $\mathcal{L}_{u(\cdot)}\in C((-\infty,T],\mathcal{L}^2)$ when $u\in L^2(\Omega,C((-\infty,T],\ell^2))$.
\end{rem}

For $\zeta\in L^2(\Omega,\mathcal{C}_r)$, we write $\mathcal{L}_\zeta=\zeta_*(\mathbb{P})=\mathbb{P}\circ\zeta^{-1}$ for the law of $\zeta$ on $\mathcal{C}_r$.

The weak solution of system \eqref{eu3} will be understood in the following sense.

\begin{defn} \label{def6}
Fix $\mu_\tau\in\mathcal{P}_2(\mathcal{C}_r)$. A weak solution of \eqref{eu3} with initial law $\mu_\tau$ consists of the pair $(\{\tilde{u}(t)\}_{t\ge\tau},\{\tilde{W}(t)\}_{t\ge\tau})$ on a complete stochastic basis $(\tilde{\Omega},\tilde{\mathcal{F}},\{\tilde{\mathcal{F}}_t\}_{t\ge\tau},\tilde{\mathbb{P}})$ with a normal filtration. Here $\{\tilde{W}(t)\}_{t\ge\tau}$ is a cylindrical $Q$-Wiener process with $Q=I$.  $\{\tilde{u}(t)\}_{t\ge\tau}$ is a $\tilde{\mathcal{F}}_t$-adapted $\ell^2$-valued stochastic process with $\mathcal{L}_{\tilde{u}_\tau}|_{\tilde{\mathbb{P}}}=\mu_\tau$, $\tilde{u}\in L^2(\tilde{\Omega},C((-\infty,T],\ell^2))$ for any $T>\tau$ and for each $\tau\le t\le T$, $\tilde{u}(t)$ satisfies
\be \label{eu8}
\begin{aligned}
&\tilde{u}(t)+\vartheta\int_\tau^t A\tilde{u}(s)ds+\lambda\int_\tau^t\tilde{u}(s)ds\\
&=\tilde{u}(\tau)+\int_\tau^t \left[ f(s,\tilde{u}(s),\mathcal{L}_{\tilde{u}(s)}) +  F(s,\tilde{u}_s,\mathcal{L}_{\tilde{u}(s)}) + g(s) \right]ds\\ &\quad+\int_\tau^t\tilde{\sigma}(s,\tilde{u}(s),\tilde{u}_s,\mathcal{L}_{\tilde{u}(s)})d\tilde{W}(s),\ \tilde{\mathbb{P}}-\text{a.s.}
\end{aligned}
\ee
\end{defn}

We assume that the coefficient $\lambda$ in \eqref{eu3} is sufficiently large such that
\be\label{L1}
\begin{aligned}
\lambda >& 32\|\psi_1\|_{L^\infty(\mathbb{R},\ell^2)} + \frac{64}{\lambda} + \frac{192}{\lambda} \|L_F\|_{L^\infty(\mathbb{R},\ell^2)}^2 \bigl(1+\nu^{(2r)}\bigr)  \\
&+ \left[ 40\|\chi\|_{L^\infty(\mathbb{R},\ell^2)}^2 \bigl(2+\nu^{(2r)}\bigr) + 8\|\kappa\|_{L^\infty(\mathbb{R},\ell^2)}^2 \right] \bigl(3+8c_1^2\bigr),
\end{aligned}
\ee
where $c_1>0$ is a common constant in the Burkholder--Davis--Gundy(BDG) inequalities used below. Then there exists a sufficiently small  $\varepsilon\in(0,1)\cap(0,2r)$ such that
\be\label{L2}
\begin{aligned}
\lambda-4\varepsilon > & 32\|\psi_1\|_{L^\infty(\mathbb{R},\ell^2)} + \frac{64}{\lambda} + \frac{192}{\lambda} \|L_F\|_{L^\infty(\mathbb{R},\ell^2)}^2 \bigl(1+\nu^{(2r)}\bigr) \\
&+ \left[ 40\|\chi\|_{L^\infty(\mathbb{R},\ell^2)}^2 \bigl(2+\nu^{(2r)}\bigr) + 8\|\kappa\|_{L^\infty(\mathbb{R},\ell^2)}^2 \right] \bigl(3+8c_1^2\bigr).
\end{aligned}
\ee

For the second-moment class, set $D_1=\{D(\tau):\tau\in\mathbb{R},\ D(\tau)\text{ is a bounded nonempty subset of }\mathcal{P}_2(\mathcal{C}_r)\}$. For the fourth-moment class, set $D_2=\{D(\tau):\tau\in\mathbb{R},\ D(\tau)\text{ is a bounded nonempty subset of }\mathcal{P}_4(\mathcal{C}_r)\}$. Define $\mathcal{D}_0$ as the families in $D_1$ satisfying $\lim_{\tau\to-\infty}e^{\varepsilon\tau}\|D(\tau)\|_{\mathcal{P}_2(\mathcal{C}_r)}^2=0,$ where $\varepsilon$ is as in \eqref{L2}. Similarly, $\mathcal{D}$ consists of the families in $D_2$ satisfying $\lim_{\tau\to-\infty}e^{2\varepsilon\tau}\|D(\tau)\|_{\mathcal{P}_4(\mathcal{C}_r)}^4=0.$ Thus $\mathcal{D}\subseteq\mathcal{D}_0$.

The uniform estimates also require the following condition on the forcing:
\be\label{g1}
\int_{-\infty}^\tau e^{\varepsilon(s-\tau)}(\|g(s)\|^2+\|\psi_1(s)\|_1)ds < \infty
\ee
and
\be\label{g2}
\int_{-\infty}^\tau e^{2\varepsilon(s-\tau)}(\|g(s)\|^4+\|\psi_1(s)\|_1^2)ds <\infty ,\quad \forall\tau\in\mathbb{R}.
\ee

Both \eqref{g1} and \eqref{g2} are assumed in the subsequent results that use the second- and fourth-moment pullback  estimates.

\section{Well-Posedness of stochastic delay lattice systems}
\setcounter{equation}{0}

In this section, we establish the existence  and uniqueness of solutions (including both strong and weak solutions)  under certain conditions to the non-autonomous distribution-dependent stochastic  lattice system with infinite delay \eqref{eu3}-\eqref{eu4}.

We begin by proving the existence and uniqueness of strong solutions for the stochastic 
 lattice system with infinite delay \eqref{eu3}-\eqref{eu4} in the following proposition.

For simplicity, throughout this section, we write 
\[
\|\psi_2\|_{L^\infty} := \|\psi_2\|_{L^\infty([\tau,T];\ell^\infty)}, 
\quad\|\psi_3\|_{L^\infty} := \|\psi_3\|_{L^\infty([\tau,T];\ell^2)}.
\]

\begin{prop} \label{prop2}
Assume that \textbf{\textup{(H1)-(H4)}} hold. For every $\mathcal{F}_\tau$-measurable initial history $\zeta\in L^2(\Omega,\mathcal{C}_r)$ and every $T>\tau$, system \eqref{eu3}--\eqref{eu4} has a unique strong solution $u$ in $L^2(\Omega,C((-\infty,T],\ell^2))$  with $\mathcal{L}_{u_t}\in\mathcal{P}_2(\mathcal{C}_r)$ for all $\tau\leq t\leq T$. Uniqueness, in this context, means that any other solution $v$ of system \eqref{eu3}-\eqref{eu4} is indistinguishable from $u$, i.e.,
\[
\mathbb{P}\left(\left\{u(t)=v(t),\ \forall t\in(-\infty,T]\right\}\right)=1.
\]
\end{prop}

\begin{proof}
The proof is divided into three steps.

\textbf{Step 1.} First, we prove the existence. For all $\tau \leq t \leq T$, let $u^{(0)}(t) = \zeta(0)$, and take $u^{(0)}_{\tau}  = \zeta$. For each $n \in \mathbb{N}^+$, define $u^{(n)}(t)$ by the stochastic integral equation
\be \label{eu9}
\begin{aligned}
&\quad u^{(n)}(t) + \vartheta  \int_\tau^t A u^{(n-1)}(s) ds + \lambda \int_\tau^t u^{(n-1)}(s) ds \\
&= \zeta(0) + \int_\tau^t f\left(s, u^{(n-1)}(s), \mathcal{L}_{u^{(n-1)}(s)}\right)ds + \int_\tau^t  F \left(s,u_s^{(n-1)},\mathcal{L}_{u^{(n-1)}(s)}  \right) ds\\
&\quad + \int_\tau^t g(s) ds + \int_\tau^t \widetilde{\sigma}\left(s, u^{(n-1)}(s), u_s^{(n-1)}, \mathcal{L}_{u^{(n-1)}(s)}\right) dW(s), \quad \forall t \in [\tau,T]
\end{aligned}
\ee
with initial condition $u^{(n)}_{\tau} (s) = \zeta(s)$ for each $s \in (-\infty, 0]$. The iterates satisfy
\[
u^{(n)} \in L^2(\Omega, C([\tau, T]; \ell^2))
\]
for every $n \in \mathbb{N}$. Applying \eqref{A}, \eqref{f8}, \eqref{F4}, \eqref{s4} and the BDG inequality, we obtain for any $n \in \mathbb{N}^+$ and $\tau \leq t \leq T$,
\[
\begin{aligned}
& \mathbb{E}\left(\sup_{\tau\le\varrho\le t} \|u^{(n)}(\varrho)\|^2\right) \\
\le\ & \left[ 7 + \frac{\nu^{(2r)}}{2r} \left( 28(T-\tau) \|L_F\|_{L^\infty([\tau,T],\ell^2)}^2 + 42c_1\|\chi\|_{L^\infty(\mathbb{R},\ell^2)}^2\right) \right] \mathbb{E}(\|\zeta\|_r^2) \\
& + \left[ 7(T-\tau) \big( 18\vartheta^2 + \lambda^2 + 8\|L_F\|_{L^\infty([\tau,T],\ell^2)}^2 + 2\|\psi_2\|_{L^\infty}^2 + 2\|\psi_3\|_{L^\infty}^2 \big) + 126c_1\|\chi\|_{L^\infty(\mathbb{R},\ell^2)}^2 \right] \\
& \qquad  \cdot  \int_\tau^t \mathbb{E}\left(\sup_{\tau\le \varrho \le s} \|u^{(n-1)}(\varrho)\|^2\right) ds \\
& + 14(T-\tau)\left[ \|F_0\|_{L^\infty([\tau,T],\ell^2)}^2 (T-\tau) + c_1 \|\kappa\|_{L^\infty(\mathbb{R},\ell^2)}^2 + \frac12\int_\tau^T \|g(s)\|^2 ds \right].
\end{aligned}
\]
where $c_1$ comes from the BDG inequality and  we use the following inequality for $t \in [\tau, T]$,
\[
\begin{aligned}
& \int_\tau^t \int_{-\infty}^0 \|u^{(n-1)}(s+\theta)\|^2 \nu(d\theta) ds \\
=\ & \int_\tau^t \left[ \int_{-\infty}^{\tau-s} \|u^{(n-1)}(s+\theta)\|^2 \nu(d\theta) + \int_{\tau-s}^0 \|u^{(n-1)}(s+\theta)\|^2 \nu(d\theta) \right] ds \\
=\ & \int_\tau^t \left[ \int_{-\infty}^{\tau-s} e^{-2r(s+\theta-\tau)} e^{2r(s+\theta-\tau)} \|u_\tau^{(n-1)}(s+\theta-\tau)\|^2 \nu(d\theta) + \int_{\tau-s}^0 \|u^{(n-1)}(s+\theta)\|^2 \nu(d\theta) \right] ds \\
\le\ & \|\zeta\|_r^2 \int_\tau^t e^{-2rs} ds \int_{-\infty}^0 e^{-2r(\theta-\tau)} \nu(d\theta) + \int_\tau^t \int_{\tau-s}^0 \|u^{(n-1)}(s+\theta)\|^2 \nu(d\theta) ds \\
\le\ & \nu^{(2r)} \|\zeta\|_r^2 \cdot \frac{e^{-2r\tau}-e^{-2rt}}{2r} \cdot e^{2r\tau} + \int_{\tau-t}^0 \left( \int_{\tau-\theta}^t \|u^{(n-1)}(s+\theta)\|^2 ds \right) \nu(d\theta) \\
\le\ & \frac{\nu^{(2r)}}{2r} \|\zeta\|_r^2 + \int_\tau^t \|u^{(n-1)}(s)\|^2 ds.
\end{aligned}
\]
This implies that for any $k \in \mathbb{N}^+$ and $\tau \leq t \leq T$,
\[
\sup_{1 \leq n \leq k} \left\{ \mathbb{E}\left( \sup_{\tau \leq \varrho \leq t} \|u^{(n)}(\varrho)\|^2 \right) \right\} \leq \Delta_2 + \Delta_1 \int_\tau^t \sup_{1 \leq n \leq k} \left\{ \mathbb{E}\left( \sup_{\tau \leq \varrho \leq s} \|u^{(n-1)}(\varrho)\|^2 \right) \right\} ds,
\]
where the constants $\Delta_1$ and $\Delta_2$ are positive and independent of $n$ and $t$. Thus, we have that
\[
\begin{aligned}
&\sup_{1 \leq n \leq k} \left\{ \mathbb{E}\left( \sup_{\tau \leq \varrho \leq t} \|u^{(n)}(\varrho)\|^2 \right) \right\} \\
&\leq \Delta_2 + \Delta_1 \int_\tau^t \left( \mathbb{E}(\|\zeta(0)\|^2) + \sup_{1 \leq n \leq k} \left\{ \mathbb{E}\left( \sup_{\tau \leq \varrho \leq s} \|u^{(n)}(\varrho)\|^2 \right) \right\} \right) ds \\
&\leq \Delta_2 + \Delta_1 (T-\tau) \mathbb{E}(\|\zeta\|_r^2) + \Delta_1 \int_\tau^t \sup_{1 \leq n \leq k} \left\{ \mathbb{E}\left( \sup_{\tau \leq \varrho \leq s} \|u^{(n)}(\varrho)\|^2 \right) \right\} ds.
\end{aligned}
\]
By the Gronwall inequality, we have that for any $k \in \mathbb{N}^+$ and $\tau \leq t \leq T$,
\[
\sup_{1 \leq n \leq k} \left\{ \mathbb{E}\left( \sup_{\tau \leq \varrho \leq t} \|u^{(n)}(\varrho)\|^2 \right) \right\} 
\leq \left[ \Delta_2 + \Delta_1 (T-\tau) \mathbb{E}(\|\zeta\|_r^2) \right] e^{\Delta_1 (T-\tau)}.
\]
Since $k$ is arbitrary, it follows that for all $n \in \mathbb{N}^+$ and $\tau \leq t \leq T$,
\be \label{e1}
\mathbb{E}\left( \sup_{\tau \leq \varrho \leq t} \|u^{(n)}(\varrho)\|^2 \right) \leq \left[ \Delta_2 + \Delta_1 (T-\tau) \mathbb{E}(\|\zeta\|_r^2) \right] e^{\Delta_1 (T-\tau)}.
\ee
For the convergence argument, set $\xi^{(n)}(t) := u^{(n+1)}(t) - u^{(n)}(t)$ for $n \in \mathbb{N}$ and $t \in (-\infty, T]$. When $n=0$, this is $\xi^{(0)}(t) := u^{(1)}(t) - \zeta(0)$ for $t \in (-\infty, T]$. Define
\[
\begin{aligned}
M:=\ & \left[ 6(T-\tau)\big(18\vartheta^2+\lambda^2\big) + \frac{12\nu^{(2r)}}{r}(T-\tau) \|L_F\|_{L^\infty([\tau,T],\ell^2)}^2 + \frac{18\,\nu^{(2r)}}{r}c_1 \|\chi\|_{L^\infty(\mathbb{R},\ell^2)}^2 \right] \mathbb{E}(\|\zeta\|_r^2) \\
&+ \left[ 12(T-\tau)^2 \left( \|\psi_2 \|_{L^\infty}^2 + \|\psi_3 \|_{L^\infty}^2 +4 \|L_F\|_{L^\infty([\tau,T],\ell^2)}^2 \right) + 108c_1(T-\tau)\|\chi\|_{L^\infty(\mathbb{R},\ell^2)}^2 \right] \mathbb{E}\big(\|\zeta(0)\|^2\big) \\
& + 6(T-\tau)\int_\tau^T \|g(s)\|^2 ds + 12(T-\tau)^2\|F_0\|_{L^\infty([\tau,T],\ell^2)}^2 + 12c_1(T-\tau)\|\kappa\|_{L^\infty(\mathbb{R},\ell^2)}^2 .
\end{aligned}
\]
and
\[
N:= 5(T-\tau)\left[ \big(18\vartheta^2+\lambda^2\big) + 2 \|\psi_2\|_{L^\infty}^2 + 2\|\psi_3\|_{L^\infty}^2  +4 \|L_F\|_{L^\infty}^2 \right] + 45c_1\|\chi\|_{L^\infty(\mathbb{R},\ell^2)}^2.
\]
We establish the following  estimate by induction, for $n \in \mathbb{N}$ and $\tau \leq t \leq T$,
\be \label{guina}
\mathbb{E}\left( \sup_{\tau \leq \varrho \leq t} \|\xi^{(n)}(\varrho)\|^2 \right) \leq \frac{M\left[N(t-\tau)\right]^n}{n!}.
\ee
For the case $n=0$, we have that for every $\tau \leq t \leq T$,
\[
\begin{aligned}
&u^{(1)}(t) + \vartheta \int_\tau^t A u^{(0)}(s) ds + \lambda \int_\tau^t u^{(0)}(s) ds\\
=& \zeta(0) + \int_\tau^t f\left(s,u^{(0)}(s), \mathcal{L}_{u^{(0)}(s)}\right) ds + \int_\tau^t  F \left(s,u_s^{(0)},\mathcal{L}_{u^{(0)}(s)}  \right) ds \\
&+\int_\tau^t g(s)ds + \int_\tau^t \widetilde{\sigma}\left(s,u^{(0)}(s),u_s^{(0)}, \mathcal{L}_{u^{(0)}(s)}\right) dW(s). 
\end{aligned}
\]
Together with \eqref{A}, this gives the following bound  for $\tau \leq t \leq T$,
\[
\begin{aligned}
\mathbb{E}\left(\sup_{\tau\le \varrho \le t}\left\|\xi^{(0)}(\varrho)\right\|^2\right)
&\le 6(T-\tau)\left(18\vartheta^2+\lambda^2\right)\mathbb{E}\left(\|\zeta\|_r^2\right) + 6(T-\tau)\int_\tau^T\|g(s)\|^2ds \\
&\quad +6(T-\tau)\int_\tau^t\mathbb{E}\left\|f\left(s,u^{(0)}(s),\mathcal{L}_{u^{(0)}(s)}\right)\right\|^2ds \\
&\quad +6(T-\tau)\int_\tau^t\mathbb{E}\left\|F\left(s,u_s^{(0)},\mathcal{L}_{u^{(0)}(s)}\right)\right\|^2ds \\
&\quad +6\mathbb{E}\left(\sup_{\tau \le\varrho \le t}\left\|\int_\tau^\varrho \widetilde{\sigma}\left(s,u^{(0)}(s),u_s^{(0)},\mathcal{L}_{u^{(0)}(s)}\right)dW(s)\right\|^2\right)
\end{aligned}
\]
By using \eqref{f4}, \eqref{f8} and \eqref{r}, for all $\tau \leq t \leq T$ we observe that
\[
\begin{aligned}
& 6(T-\tau) \int_\tau^t \mathbb{E}\left\| f\left(s, u^{(0)}(s), \mathcal{L}_{u^{(0)}(s)} \right) \right\|^2 ds 
\le\  12(T-\tau)^2 (\|\psi_2 \|_{L^\infty}^2 + \|\psi_3 \|_{L^\infty}^2) \E(\|\zeta(0)\|^2 ).
\end{aligned}
\]
By using \eqref{F2}, \eqref{F4} and \eqref{r}, for all $\tau \leq t \leq T$ we observe that
\[
\begin{aligned}
& 6(T-\tau) \int_\tau^t \mathbb{E}\left\| F\left(s,u_s^{(0)}, \mathcal{L}_{u^{(0)}(s)} \right) \right\|^2 ds \\
\le\ & \frac{12\nu^{(2r)}}{r}(T-\tau) \|L_F\|_{L^\infty([\tau,T],\ell^2)}^2 \mathbb{E}(\|\zeta\|_r^2)  \\
&\quad+ 48(T-\tau)^2 \|L_F\|_{L^\infty([\tau,T],\ell^2)}^2 \mathbb{E}\left(\|\zeta(0)\|^2\right)
+ 12(T-\tau)^2\|F_0\|_{L^\infty([\tau,T],\ell^2)}^2.
\end{aligned}
\]
Using the BDG inequality, \eqref{r} and \eqref{s4}, for all $\tau \leq t \leq T$ we have that
\[
\begin{aligned}
& 6\mathbb{E}\left(\sup_{\tau\le\varrho\le t} \left\| \int_\tau^\varrho \tilde{\sigma}\big(s,u^{(0)}(s),u_s^{(0)},\mathcal{L}_{u^{(0)}(s)}\big) dW(s) \right\|^2\right) \\
\le\ & 6c_1 \int_\tau^t \mathbb{E}\left[ 6\|\chi(s)\|^2\left( \|u^{(0)}(s)\|^2+\int_{-\infty}^0 \|u^{(0)}(s+\theta)\|^2 \nu(d\theta)+ \mathbb{E}(\|u^{(0)}(s)\|^2) \right)+2\|\kappa(s)\|^2 \right] ds \\
\le\ & \frac{18\,\nu^{(2r)}}{r}c_1 \|\chi\|_{L^\infty(\mathbb{R},\ell^2)}^2 \mathbb{E} (\|\zeta\|_r^2)
+ 108c_1(T-\tau)\|\chi\|_{L^\infty(\mathbb{R},\ell^2)}^2 \mathbb{E}\left(\|\zeta(0)\|^2\right)
+ 12c_1(T-\tau)\|\kappa\|_{L^\infty(\mathbb{R},\ell^2)}^2.
\end{aligned}
\]

These estimates establish \eqref{guina} when $n=0$. Now, assume  that \eqref{guina} holds for $k = n-1$. For the increment with  $k = n$, we first observe for all $\tau \leq t \leq T$ that
\[
\begin{aligned}
&\xi^{(n)}(t) + \vartheta \int_\tau^t A\xi^{(n-1)}(s)ds + \lambda \int_\tau^t \xi^{(n-1)}(s)ds\\
= & \int_\tau^t \left[ f\left(s,u^{(n)}(s),\mathcal{L}_{u^{(n)}(s)}\right) - f\left(s,u^{(n-1)}(s),\mathcal{L}_{u^{(n-1)}(s)}\right) \right] ds \\
&+ \int_\tau^t \left[ F\left(s,u_s^{(n)},\mathcal{L}_{u^{(n)}(s)}\right) - F\left(s,u_s^{(n-1)},\mathcal{L}_{u^{(n-1)}(s)}\right) \right] ds \\
&+ \int_\tau^t \left[ \widetilde{\sigma}\left(s,u^{(n)}(s),u_s^{(n)},\mathcal{L}_{u^{(n)}(s)}\right) - \widetilde{\sigma}\left(s,u^{(n-1)}(s),u_s^{(n-1)},\mathcal{L}_{u^{(n-1)}(s)}\right) \right] dW(s).
\end{aligned}
\]
Then we have that for all $\tau \leq t \leq T$,
\be \label{e2}
\begin{aligned}
&\mathbb{E}\left( \sup_{\tau \leq \varrho \leq t} \|\xi^{(n)}(\varrho)\|^2 \right) \\
\leq & 5(T-\tau)\left( 18\vartheta^2 + \lambda^2 \right) \int_\tau^t \mathbb{E}\left( \sup_{\tau \leq \varrho \leq s} \|\xi^{(n-1)}(\varrho)\|^2 \right) ds \\
& + 5(T-\tau) \int_\tau^t \mathbb{E}\left\|  f\left(s,u^{(n)}(s),\mathcal{L}_{u^{(n)}(s)}\right) - f\left(s,u^{(n-1)}(s),\mathcal{L}_{u^{(n-1)}(s)}\right) \right\|^2 ds \\
& + 5(T-\tau) \int_\tau^t \mathbb{E}\left\|  F\left(s,u_s^{(n)},\mathcal{L}_{u^{(n)}(s)}\right) - F\left(s,u_s^{(n-1)},\mathcal{L}_{u^{(n-1)}(s)}\right) \right\|^2 ds \\
& + 5\mathbb{E}\left( \sup_{\tau \leq \varrho \leq t} \left\| \int_\tau^\varrho \left[ \widetilde{\sigma}\left(s,u^{(n)}(s),u_s^{(n)},\mathcal{L}_{u^{(n)}(s)}\right) - \widetilde{\sigma}\left(s,u^{(n-1)}(s),u_s^{(n-1)},\mathcal{L}_{u^{(n-1)}(s)}\right) \right] dW(s) \right\|^2 \right).
\end{aligned}
\ee
For the second term in the right-hand side of \eqref{e2}, by using \eqref{r} and \eqref{f6} we find that for all $\tau \leq t \leq T$,
\be \label{er1}
\begin{aligned}
& 5(T-\tau) \int_\tau^t \mathbb{E}\left\| f\left(s,u^{(n)}(s), \mathcal{L}_{u^{(n)}(s)}\right) - f\left(s,u^{(n-1)}(s), \mathcal{L}_{u^{(n-1)}(s)}\right) \right\|^2 ds \\
\le & 10(T-\tau)\left( \|\psi_2\|_{L^\infty}^2 + \|\psi_3\|_{L^\infty}^2 \right)
\int_\tau^t \mathbb{E}\left( \sup_{\tau\le \varrho \le s} \|\xi^{(n-1)}(\varrho)\|^2 \right) ds.
\end{aligned}
\ee
For the third term in the right-hand side of \eqref{e2}, by using \eqref{r} and \eqref{F3} we find that for all $\tau \leq t \leq T$,
\be \label{er2}
\begin{aligned}
& 5(T-\tau) \int_\tau^t \mathbb{E}\left\| F\left(s,u_s^{(n)},\mathcal{L}_{u^{(n)}(s)}\right) - F\left(s,u_s^{(n-1)},\mathcal{L}_{u^{(n-1)}(s)}\right) \right\|^2 ds \\
\le & 20(T-\tau) \|L_F\|_{L^\infty}^2 \int_\tau^t \mathbb{E}\left( \sup_{\tau\le \varrho \le s} \|\xi^{(n-1)}(\varrho)\|^2 \right) ds.
\end{aligned}
\ee
For the last term in the right-hand side of \eqref{e2}, by using the BDG inequality, \eqref{r} and \eqref{s3} we find that for all $\tau \leq t \leq T$,
\be \label{er3}
\begin{aligned}
& 5\mathbb{E}\left( \sup_{\tau \le \varrho \le t} \left\| \int_\tau^\varrho \left[ \widetilde{\sigma}\left(s,u^{(n)}(s),u_s^{(n)}, \mathcal{L}_{u^{(n)}(s)}\right) - \widetilde{\sigma}\left(s,u^{(n-1)}(s),u_s^{(n-1)}, \mathcal{L}_{u^{(n-1)}(s)}\right) \right] dW(s) \right\|^2 \right) \\
\le\ & 45c_1 \|\chi\|_{L^\infty(\mathbb{R},\ell^2)}^2 \int_\tau^t \mathbb{E}\left( \sup_{\tau \le \varrho \le s} \|\xi^{(n-1)}(\varrho)\|^2 \right) ds.
\end{aligned}
\ee
Substituting \eqref{e2}--\eqref{er3} and then using the induction hypothesis gives, for $t \in [\tau, T]$,
\[
\mathbb{E}\left( \sup_{\tau \leq \varrho \leq t} \|\xi^{(n)}(\varrho)\|^2 \right)
\leq N \int_\tau^t \frac{M[N(s-\tau)]^{n-1}}{(n-1)!} \, ds
= \frac{M[N(t-\tau)]^n}{n!}.
\]
This proves \eqref{guina} for every $n \in \mathbb{N}$.

Employing the Chebyshev inequality we get that
\[
\mathbb{P}\left( \sup_{\tau \leq \varrho \leq T} \|\xi^{(n)}(\varrho)\| > \frac{1}{2^n} \right) \leq \frac{M[4N(t-\tau)]^n}{n!}.
\]
The series $\sum_{n=0}^\infty \frac{M[4N(t-\tau)]^n}{n!}$ is summable. By the Borel--Cantelli lemma, for almost all $\omega \in \Omega$ there is a positive integer $N_0 = N_0(\omega)$ such that, for every $n > N_0$,
\[
\sup_{\tau \leq \varrho \leq T} \|\xi^{(n)}(\varrho)\| \leq \frac{1}{2^n},
\]
Consequently, the partial sums
\[
u^{(0)} + \sum_{k=0}^{n-1} (u^{(k+1)}(t) - u^{(k)}(t)) = u^{(n)}(t)
\]
converge uniformly on $t \in [\tau, T]$ for almost all $\omega \in \Omega$. Write $u(t)$ for their limit on $t \in (-\infty, T]$ with $u(s) = \zeta(s)$ for $-\infty < s \leq \tau$. The resulting process $u$ is $\mathcal{F}_t$-adapted for $t \geq \tau$. Using \eqref{e1} as a bound and applying dominated convergence theorem gives that
\be \label{cha1}
\mathbb{E}\left( \sup_{\tau \leq \varrho \leq T} \|u^{(n)}(\varrho) - u(\varrho)\|^2 \right) \to 0, \text{ as } n \to \infty.
\ee

To check that $u(t)$ satisfies \eqref{eu7}, according to \eqref{A} and \eqref{cha1}, we obtain for each $t \in [\tau, T]$ that
\be \label{e3}
\begin{aligned}
& \mathbb{E}\left\| \vartheta \int_\tau^t A(u^{(n-1)}(s) - u(s)) ds + \lambda \int_\tau^t (u^{(n-1)}(s) - u(s)) ds \right\|^2 \\
& \leq 2(T-\tau)(18\vartheta^2 + \lambda^2) \int_\tau^T \mathbb{E}\left( \sup_{\tau \leq \varrho \leq s} \|u^{(n-1)}(\varrho) - u(\varrho)\|^2 \right) ds \to 0, \text{ as } n \to \infty.
\end{aligned}
\ee

By using \eqref{r}, \eqref{f6}, \eqref{F3}, \eqref{s3} and \eqref{cha1}, we find that for each $t \in [\tau, T]$,
\be \label{e4}
\begin{aligned}
& \mathbb{E}\left\| \int_\tau^t \left[ f(s,u^{(n-1)}(s),\mathcal{L}_{u^{(n-1)}(s)}) - f(s,u(s),\mathcal{L}_{u(s)}) \right] ds \right\|^2 \\
& + \mathbb{E}\left\| \int_\tau^t \left[ F(s,u_s^{(n-1)}, \mathcal{L}_{u^{(n-1)}(s)}) - F(s,u_s,\mathcal{L}_{u(s)}) \right] ds \right\|^2 \\
& + \mathbb{E}\left\| \int_\tau^t \left[ \widetilde{\sigma}(s,u^{(n-1)}(s),u_s^{(n-1)}, \mathcal{L}_{u^{(n-1)}(s)}) - \widetilde{\sigma}(s,u(s),u_s, \mathcal{L}_{u(s)}) \right] dW(s) \right\|^2 \\
\le\ & \left[ 2(T-\tau)( \|\psi_2\|_{L^\infty}^2 + \|\psi_3\|_{L^\infty}^2 + 2\|L_F\|_{L^\infty(\mathbb{R},\ell^2)}^2 ) + 9\|\chi\|_{L^\infty(\mathbb{R},\ell^2)}^2 \right]  \\
& \cdot \int_\tau^T \mathbb{E}\left( \sup_{\tau\le\varrho\le s} \|u^{(n-1)}(\varrho)-u(\varrho)\|^2 \right) ds \to 0,\quad \text{as } n\to\infty.
\end{aligned}
\ee
Combining \eqref{e3} with \eqref{e4}, we find that $u$ satisfies \eqref{eu7} by letting $n \to \infty$ in \eqref{eu9}. Finally, choose $N_1 > 0$ as permitted by \eqref{cha1}, so that
\[
\mathbb{E}\left( \sup_{\tau \le \varrho \leq T} \|u^{(N_1)}(\varrho) - u(\varrho)\|^2 \right) < \frac{1}{2}.
\]
Using \eqref{e1} again, we have that
\be \label{es}
\begin{aligned}
\mathbb{E} (\sup_{\tau \le \varrho \leq T} \|u(\varrho)\|^2) 
&\leq 2\mathbb{E} (\sup_{\tau \le \varrho \leq T} \|u^{(N_1)}(\varrho) - u(\varrho)\|^2) + 2\mathbb{E} (\sup_{\tau \le \varrho \leq T} \|u^{(N_1)}(\varrho)\|^2) \\
& \leq 1 + 2\left( \Delta_2 + \Delta_1 (T-\tau)\mathbb{E}(\|\zeta\|_r^2) \right) e^{\Delta_1 T}.
\end{aligned}
\ee
Thus $u \in L^2(\Omega, C((-\infty, T], \ell^2))$.

\textbf{Step 2.} Next, we prove the uniqueness. Let $u(t)$ and $v(t)$ be two solutions of \eqref{eu3}-\eqref{eu4} in $L^2(\Omega, C((-\infty, T], \ell^2))$. For each $\tau \leq t \leq T$, their difference satisfies
\[
\begin{aligned}
& \quad u(t) - v(t) + \vartheta \int_\tau^t A\left(u(s) - v(s)\right) ds + \lambda \int_\tau^t \left(u(s) - v(s)\right) ds\\
=& \int_\tau^t \left[ f\left(s,u(s),\mathcal{L}_{u(s)}\right) - f\left(s,v(s),\mathcal{L}_{v(s)}\right) \right] ds  \\
&+ \int_\tau^t \left[ F\left(s,u_s,\mathcal{L}_{u(s)}\right) - F\left(s,v_s,\mathcal{L}_{v(s)}\right) \right] ds  \\
&+ \int_\tau^t \left[ \widetilde{\sigma}\left(s,u(s),u_s, \mathcal{L}_{u(s)}\right) - \widetilde{\sigma}\left(s,v(s),v_s, \mathcal{L}_{v(s)}\right) \right] dW(s).
\end{aligned}
\]
Applying It\^{o} formula  and then taking the supremum and expectation gives, for $\tau \leq t \leq T$,
\be \label{e5}
\begin{aligned}
&\mathbb{E}\left( \sup_{\tau \le \varrho \le t} \| u(\varrho) - v(\varrho) \|^2 \right) \\
\le\ & 2\int_\tau^t \mathbb{E}\left( \| u(s) - v(s) \| \cdot \left\| f\left(s,u(s),\mathcal{L}_{u(s)}\right) - f\left(s,v(s),\mathcal{L}_{v(s)}\right) \right\| \right) ds \\
&+ 2\int_\tau^t \mathbb{E}\left( \| u(s) - v(s) \| \cdot \left\| F\left(s,u_s,\mathcal{L}_{u(s)}\right) - F\left(s,v_s,\mathcal{L}_{v(s)}\right) \right\| \right) ds \\
&+ \int_\tau^t \mathbb{E}\left\| \widetilde{\sigma}\left(s,u(s),u_s, \mathcal{L}_{u(s)}\right) - \widetilde{\sigma}\left(s,v(s),v_s, \mathcal{L}_{v(s)}\right) \right\|_{L_2(\ell^2,\ell^2)}^2 ds \\
&+ 2\mathbb{E}\sup_{\tau \le \varrho \le t} \left\| \int_\tau^\varrho \left( u(s)-v(s), \left[ \widetilde{\sigma}\left(s,u(s),u_s, \mathcal{L}_{u(s)}\right) - \widetilde{\sigma}\left(s,v(s),v_s, \mathcal{L}_{v(s)}\right) \right] \right) dW(s) \right\|.
\end{aligned}
\ee
We estimate each term in the right-hand side of \eqref{e5} separately. For the first term, by using \eqref{r} and \eqref{f6} we get that for all $\tau \leq t \leq T$,
\be \label{er4}
\begin{aligned}
&2\int_\tau^t \mathbb{E}\left(\|u(s)-v(s)\| \cdot \left\|f\left(s,u(s),\mathcal{L}_{u(s)}\right)-f\left(s,v(s),\mathcal{L}_{v(s)}\right)\right\|\right)ds \\
\le & \left( 1 + 2(\|\psi_2\|_{L^\infty}^2 +\|\psi_3\|_{L^\infty}^2 ) \right)
\int_\tau^t \mathbb{E}\left( \sup_{\tau\le \varrho \le s} \|u(\varrho)-v(\varrho)\|^2 \right) ds.
\end{aligned}
\ee
For the second term, by using \eqref{r} and \eqref{F3} we get that for all $\tau \leq t \leq T$,
\be \label{er5}
\begin{aligned}
&2\int_\tau^t \mathbb{E}\left(\|u(s)-v(s)\| \cdot \left\|F\left(s,u_s,\mathcal{L}_{u(s)}\right)-F\left(s,v_s,\mathcal{L}_{v(s)}\right)\right\|\right)ds \\
\le & \left( 1 + 4 \|L_F\|_{L^\infty}^2 \right) \int_\tau^t \mathbb{E}\left( \sup_{\tau\le \varrho \le s} \|u(\varrho)-v(\varrho)\|^2 \right) ds .
\end{aligned}
\ee
For the third term, by using \eqref{r} and \eqref{s3} we have that for all $\tau \leq t \leq T$,
\be \label{er6}
\begin{aligned}
& \int_\tau^t \mathbb{E}\left\| \tilde{\sigma}\big(s,u(s),u_s,\mathcal{L}_{u(s)}\big) - \tilde{\sigma}\big(s,v(s),v_s,\mathcal{L}_{v(s)}\big) \right\|_{L_2(\ell^2,\ell^2)}^2 ds \\
\le\ & 9\|\chi\|_{L^\infty(\mathbb{R},\ell^2)}^2 \int_\tau^t \mathbb{E}\left( \sup_{\tau\le\varrho\le s} \|u(\varrho)-v(\varrho)\|^2 \right) ds.
\end{aligned}
\ee
For the last term, by using the BDG inequality and \eqref{er6} we find that for all $\tau \leq t \leq T$,
\be \label{er7}
\begin{aligned}
&2\mathbb{E}\sup_{\tau\le\varrho\le t}\left\| \int_\tau^\varrho \big(u(s)-v(s),\,\big[\widetilde{\sigma}\big(s,u(s),u_s,\mathcal{L}_{u(s)}\big)-\widetilde{\sigma}\big(s,v(s),v_s,\mathcal{L}_{v(s)}\big)\big] \big) dW(s) \right\| \\
\le\ &2c_1\mathbb{E}\left\{ \int_\tau^t \Big\| \big(u(s)-v(s),\,\big[\widetilde{\sigma}\big(s,u(s),u_s,\mathcal{L}_{u(s)}\big)-\widetilde{\sigma}\big(s,v(s),v_s,\mathcal{L}_{v(s)}\big)\big] \Big\|_{L_2(l^2,l^2)}^2 ds \right\}^{\frac12} \\
\le\ &2c_1\mathbb{E}\left\{ \sup_{\tau\le\varrho\le t}\|u(\varrho)-v(\varrho)\|  
\left( \int_\tau^t \Big\| \widetilde{\sigma}\big(s,u(s),u_s,\mathcal{L}_{u(s)}\big)-\widetilde{\sigma}\big(s,v(s),v_s,\mathcal{L}_{v(s)}\big) \Big\|_{L_2(l^2,l^2)}^2 ds \right)^{\frac12} \right\} \\
\le\ &\frac12\mathbb{E}\left( \sup_{\tau\le\varrho\le t}\|u(\varrho)-v(\varrho)\|^2 \right) + 18c_1^2\|\chi\|_{L^\infty(\mathbb{R};l^2)}^2 \int_\tau^t \mathbb{E}\left( \sup_{\tau\le\varrho\le s}\|u(\varrho)-v(\varrho)\|^2 \right) ds.
\end{aligned}
\ee

Combining \eqref{e5}-\eqref{er7}, we get that for all $\tau \leq t \leq T$,
\[
\begin{aligned}
&\mathbb{E}\left(\sup_{\tau\le\varrho\le t}\|u(\varrho)-v(\varrho)\|^2\right) \\
\le\ & 2\left[ 2 + 2 \|\psi_2\|_{L^\infty}^2 + 2\|\psi_3\|_{L^\infty}^2  + 4 \|L_F\|_{L^\infty}^2 + \left(9 + 18c_1^2\right)\|\chi\|_{L^\infty(\mathbb{R};l^2)}^2 \right] \\
&\quad  \cdot  \int_\tau^t \mathbb{E}\left(\sup_{\tau \le\varrho \le s}\|u(\varrho)-v(\varrho)\|^2\right)ds
\end{aligned}
\]

Employing the Gronwall inequality, we have that
\[
\mathbb{E}\left( \sup_{-\infty < \varrho \leq T} \|u(\varrho) - v(\varrho)\|^2 \right) = 0
\]
this implies that the uniqueness holds.

\textbf{Step 3.} Finally, we prove that $\mathcal{L}_{u_t}\in\mathcal{P}_2(\mathcal{C}_r)$ for any $\tau\le t\le T$. apply It\^{o} formula and use \eqref{eu7}, we obtain that
\ben
\begin{aligned}
&\|u(t)\|^2+2\vartheta\int_\tau^t\|Bu(s)\|^2ds+2\lambda\int_\tau^t\|u(s)\|^2ds\\
=& 2\int_\tau^t(u(s),f(s,u(s),\mathcal{L}_{u(s)}))ds +2\int_\tau^t(u(s),F(s,u_s,\mathcal{L}_{u(s)}))ds \\
&+\int_\tau^t\|\tilde{\sigma}(s,u(s),u_s,\mathcal{L}_{u(s)})\|_{L_2(\ell^2,\ell^2)}^2ds\\
&+2\int_\tau^t(u(s),\tilde{\sigma}(s,u(s),u_s,\mathcal{L}_{u(s)})dW(s)),\quad \forall t\in[\tau,T],
\end{aligned}
\ee
which implies that for any $\tau\le t\le T$,
\be \label{e6}
\begin{aligned}
\mathbb{E}\left(\sup_{\tau\le\varrho\le t}\|u(\varrho)\|^2\right)
\le& 2\int_\tau^t\mathbb{E}\left(\|u(s)\|\cdot\|f(s,u(s),\mathcal{L}_{u(s)})\|\right)ds\\
&+ 2\int_\tau^t\mathbb{E}\left(\|u(s)\|\cdot\|F(s,u_s,\mathcal{L}_{u(s)})\|\right)ds\\
&+\int_\tau^t\mathbb{E}\|\tilde{\sigma}(s,u(s),u_s,\mathcal{L}_{u(s)})\|_{L_2(\ell^2,\ell^2)}^2ds\\
&+2\mathbb{E}\sup_{\tau\le\varrho\le t}\left\|\int_\tau^\varrho(u(s),\tilde{\sigma}(s,u(s),u_s,\mathcal{L}_{u(s)})dW(s))\right\|.
\end{aligned}
\ee
We estimate each term in the right-hand side of \eqref{e6}, separately. For the first term, by using \eqref{r} and \eqref{f8} we get that for all $\tau \le t \le T$,
\be \label{er8}
\begin{aligned}
&2\int_\tau^t\mathbb{E}(\|u(s)\|\cdot\|f(s,u(s),\mathcal{L}_{u(s)})\| )ds\\
\le & \big( 1+2\|\psi_2\|_{L^\infty}^2 + 2\|\psi_3\|_{L^\infty}^2 \big)\int_\tau^t \mathbb{E}\left( \sup_{\tau\le\varrho\le s} \|u(\varrho)\|^2 \right) ds .
\end{aligned}
\ee
For the second term, by using \eqref{r} and \eqref{F4} we have that for all $\tau\le t\le T$,
\be \label{er9}
\begin{aligned}
&2\int_\tau^t\mathbb{E}(\|u(s)\|\cdot\|F(s,u_s,\mathcal{L}_{u(s)})\| )ds\\
\le & \big(1 + 8\|L_F\|_{L^\infty([\tau,T],\ell^2)}^2\big)\int_\tau^t \mathbb{E}\left( \sup_{\tau\le\varrho\le s} \|u(\varrho)\|^2 \right) ds \\
& +  \frac{2\nu^{(2r)}}{r} \|L_F\|_{L^\infty([\tau,T],\ell^2)}^2 \mathbb{E}(\|\zeta\|_r^2)  + 2\|F_0\|_{L^\infty([\tau,T],\ell^2)}^2 (T-\tau).
\end{aligned}
\ee
For the third term, by using \eqref{r} and \eqref{s4} we have that for all $\tau\le t\le T$,
\be \label{er10}
\begin{aligned}
&\int_\tau^t\mathbb{E}\|\tilde{\sigma}(s,u(s),u_s,\mathcal{L}_{u(s)})\|_{L_2(\ell^2,\ell^2)}^2ds\\
\le&18\|\chi\|_{L^\infty(\mathbb{R},\ell^2)}^2\int_\tau^t\mathbb{E}\left(\sup_{\tau\le\varrho\le s}\|u(\varrho)\|\right)^2ds+\frac{3\nu^{(2r)}}{r}\|\chi\|_{L^\infty(\mathbb{R},\ell^2)}^2\mathbb{E}(\|\zeta\|_r^2) +2\|\kappa\|_{L^\infty(\mathbb{R},\ell^2)}^2(T-\tau).
\end{aligned}
\ee
For the last term, by using the BDG inequality and \eqref{er10}, we find that for all $\tau\le t\le T$,
\be \label{er11}
\begin{aligned}
&2\mathbb{E}\left(\sup_{\tau\le\varrho\le t}\left\|\int_\tau^\varrho(u(s),\tilde{\sigma}(s,u(s),u_s,\mathcal{L}_{u(s)})dW(s))\right\|\right)\\
\le&2c_1\mathbb{E}\left\{\int_\tau^t\|(u(s),\tilde{\sigma}(s,u(s),u_s,\mathcal{L}_{u(s)}))\|_{L_2(\ell^2,\ell^2)}^2ds\right\}^{\frac{1}{2}}\\
\le&2c_1\mathbb{E}\left\{\sup_{\tau\le\varrho\le t}\|u(\varrho)\|^2\cdot\left(\int_\tau^t\|\tilde{\sigma}(s,u(s),u_s,\mathcal{L}_{u(s)})\|_{L_2(\ell^2,\ell^2)}^2ds\right)\right\}^{\frac{1}{2}}\\
\le&\frac{1}{2}\mathbb{E}\left(\sup_{\tau\le\varrho\le t}\|u(\varrho)\|^2\right)+36c_1^2\|\chi\|_{L^\infty(\mathbb{R},\ell^2)}^2\int_\tau^t\mathbb{E}\left(\sup_{\tau\le\varrho\le s}\|u(\varrho)\|\right)^2ds\\
& + \frac{6\nu^{(2r)}}{r}c_1^2\|\chi\|_{L^\infty(\mathbb{R},\ell^2)}^2 \mathbb{E}(\|\zeta\|_r^2) + 4c_1^2\|\kappa\|_{L^\infty(\mathbb{R},\ell^2)}^2(T-\tau).
\end{aligned}
\ee

Combining \eqref{e6}-\eqref{er11}, we get that for all $\tau\le t\le T$,
\[
\begin{aligned}
&\mathbb{E}\left(\sup_{\tau\le\varrho\le t}\|u(\varrho)\|^2\right)\\
\le& \frac{2\nu^{(2r)}}{r} \left[ 2\|L_F\|_{L^\infty([\tau,T],\ell^2)}^2 + 3(1+2c_1^2) \|\chi\|_{L^\infty(\mathbb{R},\ell^2)}^2 \right] \mathbb{E}(\|\zeta\|_r^2) \\
&+ 2\left[ 2(T-\tau) \left( \|F_0\|_{L^\infty([\tau,T],\ell^2)}^2 + (1+2c_1^2)\|\kappa\|_{L^\infty(\mathbb{R},\ell^2)}^2 \right) \right]  \\
&+ 2 \left[ 2+2\|\psi_2\|_{L^\infty}^2 + 2\|\psi_3\|_{L^\infty}^2+ 8\|L_F\|_{L^\infty([\tau,T],\ell^2)}^2+18(1+2c_1^2) \|\chi\|_{L^\infty(\mathbb{R},\ell^2)}^2 \right] \\
&\quad  \cdot \int_\tau^t \mathbb{E}\left( \sup_{\tau\le\varrho\le s} \|u(\varrho)\|^2 \right) ds.
\end{aligned}
\]

Using the Gronwall inequality, we have that for all $\tau \le t \le T$,
\[
\begin{aligned}
\mathbb{E}\left(\sup_{\tau\le\varrho\le T}\|u(\varrho)\|^2\right)
&\le \left\{ \frac{2\nu^{(2r)}}{r} \left[ 2\|L_F\|_{L^\infty([\tau,T],\ell^2)}^2 + 3(1+2c_1^2) \|\chi\|_{L^\infty(\mathbb{R},\ell^2)}^2 \right] \mathbb{E}(\|\zeta\|_r^2)  \right.\\
&\quad\left. +2\left[ 2(T-\tau) \left( \|F_0\|_{L^\infty([\tau,T],\ell^2)}^2 + (1+2c_1^2)\|\kappa\|_{L^\infty(\mathbb{R},\ell^2)}^2 \right) \right] \right\}\\
&\quad\cdot e^{2 \left[ 2+2\|\psi_2\|_{L^\infty}^2 + 2\|\psi_3\|_{L^\infty}^2+ 8\|L_F\|_{L^\infty([\tau,T],\ell^2)}^2+18(1+2c_1^2) \|\chi\|_{L^\infty(\mathbb{R},\ell^2)}^2 \right](T-\tau)}.
\end{aligned}
\]

This yields that for all $\tau\le t\le T$,
\[
\begin{aligned}
\mathbb{E}(\|u_t\|_r^2)
&\le \mathbb{E}\left( \sup_{\theta\le\tau-t} e^{2r\theta}\|u(t+\theta)\|^2 \right) + \mathbb{E}\left( \sup_{\tau-t\le\theta\le0} e^{2r\theta}\|u(t+\theta)\|^2 \right)  \\
&= e^{2r(\tau-t)} \mathbb{E}(\|\zeta\|_r^2) + \mathbb{E}\left( \sup_{\tau\le s\le t} e^{2r(s-t)}\|u(s)\|^2 \right)  \\
&\le e^{2r(\tau-t)} \mathbb{E}(\|\zeta\|_r^2) + \mathbb{E}\left( \sup_{\tau\le s\le t} \|u(s)\|^2 \right)  <  \infty.
\end{aligned}
\]

Consequently, $\mathcal{L}_{u_t}\in\mathcal{P}_2(\mathcal{C}_r)$ for all $\tau\le t\le T$. This completes the proof.
\end{proof}

\begin{rem}\label{remark2}
A similar argument to that in Step 1 of Proposition \ref{prop2} yields the following fourth-moment estimate. Assume \textbf{\textup{(H1)-(H4)}} and take an $\mathcal{F}_\tau$-measurable initial history $\zeta\in L^4(\Omega,\mathcal{C}_r)$. For every $T>\tau$, the strong solution $u$ of \eqref{eu3}--\eqref{eu4} satisfies $\mathbb{E} \left( \sup_{\tau\le t\le T}\|u_t\|_r^4 \right) < \infty $. In particular,
\[
u_t \in L^4(\Omega,\mathcal{C}_r),\,\,  \mathcal{L}_{u_t}\in\mathcal{P}_4(\mathcal{C}_r), \quad
\forall\, t\in[\tau,T].
\]
\end{rem}

The following proposition gives the existence and uniqueness of weak solutions for stochastic lattice system with infinite delay  \eqref{eu3}.

\begin{prop} \label{prop3}
For each initial distribution $\mu_\tau \in \mathcal{P}_2(\mathcal{C}_r)$, equation \eqref{eu3} admits a weak solution, unique in  law. The weak uniqueness means that if solutions $(\{u(t)\},\{W(t)\}_{t\ge\tau})$ and $(\{\tilde{u}(t)\},\{\tilde{W}(t)\}_{t\ge\tau})$ of \eqref{eu3} on the respective stochastic bases $(\Omega,\mathcal{F},\{\mathcal{F}_t\}_{t\ge\tau},\mathbb{P})$ and $(\tilde{\Omega},\tilde{\mathcal{F}},\{\tilde{\mathcal{F}}_t\}_{t\ge\tau},\tilde{\mathbb{P}})$. If their initial laws satisfy $\mathcal{L}_{u_\tau}|_{\mathbb{P}}=\mathcal{L}_{\tilde{u}_\tau}|_{\tilde{\mathbb{P}}}$, then $\mathcal{L}_{u(\cdot)}|_{\mathbb{P}}=\mathcal{L}_{\tilde{u}(\cdot)}|_{\tilde{\mathbb{P}}}$.
\end{prop}

\begin{proof}
The proof follows a similar manner to \cite{HRW}. We outline the key points as follows. Take weak solutions $(\{u(t)\},\{W(t)\}_{t\ge\tau})$ on $(\Omega,\mathcal{F},\{\mathcal{F}_t\}_{t\ge\tau},\mathbb{P})$ and $(\{\tilde{u}(t)\},\{\tilde{W}(t)\}_{t\ge\tau})$ on $(\tilde{\Omega},\tilde{\mathcal{F}},\{\tilde{\mathcal{F}}_t\}_{t\ge\tau},\tilde{\mathbb{P}})$ of system \eqref{eu3}. Suppose their initial laws satisfy $\mathcal{L}_{u_\tau}|_{\mathbb{P}}=\mathcal{L}_{\tilde{u}_\tau}|_{\tilde{\mathbb{P}}}$. To prove weak uniqueness, it is sufficient to prove that $\mathcal{L}_{u(\cdot)}|_{\mathbb{P}}=\mathcal{L}_{\tilde{u}(\cdot)}|_{\tilde{\mathbb{P}}}$. Notice that $\tilde{u}$ satisfies the following stochastic differential equation:
\be\label{eu10}
\begin{aligned}
&d\tilde{u}(t)+\vartheta A\tilde{u}(t)dt+\lambda\tilde{u}(t)dt\\
&=f(t,\tilde{u}(t),\mathcal{L}_{\tilde{u}(t)})dt + F(t,\tilde{u}_t,\mathcal{L}_{\tilde{u}(t)})dt + g(t)dt + \tilde{\sigma}(t,\tilde{u}(t),\tilde{u}_t,\mathcal{L}_{\tilde{u}(t)})d\tilde{W}(t).
\end{aligned}
\ee
Set $\mathcal{L}_{u(t)}|_{\mathbb{P}}=\mu_t$ and consider 
\be\label{eu11}
\begin{aligned}
&d\bar{u}(t)+\vartheta A\bar{u}(t)dt+\lambda\bar{u}(t)dt\\
&=f(t,\bar{u}(t),\mu_t)dt + F(t,\bar{u}_t,\mu_t)dt + g(t)dt + \tilde{\sigma}(t,\bar{u}(t),\bar{u}_t,\mu_t)d\tilde{W}(t),\quad \bar{u}_\tau=\tilde{u}_\tau.
\end{aligned}
\ee
By using the usual arguments, we find that equation \eqref{eu11} admits a unique strong solution. Then the Yamada--Watanabe theorem  gives weak uniqueness for \eqref{eu11}. In addition,
\[
\begin{aligned}
&du(t)+\vartheta Au(t)dt+\lambda u(t)dt\\
& = f(t,u(t),\mu_t)dt + F(t,u_t,\mu_t)dt + g(t)dt+\tilde{\sigma}(t,u(t),u_t,\mu_t)dW(t),\quad \mathcal{L}_{u_\tau}|_{\mathbb{P}}=\mathcal{L}_{\bar{u}_\tau}|_{\tilde{\mathbb{P}}}.
\end{aligned}
\]
It then follows that
\[
\mathcal{L}_{u(\cdot)}|_{\mathbb{P}}=\mathcal{L}_{\bar{u}(\cdot)}|_{\tilde{\mathbb{P}}}.
\]
In view of this fact, we rewrite \eqref{eu11} as
\[
\begin{aligned}
&d\bar{u}(t)+\vartheta A\bar{u}(t)dt+\lambda\bar{u}(t)dt\\
&=f(t,\bar{u}(t),\mathcal{L}_{\bar{u}(t)}|_{\tilde{\mathbb{P}}})dt + F(t,\bar{u}_t,\mathcal{L}_{\bar{u}(t)}|_{\tilde{\mathbb{P}}})dt + g(t)dt + \tilde{\sigma}(t,\bar{u}(t),\bar{u}_t,\mathcal{L}_{\bar{u}(t)}|_{\tilde{\mathbb{P}}})d\tilde{W}(t),\quad \bar{u}_\tau=\tilde{u}_\tau.
\end{aligned}
\]
Then by the strong uniqueness of equation \eqref{eu10}, we obtain $\tilde{u}=\bar{u}$. Therefore
\[
\mathcal{L}_{\tilde{u}(\cdot)}|_{\tilde{\mathbb{P}}}=\mathcal{L}_{\bar{u}(\cdot)}|_{\tilde{\mathbb{P}}}=\mathcal{L}_{u(\cdot)}|_{\mathbb{P}}.
\]
Then the proof of Proposition \ref{prop3} is complete.
\end{proof}

\section{Uniform Estimates}
\setcounter{equation}{0}

To construct the pullback measure attractor for \eqref{eu3}, we need bounds uniform in the time elapsed since initialization. The estimates below control moments and the parts of a
segment relevant to compactness.

Let $u(t,\tau-t,u_{\tau-t})$ be the solution of \eqref{eu3} with initial condition $u_{\tau-t}\in L^2(\Omega,\mathcal{F}_{\tau-t},\mathcal{C}_r)$. We start with a bound for the solution in $L^2(\Omega,\ell^2)$.

\begin{lem} \label{ue1}
Assume that \textbf{\textup{(H1)-(H4)}} and \eqref{L1} and \eqref{g1} hold. Fix $\tau\in\mathbb{R}$ and $D=\{D(t):t\in\mathbb{R}\}\in\mathcal{D}_0$. There is a time $T=T(\tau,D)>r$ such that for every $t\ge T$,  the solution $u$ of \eqref{eu3}-\eqref{eu4} satisfies
\be
\begin{aligned}
&\mathbb{E}\left( \|u(\tau,\tau-t,u_{\tau-t})\|^2 \right) + \mathbb{E}\int_{\tau-t}^{\tau} e^{\varepsilon(s-\tau)} \|u(s,\tau-t,u_{\tau-t})\|^2 ds \\
&\le  M_1 + M_1\int_{-\infty}^{\tau} e^{\varepsilon(s-\tau)} \left( \|g(s)\|^2+\|\psi_1(s)\|_1 \right) ds,
\end{aligned}
\ee
where $u_{\tau-t}\in  L^2(\Omega,\mathcal{F}_{\tau-t},\mathcal{C}_r)$  with
$\mathcal{L}_{u_{\tau-t}}\in D(\tau-t)$,  the constant $\varepsilon>0$ is as in \eqref{L2}, and the constant $M_1>0$ is independent of $\tau$ and  $D$.
\end{lem}

\begin{proof}
For any $u_\tau\in\mathcal{C}_r$, in this proof, $u(t)=u(t,\tau,u_\tau)$ denotes the solution of \eqref{eu3}--\eqref{eu4} started from $u_\tau$ at time $\tau$.
By the It\^{o} formula, for every $t\ge\tau$ we obtain
\be \label{e7}
\begin{aligned}
& \mathbb{E}\big(e^{\varepsilon t}\|u(t)\|^2\big) + 2\vartheta\mathbb{E}\int_\tau^t e^{\varepsilon s}\|Bu(s)\|^2 ds + (2\lambda-\varepsilon) \mathbb{E}\int_\tau^t e^{\varepsilon s}\|u(s)\|^2 ds  \\
= & e^{\varepsilon\tau}\mathbb{E}(\|u_\tau(0)\|^2) + 2\mathbb{E}\int_\tau^t e^{\varepsilon s} \big(f(s,u(s),\mathcal{L}_{u(s)}),u(s)\big) ds + 2\mathbb{E}\int_\tau^t e^{\varepsilon s} \big(F(s,u_s,\mathcal{L}_{u(s)}),u(s)\big) ds  \\
&+ 2\mathbb{E}\int_\tau^t e^{\varepsilon s}(g(s),u(s)) ds + \mathbb{E}\int_\tau^t e^{\varepsilon s} \big\| \widetilde{\sigma}(s,u(s),u_s,\mathcal{L}_{u(s)}) \big\|_{L_2(\ell^2,\ell^2)}^2 ds.
\end{aligned}
\ee

We estimate the right-hand side of \eqref{e7} term by term. For the second term, using \eqref{r} and \eqref{f5}, we have
\be \label{er12}
\begin{aligned}
&2\mathbb{E}\int_\tau^t e^{\varepsilon s} \big(f(s,u(s),\mathcal{L}_{u(s)}),u(s)\big) ds  \\
\le & -2\lambda_1 \mathbb{E}\left(\int_\tau^t e^{\varepsilon s}\|u(s)\|^2 ds\right) + 2\int_\tau^t e^{\varepsilon s}\|\psi_1(s)\|_1 ds  
 + 4\|\psi_1\|_{L^\infty(\mathbb{R},\ell^2)} \int_\tau^t e^{\varepsilon s}\mathbb{E}\|u(s)\|^2 ds.
\end{aligned}
\ee

For the third term, using \eqref{r} and \eqref{F4}, we have
\be \label{er13}
\begin{aligned}
&2\mathbb{E}\int_\tau^t e^{\varepsilon s} \big(F(s,u_s,\mathcal{L}_{u(s)}),u(s)\big) ds  \\
\le & \frac{4}{\lambda} \int_\tau^t e^{\varepsilon s}\|F_0(s)\|^2 ds + \frac{8\nu^{(2r)}}{\lambda(2r-\varepsilon)} \|L_F\|_{L^\infty(\mathbb{R},\ell^2)}^2 e^{\varepsilon\tau} \mathbb{E}(\|u_\tau\|_r^2)  \\
&+ \left[ \frac{8}{\lambda} \|L_F\|_{L^\infty(\mathbb{R},\ell^2)}^2 \big(1+\nu^{(\varepsilon)}\big) + \frac{\lambda}{2} \right] \mathbb{E}\int_\tau^t e^{\varepsilon s}\|u(s)\|^2 ds.
\end{aligned}
\ee

Here we use the following inequality for $t\ge\tau$:
\[
\begin{aligned}
&\int_\tau^t e^{\varepsilon s} \int_{-\infty}^0 \|u(s+\theta)\|^2\nu(d\theta) ds  \\
= & \int_\tau^t e^{\varepsilon s} \left[ \int_{-\infty}^{\tau-s} \|u(s+\theta)\|^2\nu(d\theta) + \int_{\tau-s}^0 \|u(s+\theta)\|^2\nu(d\theta) \right]ds   \\
= & \int_\tau^t e^{\varepsilon s} \left[ \int_{-\infty}^{\tau-s} e^{-2r(s+\theta-\tau)} e^{2r(s+\theta-\tau)} \|u_\tau(s+\theta-\tau)\|^2\nu(d\theta)  + \int_{\tau-s}^0  \|u(s+\theta)\|^2\nu(d\theta) \right]ds  \\
\le &  \|u_\tau\|_r^2  \int_\tau^t e^{\varepsilon s} \int_{-\infty}^{\tau-s} e^{-2r(s+\theta-\tau)}\nu(d\theta) ds + \int_\tau^t e^{\varepsilon s} \int_{\tau-s}^0 \|u(s+\theta)\|^2\nu(d\theta) ds  \\
\le & \|u_\tau\|_r^2 \int_\tau^t e^{(\varepsilon-2r)s} ds \int_{-\infty}^0 e^{-2r\theta}e^{2r\tau}\nu(d\theta) + \int_{\tau-t}^0 \left( \int_{\tau-\theta}^t e^{\varepsilon s}\|u(s+\theta)\|^2 ds \right)\nu(d\theta)  \\
\le & \frac{\nu^{(2r)}}{2r-\varepsilon} \|u_\tau\|_r^2e^{\varepsilon\tau} + \nu^{(\varepsilon)} \int_\tau^t e^{\varepsilon s}\|u(s)\|^2 ds.
\end{aligned}
\]

For the fourth term, we have
\be\label{er14}
2\mathbb{E}\int_\tau^t e^{\varepsilon s}(g(s),u(s)) ds
\le  \frac{1}{\lambda} \int_\tau^t e^{\varepsilon s}\|g(s)\|^2 ds + \lambda \int_\tau^t e^{\varepsilon s}\mathbb{E}\|u(s)\|^2 ds.
\ee

For the last term, \eqref{r} and \eqref{s4} give
\be \label{er15}
\begin{aligned}
&\mathbb{E}\int_\tau^t e^{\varepsilon s} \big\| \widetilde{\sigma} (s,u(s),u_s,\mathcal{L}_{u(s)}) \big\|_{L_2(\ell^2,\ell^2)}^2 ds \\
\le & 6\|\chi\|_{L^\infty(\mathbb{R},\ell^2)}^2 \big(2+\nu^{(\varepsilon)}\big) \int_\tau^t e^{\varepsilon s}\mathbb{E}\|u(s)\|^2 ds  \\
&+\frac{6\nu^{(2r)}}{2r-\varepsilon} \|\chi\|_{L^\infty(\mathbb{R},\ell^2)}^2 e^{\varepsilon\tau} \mathbb{E}(\|u_\tau\|_r^2) + 2\int_\tau^t e^{\varepsilon s}\|\kappa(s)\|^2 ds.
\end{aligned}
\ee

It then follows from \eqref{e7}--\eqref{er15} that
\be
\begin{aligned}
&\mathbb{E}\big(e^{\varepsilon t}\|u(t)\|^2\big) + 2\vartheta\mathbb{E}\int_\tau^t e^{\varepsilon s}\|Bu(s)\|^2 ds +(2\lambda+2\lambda_1-\varepsilon) \mathbb{E}\int_\tau^t e^{\varepsilon s}\|u(s)\|^2 ds   \\
\le & \left[ 1+ \frac{8\nu^{(2r)}}{\lambda(2r-\varepsilon)} \|L_F\|_{L^\infty(\mathbb{R},\ell^2)}^2 + \frac{6\nu^{(2r)}}{2r-\varepsilon} \|\chi\|_{L^\infty(\mathbb{R},\ell^2)}^2 \right] e^{\varepsilon\tau} \mathbb{E}(\|u_\tau\|_r^2)  \\
&+ \left[ 4\|\psi_1\|_{L^\infty(\mathbb{R},\ell^2)} + \frac{8}{\lambda} \|L_F\|_{L^\infty(\mathbb{R},\ell^2)}^2 \big(1+\nu^{(\varepsilon)}\big) + \frac{3\lambda}{2} + 6\|\chi\|_{L^\infty(\mathbb{R},\ell^2)}^2 \big(2+\nu^{(\varepsilon)}\big) \right] \int_\tau^t e^{\varepsilon s}\mathbb{E}\|u(s)\|^2 ds  \\
&+ 2\int_\tau^t e^{\varepsilon s}\|\psi_1(s)\|_1 ds + \frac{4}{\lambda} \int_\tau^t e^{\varepsilon s}\|F_0(s)\|^2 ds + \frac{1}{\lambda} \int_\tau^t e^{\varepsilon s}\|g(s)\|^2 ds + 2\int_\tau^t e^{\varepsilon s}\|\kappa(s)\|^2 ds.
\end{aligned}
\ee

In view of \eqref{L2}, we obtain for $t\ge\tau$,
\be \label{e9}
\begin{aligned}
&\mathbb{E}(\|u(t)\|^2) + 2\vartheta\mathbb{E}\int_\tau^t e^{\varepsilon(s-t)}\|Bu(s)\|^2 ds + \varepsilon\mathbb{E}\int_\tau^t e^{\varepsilon(s-t)}\|u(s)\|^2 ds \\
\le & \left[ 1+ \frac{8\nu^{(2r)}}{\lambda(2r-\varepsilon)} \|L_F\|_{L^\infty(\mathbb{R},\ell^2)}^2 + \frac{6\nu^{(2r)}}{2r-\varepsilon} \|\chi\|_{L^\infty(\mathbb{R},\ell^2)}^2 \right] e^{\varepsilon(\tau-t)} \mathbb{E}(\|u_\tau\|_r^2)  \\
&+ 2\int_\tau^t e^{\varepsilon(s-t)}\|\psi_1(s)\|_1 ds + \frac{4}{\lambda} \int_\tau^t e^{\varepsilon(s-t)}\|F_0(s)\|^2 ds  \\
&+ \frac{1}{\lambda} \int_\tau^t e^{\varepsilon(s-t)}\|g(s)\|^2 ds + 2\int_\tau^t e^{\varepsilon(s-t)}\|\kappa(s)\|^2 ds.
\end{aligned}
\ee

Substitute $\tau-t$ and $\tau$ for $\tau$ and $t$ in \eqref{e9}, respectively, we get
\be\label{e10}
\begin{aligned}
&\mathbb{E} \|u(\tau,\tau-t,u_{\tau-t})\|^2 + 2\vartheta\mathbb{E}\int_{\tau-t}^{\tau} e^{\varepsilon(s-\tau)} \|Bu(s,\tau-t,u_{\tau-t})\|^2 ds  \\
&\quad+ \varepsilon\mathbb{E}\int_{\tau-t}^{\tau} e^{\varepsilon(s-\tau)} \|u(s,\tau-t,u_{\tau-t})\|^2 ds  \\
\le & \left[ 1+ \frac{8\nu^{(2r)}}{\lambda(2r-\varepsilon)} \|L_F\|_{L^\infty(\mathbb{R},\ell^2)}^2 + \frac{6\nu^{(2r)}}{2r-\varepsilon} \|\chi\|_{L^\infty(\mathbb{R},\ell^2)}^2 \right] e^{-\varepsilon t} \mathbb{E}(\|u_{\tau-t}\|_r^2)  \\
&+ 2\int_{\tau-t}^{\tau} e^{\varepsilon(s-\tau)} \|\psi_1(s)\|_1 ds + \frac{4}{\lambda} \int_{\tau-t}^{\tau} e^{\varepsilon(s-\tau)} \|F_0(s)\|^2 ds  \\
&+ \frac{1}{\lambda} \int_{\tau-t}^{\tau} e^{\varepsilon(s-\tau)} \|g(s)\|^2 ds + 2\int_{\tau-t}^{\tau} e^{\varepsilon(s-\tau)} \|\kappa(s)\|^2 ds.
\end{aligned}
\ee

Since $\mathcal{L}_{u_{\tau-t}}\in D(\tau-t)$ and $D\in\mathcal{D}_0$, we have that
\[
e^{-\varepsilon t} \mathbb{E}(\|u_{\tau-t}\|_r^2)
\le  e^{-\varepsilon\tau} \left[ e^{\varepsilon(\tau-t)} \|D(\tau-t)\|_{\mathcal{P}_2(\mathcal{C}_r)}^2 \right]
\to  0
\]
as $t\to\infty$. In particular, a time $T=T(\tau,D)>r$ can be chosen so that, for $t\ge T$,
$
e^{-\varepsilon t} \mathbb{E}(\|u_{\tau-t}\|_r^2) \le 1.
$
Together with \eqref{e10}, by \eqref{g1}, for all $t\ge T$,  we obtain
\[
\begin{aligned}
&\mathbb{E}
\|u(\tau,\tau-t,u_{\tau-t})\|^2 + 2\vartheta\mathbb{E}\int_{\tau-t}^{\tau} e^{\varepsilon(s-\tau)} \|Bu(s,\tau-t,u_{\tau-t})\|^2 ds \\
&\quad+ \varepsilon\mathbb{E}\int_{\tau-t}^{\tau} e^{\varepsilon(s-\tau)} \|u(s,\tau-t,u_{\tau-t})\|^2 ds \\
\le & 1+ \frac{8\nu^{(2r)}}{\lambda(2r-\varepsilon)} \|L_F\|_{L^\infty(\mathbb{R},\ell^2)}^2 + \frac{6\nu^{(2r)}}{2r-\varepsilon} \|\chi\|_{L^\infty(\mathbb{R},\ell^2)}^2   \\
&+ 2\varepsilon^{-1} \left( \|\kappa\|_{L^\infty(\mathbb{R},\ell^2)}^2 + \frac{2}{\lambda} \|F_0\|_{L^\infty(\mathbb{R},\ell^2)}^2 \right)  \\
&+ 2\int_{-\infty}^{\tau} e^{\varepsilon(s-\tau)} \|\psi_1(s)\|_1 ds + \frac{1}{\lambda} \int_{-\infty}^{\tau} e^{\varepsilon(s-\tau)} \|g(s)\|^2 ds.
\end{aligned}
\]
The term containing $Bu$ is nonnegative and can be dropped, increasing $M_1$ if necessary.
This completes the proof of Lemma \ref{ue1}.
\end{proof}

We next derive the uniform estimates for segments of the solutions in $L^2(\Omega,\mathcal{C}_r)$.

\begin{lem} \label{ue2}
Assume that \textbf{\textup{(H1)-(H4)}} and \eqref{L1} and \eqref{g1} hold.  For every $\tau\in\mathbb{R}$  and $D=\{D(t):t\in\mathbb{R}\}\in\mathcal{D}_0$, one can choose $T=T(\tau,D)>r$ such that for all $t\ge T$, the solution $u$  of \eqref{eu3}-\eqref{eu4} satisfies
\be \label{e11}
\mathbb{E}\left( \|u_\tau(\cdot,\tau-t,u_{\tau-t})\|_r^2 \right)
\leq  M_2 + M_2 \int_{-\infty}^{\tau} e^{\varepsilon(s-\tau)} \left( \|g(s)\|^2+\|\psi_1(s)\|_1  \right)ds,
\ee
where $u_{\tau-t}\in L^2(\Omega,\mathcal{F}_{\tau-t},\mathcal{C}_r)$ with $\mathcal{L}_{u_{\tau-t}}\in D(\tau-t), \varepsilon>0$ is the same number as in \eqref{L2}, and the constant $M_2>0$ is  independent of $\tau$ and $D$.
\end{lem}

\begin{proof}
Write $u(t):=u(t,\tau-t,u_{\tau-t})$ for the solution of \eqref{eu3} started from $u_{\tau-t}$ at time $\tau-t$.
Apply It\^{o} formula to \eqref{eu3} and take the supremum and expectation. For $\varrho \ge \tau-t$, we obtain
\be\label{e12}
\begin{aligned}
& \mathbb{E}\left( \sup_{\tau-t\le\varrho\le \tau} e^{\varepsilon \varrho}\|u(\varrho)\|^2 \right) +(2\lambda-\varepsilon) \int_{\tau-t}^{\tau} e^{\varepsilon s}\mathbb{E}\|u(s)\|^2 ds \\
\le\ & 2e^{\varepsilon(\tau-t)} \mathbb{E}(\|u_{\tau-t}(0)\|^2) + 4\mathbb{E} \left(\sup_{\tau-t\le\varrho\le \tau} \int_{\tau-t}^{\varrho} e^{\varepsilon s} \big(f(s,u(s),\mathcal{L}_{u(s)}),u(s) \big) ds \right)  \\
& + 4\mathbb{E} \left(\sup_{\tau-t\le\varrho\le \tau} \int_{\tau-t}^{\varrho} e^{\varepsilon s} \big(F(s,u_s,\mathcal{L}_{u(s)}),u(s) \big) ds \right) \\
& + 4\mathbb{E} \left(\sup_{\tau-t\le\varrho\le \tau} \int_{\tau-t}^{\varrho} e^{\varepsilon s}(g(s),u(s)) ds \right) \\
& + 2\mathbb{E} \left(\sup_{\tau-t\le\varrho\le \tau} \int_{\tau-t}^{\varrho} e^{\varepsilon s} \big\| \widetilde{\sigma}(s,u(s),u_s,\mathcal{L}_{u(s)}) \big\|_{L_2(\ell^2,\ell^2)}^2 ds \right)  \\
& + 4\mathbb{E} \left(\sup_{\tau-t\le\varrho\le \tau} \left| \int_{\tau-t}^{\varrho} e^{\varepsilon s} \big(u(s),\widetilde{\sigma}(s,u(s),u_s,\mathcal{L}_{u(s)})dW(s) \big) \right| \right) .
\end{aligned}
\ee

We estimate each term on the right-hand side of \eqref{e12} separately. For the second term on the right-hand side of \eqref{e12}, by \eqref{r} and \eqref{f5} we have
\be \label{er16}
\begin{aligned}
& 4\mathbb{E} \left(\sup_{\tau-t\le\varrho\le \tau} \int_{\tau-t}^{\varrho} e^{\varepsilon s} \big(f(s,u(s),\mathcal{L}_{u(s)}),u(s) \big) ds \right) \\
\le\ & 4\int_{\tau-t}^{\tau} e^{\varepsilon s}\|\psi_1(s)\|_1 ds + 8\|\psi_1\|_{L^\infty(\mathbb{R},\ell^2)} \int_{\tau-t}^{\tau} e^{\varepsilon s} \mathbb{E}\|u(s)\|^2 ds .
\end{aligned}
\ee
For the third term on the right-hand side of \eqref{e12}, by \eqref{r} and \eqref{F4} we have
\be \label{er17}
\begin{aligned}
& 4\mathbb{E} \left(\sup_{\tau-t\le\varrho\le \tau} \int_{\tau-t}^{\varrho} e^{\varepsilon s} \big(F(s,u_s,\mathcal{L}_{u(s)}),u(s) \big) ds \right) \\
\le\ & 4\mathbb{E} \left(\int_{\tau-t}^{\tau} e^{\varepsilon s} \left[ \frac{1}{\lambda} \left(2\|F_0(s)\|^2 + 4\|L_F(s)\|^2 \left(\int_{-\infty}^0 \|u_s(\theta)\|^2\nu(d\theta) + \mathbb{E}\|u(s)\|^2 \right) \right) + \frac{\lambda}{4}\|u(s)\|^2 \right]ds \right) \\
\le\ & \frac{8}{\lambda} \int_{\tau-t}^{\tau} e^{\varepsilon s}\|F_0(s)\|^2 ds + \frac{16\nu^{(2r)}}{\lambda(2r-\varepsilon)} \|L_F\|_{L^\infty(\mathbb{R},\ell^2)}^2 e^{\varepsilon(\tau-t)} \mathbb{E}(\|u_{\tau-t}\|_r^2)  \\
& + \left[ \frac{16}{\lambda} \|L_F\|_{L^\infty(\mathbb{R},\ell^2)}^2 \big(1+\nu^{(\varepsilon)}\big) +\lambda \right] \int_{\tau-t}^{\tau}  e^{\varepsilon s} \mathbb{E}\|u(s)\|^2 ds.
\end{aligned}
\ee

Here we use
\[
\begin{aligned}
& \int_{\tau-t}^{\tau} e^{\varepsilon s} \int_{-\infty}^0 \|u(s+\theta)\|^2\nu(d\theta)ds  \\
=\ & \int_{\tau-t}^{\tau} e^{\varepsilon s} \left[ \int_{-\infty}^{\tau-t-s} \|u(s+\theta)\|^2\nu(d\theta) + \int_{\tau-t-s}^0 \|u(s+\theta)\|^2\nu(d\theta) \right]ds  \\
=\ & \int_{\tau-t}^{\tau} e^{\varepsilon s} \left[ \int_{-\infty}^{\tau-t-s} \|u_{\tau-t}(s+\theta-\tau+t)\|^2\nu(d\theta) + \int_{\tau-t-s}^0 \|u(s+\theta)\|^2\nu(d\theta) \right]ds  \\
\le\ & \|u_{\tau-t}\|_r^2 \int_{\tau-t}^{\tau} e^{\varepsilon s} \int_{-\infty}^{\tau-t-s} e^{-2r(s+\theta-\tau+t)} \nu(d\theta)ds + \int_{\tau-t}^{\tau} e^{\varepsilon s} \int_{\tau-t-s}^0 \|u(s+\theta)\|^2\nu(d\theta)ds  \\
\le\ & \frac{\nu^{(2r)}}{2r-\varepsilon} e^{\varepsilon(\tau-t)} \|u_{\tau-t}\|_r^2  + \nu^{(\varepsilon)} \int_{\tau-t}^{\tau} e^{\varepsilon s}\|u(s)\|^2ds.
\end{aligned}
\]

For the fourth term on the right-hand side of \eqref{e12}, we have
\be\label{er18}
\begin{aligned}
 4\mathbb{E} \left( \sup_{\tau-t\le\varrho\le\tau} \int_{\tau-t}^{\varrho} e^{\varepsilon s}(g(s),u(s))ds  \right)
\le\  \frac{8}{\lambda} \int_{\tau-t}^{\tau} e^{\varepsilon s}\|g(s)\|^2ds + \frac{\lambda}{2}  \int_{\tau-t}^{\tau} e^{\varepsilon s}  \mathbb{E}\|u(s)\|^2ds.
\end{aligned}
\ee

For the fifth term on the right-hand side of \eqref{e12}, by \eqref{s4} we have
\be\label{er19}
\begin{aligned}
& 2\mathbb{E} \left( \sup_{\tau-t\le\varrho\le \tau} \int_{\tau-t}^{\varrho} e^{\varepsilon s} \big\| \widetilde{\sigma}(s,u(s),u_s,\mathcal{L}_{u(s)}) \big\|_{L_2(\ell^2,\ell^2)}^2ds \right)  \\
\le\ & 12\|\chi\|_{L^\infty(\mathbb{R},\ell^2)}^2 \big(2+\nu^{(\varepsilon)}\big) \int_{\tau-t}^{\tau} e^{\varepsilon s}\mathbb{E}\|u(s)\|^2ds  \\
& + \frac{12\nu^{(2r)}}{2r-\varepsilon} \|\chi\|_{L^\infty(\mathbb{R},\ell^2)}^2 e^{\varepsilon(\tau-t)} \mathbb{E}\|u_{\tau-t}\|_r^2  + 4\int_{\tau-t}^{\tau} e^{\varepsilon s}\|\kappa(s)\|^2ds.
\end{aligned}
\ee

For the last term on the right-hand side of \eqref{e12}, by the BDG inequality and \eqref{er19}, we have
\be\label{er20}
\begin{aligned}
& 4\mathbb{E} \left( \sup_{\tau-t\le\varrho\le \tau} \left| \int_{\tau-t}^{\varrho} e^{\varepsilon s} \big( u(s), \widetilde{\sigma} (s,u(s),u_s,\mathcal{L}_{u(s)})dW(s) \big) \right| \right)  \\
\le\ & 4c_1\mathbb{E} \left[ \sup_{\tau-t\le\varrho\le\tau} e^{\varepsilon\varrho}\|u(\varrho)\|^2  \cdot \int_{\tau-t}^{\tau} e^{\varepsilon s} \big\| \widetilde{\sigma} (s,u(s),u_s,\mathcal{L}_{u(s)}) \big\|_{L_2(\ell^2,\ell^2)}^2ds \right]^\frac{1}{2}  \\
\le\ & \frac{1}{2} \mathbb{E} \left( \sup_{\tau-t\le\varrho\le\tau} e^{\varepsilon\varrho}\|u(\varrho)\|^2 \right) + 8c_1^2 \mathbb{E} \left(\int_{\tau-t}^{\tau} e^{\varepsilon s} \big\| \widetilde{\sigma}(s,u(s),u_s,\mathcal{L}_{u(s)}) \big\|_{L_2(\ell^2,\ell^2)}^2ds \right)  \\
\le\ & \frac{1}{2} \mathbb{E} \left( \sup_{\tau-t\le\varrho\le\tau} e^{\varepsilon\varrho}\|u(\varrho)\|^2 \right) + 48c_1^2 \|\chi\|_{L^\infty(\mathbb{R},\ell^2)}^2 \big(2+\nu^{(\varepsilon)}\big) \int_{\tau-t}^{\tau} e^{\varepsilon s} \mathbb{E}\|u(s)\|^2ds  \\
& + \frac{48c_1^2\nu^{(2r)}}{2r-\varepsilon} \|\chi\|_{L^\infty(\mathbb{R},\ell^2)}^2 e^{\varepsilon(\tau-t)} \mathbb{E}(\|u_{\tau-t}\|_r^2) + 16c_1^2 \int_{\tau-t}^{\tau} e^{\varepsilon s}\|\kappa(s)\|^2ds.
\end{aligned}
\ee

By \eqref{e12}--\eqref{er20}, we obtain
\[
\begin{aligned}
&\mathbb{E}\left( \sup_{\tau-t\le\varrho\le\tau} e^{\varepsilon\varrho}\|u(\varrho)\|^2 \right) + (2\lambda-\varepsilon) \int_{\tau-t}^{\tau} e^{\varepsilon s} \mathbb{E}\|u(s)\|^2ds  \\
\le\ & \frac{1}{2} \mathbb{E}\left( \sup_{\tau-t\le\varrho\le\tau} e^{\varepsilon\varrho}\|u(\varrho)\|^2 \right)  \\
& + \left[ 2+ \frac{16\nu^{(2r)}}{\lambda(2r-\varepsilon)} \|L_F\|_{L^\infty(\mathbb{R},\ell^2)}^2  +  \frac{12\nu^{(2r)}}{2r-\varepsilon} \|\chi\|_{L^\infty(\mathbb{R},\ell^2)}^2 (1+4c_1^2) \right]  
  e^{\varepsilon(\tau-t)}  \mathbb{E}(\|u_{\tau-t}\|_r^2)  \\
& + \left[ 8\|\psi_1\|_{L^\infty(\mathbb{R},\ell^2)} + \frac{16}{\lambda} \|L_F\|_{L^\infty(\mathbb{R},\ell^2)}^2 \big(1+\nu^{(\varepsilon)}\big) + \frac{3\lambda}{2} \right.  \\
&\qquad\left.  + 12\|\chi\|_{L^\infty(\mathbb{R},\ell^2)}^2  \big(2+\nu^{(\varepsilon)}\big) (1+4c_1^2)  \right]  \int_{\tau-t}^{\tau} e^{\varepsilon s}  \mathbb{E}\|u(s)\|^2ds   \\
& + 4\int_{\tau-t}^{\tau} e^{\varepsilon s}\|\psi_1(s)\|_1ds + \frac{8}{\lambda} \int_{\tau-t}^{\tau} e^{\varepsilon s}\|F_0(s)\|^2ds  \\
& + \frac{8}{\lambda} \int_{\tau-t}^{\tau} e^{\varepsilon s}\|g(s)\|^2ds + 4(1+4c_1^2) \int_{\tau-t}^{\tau} e^{\varepsilon s}\|\kappa(s)\|^2ds.
\end{aligned}
\]

Together with \eqref{L1}, we have
\be\label{e13}
\begin{aligned}
& \mathbb{E}\left( \sup_{\tau-t\le\varrho\le\tau} e^{\varepsilon\varrho}\|u(\varrho)\|^2 \right)  \\
\le\ & 2\left[ 2+ \frac{16\nu^{(2r)}}{\lambda(2r-\varepsilon)} \|L_F\|_{L^\infty(\mathbb{R},\ell^2)}^2 + \frac{12\nu^{(2r)}}{2r-\varepsilon} \|\chi\|_{L^\infty(\mathbb{R},\ell^2)}^2 (1+4c_1^2) \right] e^{\varepsilon(\tau-t)} \mathbb{E}(\|u_{\tau-t}\|_r^2)  \\
& + 8\int_{\tau-t}^{\tau} e^{\varepsilon s}\|\psi_1(s)\|_1ds + \frac{16}{\lambda} \int_{\tau-t}^{\tau} e^{\varepsilon s}\|F_0(s)\|^2ds   \\
& + \frac{16}{\lambda} \int_{\tau-t}^{\tau} e^{\varepsilon s}\|g(s)\|^2ds + 8(1+4c_1^2) \int_{\tau-t}^{\tau} e^{\varepsilon s}\|\kappa(s)\|^2ds.
\end{aligned}
\ee

Since $\mathcal{L}_{u_{\tau-t}}\in D(\tau-t)$ and $D\in\mathcal{D}_0$, we find that
\[
\begin{aligned}
e^{-\varepsilon t}  \mathbb{E}(\|u_{\tau-t}\|_r^2)
&= e^{-\varepsilon\tau} e^{\varepsilon(\tau-t)}  \mathbb{E}(\|u_{\tau-t}\|_r^2)
\le  e^{-\varepsilon\tau}  e^{\varepsilon(\tau-t)}  \|D(\tau-t)\|_{\mathcal{P}_2(\mathcal{C}_r)}^2    \longrightarrow  0
\end{aligned}
\]
as $t\to\infty$. So we can choose a $T=T(\tau,D)>r$ such that, for $t\ge T$,
\be \label{ee1}
e^{-\varepsilon t} \mathbb{E}(\|u_{\tau-t}\|_r^2)  < 1.
\ee

Multiply \eqref{e13} by $e^{-\varepsilon\tau}$ and take $t\ge T$. With \eqref{ee1}, this gives
\[
\begin{aligned}
& e^{-\varepsilon\tau} \mathbb{E}\left( \sup_{\tau-t\le\varrho\le\tau} e^{\varepsilon\varrho}\|u(\varrho)\|^2 \right)  \\
\le\ & 2\left[ 2+ \frac{16\nu^{(2r)}}{\lambda(2r-\varepsilon)} \|L_F\|_{L^\infty(\mathbb{R},\ell^2)}^2 + \frac{12\nu^{(2r)}}{2r-\varepsilon} \|\chi\|_{L^\infty(\mathbb{R},\ell^2)}^2 (1+4c_1^2) \right] + \frac{16}{\lambda\varepsilon} \|F_0\|_{L^\infty(\mathbb{R},\ell^2)}^2  \\
& + 8\int_{-\infty}^{\tau} e^{\varepsilon(s-\tau)} \|\psi_1(s)\|_1ds + \frac{16}{\lambda} \int_{-\infty}^{\tau} e^{\varepsilon(s-\tau)} \|g(s)\|^2ds + \frac{8(1+4c_1^2)}{\varepsilon} \|\kappa\|_{L^\infty(\mathbb{R},\ell^2)}^2.
\end{aligned}
\]

We also have
\[
\begin{aligned}
\mathbb{E}(\|u_\tau\|_r^2 ) 
&\le  \mathbb{E}\left(  \sup_{-\infty<\theta\le-t} e^{2r\theta}\|u(\tau+\theta)\|^2 \right) + \mathbb{E}\left( \sup_{-t<\theta\le0} e^{\varepsilon\theta}\|u(\tau+\theta)\|^2 \right)  \\
& = e^{-2rt} \mathbb{E}\left( \sup_{-\infty<\theta\le0} e^{2r\theta}\|u_{\tau-t}(\theta)\|^2 \right) + e^{-\varepsilon\tau} \mathbb{E}\left( \sup_{\tau-t\le\varrho\le\tau} e^{\varepsilon\varrho}\|u(\varrho)\|^2 \right)  \\
& = e^{-2rt} \mathbb{E}(\|u_{\tau-t}\|_r^2) + e^{-\varepsilon\tau} \mathbb{E}\left( \sup_{\tau-t\le \varrho \le \tau} e^{\varepsilon\varrho}\|u(\varrho)\|^2  \right).
\end{aligned}
\]

Since $\varepsilon<2r$ and $ e^{-\varepsilon t} \mathbb{E}(\|u_{\tau-t}\|_r^2)  <  1$, for $t\ge T$, we further have
\[
e^{-2rt}  \mathbb{E}(\|u_{\tau-t}\|_r^2) 
= e^{-(2r-\varepsilon)t} \left( e^{-\varepsilon t} \mathbb{E}\|u_{\tau-t}\|_r^2 \right)
\le  1.
\]

After increasing $M_2$ if needed, the segment estimate becomes
\[
\mathbb{E}\left( \|u_\tau(\cdot,\tau-t,u_{\tau-t})\|_r^2 \right)
\le  M_2 + M_2\int_{-\infty}^{\tau} e^{\varepsilon(s-\tau)} \left( \|g(s)\|^2+\|\psi_1(s)\|_1  \right)ds.
\]
This completes the proof of Lemma \ref{ue2}.
\end{proof}

The next estimate controls the spatial tails of the segments. These estimates  will play a key role in proving the asymptotic  compactness of the distributions of solutions.

\begin{lem} \label{ue3}
Assume that \textbf{\textup{(H1)-(H4)}}, \eqref{L1} and \eqref{g1} hold. Then for any $\delta>0$, $\rho>0$, $\tau\in\mathbb{R}$ and $D=\{D(t):t\in\mathbb{R}\}\in\mathcal{D}_0$, there exist $T=T(\delta,\rho,\tau,D)>\max\{r,\rho\}$ and $N=N(\delta,\rho,\tau)\in\mathbb{N}^+$ such that,  for all $t\ge T$ and $n\ge N$, the solution $u$ of \eqref{eu3}-\eqref{eu4} satisfies
\[
\mathbb{E}\left( \sup_{\tau-\rho\le\varrho\le\tau} \sum_{|i|\ge n} |u_i(\varrho,\tau-t,u_{\tau-t})|^2  \right)   <  \delta,
\]
where $u_{\tau-t} \in  L^2(\Omega,\mathcal{F}_{\tau-t},\mathcal{C}_r)$ with $\mathcal{L}_{u_{\tau-t}} \in D(\tau-t)$.
\end{lem}

\begin{proof}
Choose a smooth function $\varphi:\mathbb{R}\to[0,1]$ satisfying
\be \label{jie}
\varphi(s)=0\ \text{for}\ |s|\le1;
\qquad
\varphi(s)=1\ \text{for}\ |s|\ge2.
\ee
For $n\in\mathbb{N}$, let $ \varphi_n= \left( \varphi\left(\frac{i}{n}\right) \right)_{i\in\mathbb{Z}} $ and $ \varphi_nu= \left( \varphi\left(\frac{i}{n}\right)u_i \right)_{i\in\mathbb{Z}} $ for $u=(u_i)_{i\in\mathbb{Z}}$. For convenience, in what follows, $u(s):=u(s,\tau-t,u_{\tau-t})$ denotes the solution of \eqref{eu3}--\eqref{eu4} started from $u_{\tau-t}$ at $\tau-t$.

By using \eqref{eu3}, we have
\[
\begin{aligned}
&d(\varphi_nu(s)) +\vartheta\varphi_nAu(s)ds +\lambda(\varphi_nu(s))ds \\
=&\Big( \varphi_nf(s,u(s),\mathcal{L}_{u(s)}) +\varphi_nF(s,u_s,\mathcal{L}_{u(s)}) +\varphi_ng(s) \Big)ds + \varphi_n\widetilde{\sigma} (s,u(s),u_s,\mathcal{L}_{u(s)})dW(s).
\end{aligned}
\]

Applying the It\^{o} formula, we get for all  $\varrho\ge\tau-t$,
\be\label{e14}
\begin{aligned}
& e^{\varepsilon\varrho}\|\varphi_nu(\varrho)\|^2 + 2\vartheta \int_{\tau-t}^{\varrho}e^{\varepsilon s}\big(Bu(s),B(\varphi_n^2u(s))\big)ds+(2\lambda-\varepsilon)\int_{\tau-t}^{\varrho}e^{\varepsilon s}\|\varphi_nu(s)\|^2ds  \\
= & e^{\varepsilon(\tau-t)} \|\varphi_nu_{\tau-t}(0)\|^2+ 2\int_{\tau-t}^{\varrho} e^{\varepsilon s}\big( \varphi_nf(s,u(s),\mathcal{L}_{u(s)}), \varphi_nu(s) \big)ds  \\
& +2\int_{\tau-t}^{\varrho}e^{\varepsilon s} \big(\varphi_nF(s,u_s,\mathcal{L}_{u(s)}),\varphi_nu(s)\big)ds+ 2\int_{\tau-t}^{\varrho} e^{\varepsilon s} (\varphi_ng(s),\varphi_nu(s))ds   \\
& +\int_{\tau-t}^{\varrho}e^{\varepsilon s}\big\|\varphi_n\widetilde{\sigma}(s,u(s),u_s,\mathcal{L}_{u(s)})\big\|_{L_2(\ell^2,\ell^2)}^2ds  \\
& +2\int_{\tau-t}^{\varrho}e^{\varepsilon s}\big(\varphi_n^2u(s),\widetilde{\sigma}(s,u(s),u_s,\mathcal{L}_{u(s)})dW(s)\big), \qquad \mathbb{P} \text{-a.s.}
\end{aligned}
\ee

In view of the fact that
\[
\begin{aligned}
\big(Bu(s),B(\varphi_n^2u(s))\big)
= &\sum_{i\in\mathbb{Z}}\varphi\left(\frac{i+1}{n}\right)^2\big(u_{i+1}(s)-u_i(s)\big)^2  \\
& +\sum_{i\in\mathbb{Z}}\left[\varphi\left(\frac{i+1}{n}\right)^2 - \varphi\left(\frac{i}{n}\right)^2\right]  \cdot \big(u_{i+1}(s)-u_i(s)\big)u_i(s),
\end{aligned}
\]
taking the supremum and expectation in \eqref{e14} yields
\be\label{e15}
\begin{aligned}
&\mathbb{E}\left( \sup_{\tau-t\le\varrho\le\tau} e^{\varepsilon\varrho} \|\varphi_nu(\varrho)\|^2 \right)   + (2\lambda-\varepsilon) \int_{\tau-t}^{\tau} e^{\varepsilon s} \mathbb{E}\|\varphi_nu(s)\|^2ds \\
\le &2e^{\varepsilon(\tau-t)} \mathbb{E}(\|\varphi_nu_{\tau-t}(0)\|^2)  \\
& +4\vartheta\mathbb{E} \left(\sup_{\tau-t\le\varrho\le\tau}\int_{\tau-t}^{\varrho}e^{\varepsilon s}\sum_{i\in\mathbb{Z}} \left[\varphi\left(\frac{i+1}{n}\right)^2 -  \varphi\left(\frac{i}{n}\right)^2\right]   
 \big(u_{i+1}(s)-u_i(s)\big)u_i(s)ds \right)  \\
& +4\mathbb{E} \left(\sup_{\tau-t\le\varrho\le\tau}\int_{\tau-t}^{\varrho}e^{\varepsilon s}\big(\varphi_nf(s,u(s),\mathcal{L}_{u(s)}),\varphi_nu(s)\big)ds \right)  \\
& +4\mathbb{E} \left(\sup_{\tau-t\le\varrho\le\tau}\int_{\tau-t}^{\varrho}e^{\varepsilon s}\big(\varphi_nF(s,u_s,\mathcal{L}_{u(s)}),\varphi_nu(s)\big)ds \right)  \\
& +4\mathbb{E} \left(\sup_{\tau-t\le\varrho\le\tau}\int_{\tau-t}^{\varrho}e^{\varepsilon s}(\varphi_ng(s),\varphi_nu(s))ds \right)  \\
& +2\mathbb{E} \left(\sup_{\tau-t\le\varrho\le\tau}\int_{\tau-t}^{\varrho}e^{\varepsilon s}\big\|\varphi_n\widetilde{\sigma}(s,u(s),u_s,\mathcal{L}_{u(s)})\big\|_{L_2(\ell^2,\ell^2)}^2ds  \right) \\
& +4\mathbb{E} \left(\sup_{\tau-t\le\varrho\le\tau}\left|\int_{\tau-t}^{\varrho}e^{\varepsilon s}\big(\varphi_n^2u(s),\widetilde{\sigma}(s,u(s),u_s,\mathcal{L}_{u(s)})dW(s)\big)\right| \right).
\end{aligned}
\ee

We now estimate each term on the right-hand side of \eqref{e15} individually. For the second term on the right-hand side of \eqref{e15}, we have
\be\label{er21}
\begin{aligned}
& 4\vartheta\mathbb{E} \left(\sup_{\tau-t\le\varrho\le\tau}\int_{\tau-t}^{\varrho}e^{\varepsilon s} \sum_{i\in\mathbb{Z}}\left[\varphi\left(\frac{i+1}{n}\right)^2 - \varphi\left(\frac{i}{n}\right)^2 \right] \big(u_{i+1}(s)-u_i(s)\big)u_i(s)ds \right) \\
\le & 16\vartheta c_0n^{-1}\int_{\tau-t}^{\tau}e^{\varepsilon s} \mathbb{E}\|u(s)\|^2ds,
\end{aligned}
\ee
where $c_0$ is a constant such that  $|\varphi'(s)|\le c_0$ for all $s\in\mathbb{R}$.

For the third term on the right-hand side of \eqref{e15},  by \eqref{f1} we have
\be\label{er22}
\begin{aligned}
&4\mathbb{E} \left(\sup_{\tau-t\le\varrho\le\tau} \int_{\tau-t}^{\varrho} e^{\varepsilon s} \big( \varphi_nf(s,u(s),\mathcal{L}_{u(s)}), \varphi_nu(s) \big)ds \right)  \\
\le & 4\int_{\tau-t}^{\tau} e^{\varepsilon s} \sum_{|i|\ge n} |\psi_{1,i}(s)|ds + 8\|\psi_1\|_{L^\infty(\mathbb{R},\ell^2)} \int_{\tau-t}^{\tau} e^{\varepsilon s} \mathbb{E}\|\varphi_nu(s)\|^2ds.
\end{aligned}
\ee
For the fourth term on the right-hand side of \eqref{e15},  by \eqref{F4} we have
\be\label{er23}
\begin{aligned}
& 4\mathbb{E} \left(\sup_{\tau-t\le\varrho\le\tau} \int_{\tau-t}^{\varrho} e^{\varepsilon s} \big( \varphi_nF(s,u_s,\mathcal{L}_{u(s)}), \varphi_nu(s) \big)ds \right)  \\
\le & \lambda \mathbb{E} \int_{\tau-t}^{\tau} e^{\varepsilon s} \|\varphi_nu(s)\|^2ds + \frac{4}{\lambda} \mathbb{E} \int_{\tau-t}^{\tau} e^{\varepsilon s} \| \varphi_nF(s,u_s,\mathcal{L}_{u(s)}) \|^2ds    \\
\le & \frac{8}{\lambda} \int_{\tau-t}^{\tau}e^{\varepsilon s}\sum_{|i|\ge n}|F_{0,i}(s)|^2ds 
 +  \left[ \lambda +\frac{16}{\lambda} \|L_F\|_{L^\infty(\mathbb{R},\ell^2)}^2 \big(1+\nu^{(\varepsilon)} \big) \right] \int_{\tau-t}^{\tau} e^{\varepsilon s} \mathbb{E}\|\varphi_nu(s)\|^2ds   \\
& + \frac{16\nu^{(2r)}}{\lambda(2r-\varepsilon)} \|L_F\|_{L^\infty(\mathbb{R},\ell^2)}^2 e^{\varepsilon(\tau-t)}  \mathbb{E}\|\varphi_nu_{\tau-t}\|_r^2.
\end{aligned}
\ee
For the fifth term on the right-hand side of \eqref{e15}, we have
\be\label{er24}
\begin{aligned}
& 4\mathbb{E} \left( \sup_{\tau-t\le\varrho\le\tau} \int_{\tau-t}^{\varrho} e^{\varepsilon s} (\varphi_ng(s),\varphi_nu(s))ds \right) \\
\le & \frac{8}{\lambda} \int_{\tau-t}^{\tau} e^{\varepsilon s} \sum_{|i|\ge n}|g_i(s)|^2ds + \frac{\lambda}{2} \int_{\tau-t}^{\tau} e^{\varepsilon s} \mathbb{E}\|\varphi_nu(s)\|^2ds.
\end{aligned}
\ee

To estimate the sixth term on the right-hand side of \eqref{e15}, use \eqref{s2} and the following inequality for $u=(u_i)_{i\in\mathbb{Z}}\in\ell^2$, $\phi =(\phi_i)_{i\in\mathbb{Z}}\in\mathcal{C}_r$ and $\mu=(\mu_i)_{i\in\mathbb{Z}}\in\mathcal{L}^2$,
\[
\begin{aligned}
& \|\varphi_n\widetilde{\sigma}(s,u,\phi,\mu)\|_{L_2(\ell^2,\ell^2)}^2  \\
\le & 6\|\chi(s)\|^2 \left( \|\varphi_nu\|^2 + \int_{-\infty}^0 \|\varphi_n\phi(\theta)\|^2\nu(d\theta) + \sum_{i\in\mathbb{Z}} \varphi^2\left(\frac{i}{n}\right) \mathbb{W}_2^\mathbb{R}(\mu_i,\delta_0)^2 \right) + 2\|\varphi_n\kappa(s)\|^2.
\end{aligned}
\]

This implies that
\be\label{er25}
\begin{aligned}
& 2\mathbb{E} \left( \sup_{\tau-t\le\varrho\le\tau}\int_{\tau-t}^{\varrho}e^{\varepsilon s}\|\varphi_n\widetilde{\sigma}(s,u(s),u_s,\mathcal{L}_{u(s)})\|_{L_2(\ell^2,\ell^2)}^2ds \right) \\
\le & 12\|\chi\|_{L^\infty(\mathbb{R},\ell^2)}^2\big(2+\nu^{(\varepsilon)}\big) \int_{\tau-t}^{\tau} e^{\varepsilon s} \mathbb{E}\|\varphi_nu(s)\|^2ds  \\
& +\frac{12\nu^{(2r)}}{2r-\varepsilon}\|\chi\|_{L^\infty(\mathbb{R},\ell^2)}^2 e^{\varepsilon(\tau-t)} \mathbb{E}(\|\varphi_nu_{\tau-t}\|_r^2)  + 4\int_{\tau-t}^{\tau} e^{\varepsilon s} \sum_{|i|\ge n}|\kappa_i(s)|^2ds.
\end{aligned}
\ee

For the last term on the right-hand side of \eqref{e15}, by the BDG inequality and \eqref{er25}, we have
\be\label{er26}
\begin{aligned}
& 4\mathbb{E} \left(\sup_{\tau-t\le\varrho\le\tau} \left| \int_{\tau-t}^{\varrho} e^{\varepsilon s} \big( \varphi_n^2u(s), \widetilde{\sigma}(s,u(s),u_s,\mathcal{L}_{u(s)})dW(s) \big) \right| \right) \\
\le & \frac{1}{2} \mathbb{E}\left( \sup_{\tau-t\le\varrho\le\tau} e^{\varepsilon\varrho} \|\varphi_nu(\varrho)\|^2 \right) + 48c_1^2 \|\chi\|_{L^\infty(\mathbb{R},\ell^2)}^2 \big(2+\nu^{(\varepsilon)}\big) \int_{\tau-t}^{\tau} e^{\varepsilon s} \mathbb{E}\|\varphi_nu(s)\|^2ds  \\
& + \frac{48c_1^2\nu^{(2r)}}{2r-\varepsilon} \|\chi\|_{L^\infty(\mathbb{R},\ell^2)}^2 e^{\varepsilon(\tau-t)} \mathbb{E}(\|\varphi_nu_{\tau-t}\|_r^2) + 16c_1^2 \int_{\tau-t}^{\tau} e^{\varepsilon s}  \sum_{|i|\ge n}|\kappa_i(s)|^2ds.
\end{aligned}
\ee

Substitution of \eqref{e15}--\eqref{er26} now gives
\[
\begin{aligned}
& \mathbb{E}\left( \sup_{\tau-t\le\varrho\le\tau} e^{\varepsilon\varrho} \|\varphi_nu(\varrho)\|^2 \right) +  (2\lambda-\varepsilon) \int_{\tau-t}^{\tau} e^{\varepsilon s} \mathbb{E}\|\varphi_nu(s)\|^2ds  \\
\le & \frac{1}{2} \mathbb{E}\left( \sup_{\tau-t\le\varrho\le\tau} e^{\varepsilon\varrho} \|\varphi_nu(\varrho)\|^2 \right) + 16\vartheta c_0n^{-1} \int_{\tau-t}^{\tau} e^{\varepsilon s} \mathbb{E}\|u(s)\|^2ds   \\
& + \left[ 2+ \frac{16\nu^{(2r)}}{\lambda(2r-\varepsilon)} \|L_F\|_{L^\infty(\mathbb{R},\ell^2)}^2 + \frac{12\nu^{(2r)}}{2r-\varepsilon} \|\chi\|_{L^\infty(\mathbb{R},\ell^2)}^2 (1+4c_1^2) \right] e^{\varepsilon(\tau-t)} \mathbb{E}(\|\varphi_nu_{\tau-t}\|_r^2)   \\
& + \left[ 8\|\psi_1\|_{L^\infty(\mathbb{R},\ell^2)} + \frac{16}{\lambda} \|L_F\|_{L^\infty(\mathbb{R},\ell^2)}^2 \big(1+\nu^{(\varepsilon)}\big) + \frac{3\lambda}{2}
\right.
\\
&\left.
\qquad+ 12\|\chi\|_{L^\infty(\mathbb{R},\ell^2)}^2  \big(2+\nu^{(\varepsilon)}\big) (1+4c_1^2) \right] \int_{\tau-t}^{\tau} e^{\varepsilon s} \mathbb{E}\|\varphi_nu(s)\|^2ds  \\
& + 4\int_{\tau-t}^{\tau} e^{\varepsilon s} \sum_{|i|\ge n}|\psi_{1,i}(s)|ds + \frac{8}{\lambda} \int_{\tau-t}^{\tau} e^{\varepsilon s} \sum_{|i|\ge n}|F_{0,i}(s)|^2ds  \\
& + \frac{8}{\lambda} \int_{\tau-t}^{\tau} e^{\varepsilon s} \sum_{|i|\ge n}|g_i(s)|^2ds + 4(1+4c_1^2) \int_{\tau-t}^{\tau} e^{\varepsilon s} \sum_{|i|\ge n}|\kappa_i(s)|^2ds.
\end{aligned}
\]

By condition \eqref{L1} and Lemma \ref{ue1}, there exist $b_1=b_1(\tau)>0$ and $T_1=T_1(\tau,D)>\max\{r,\rho\}$ such that for all $t\geq T_1$,
\[
\begin{aligned}
& \mathbb{E}\left( \sup_{\tau-\rho\le\varrho\le\tau} e^{\varepsilon\varrho} \|\varphi_nu(\varrho)\|^2 \right)   \\
\le & 2\left[ 2+ \frac{16\nu^{(2r)}}{\lambda(2r-\varepsilon)} \|L_F\|_{L^\infty(\mathbb{R},\ell^2)}^2 + \frac{12\nu^{(2r)}}{2r-\varepsilon} \|\chi\|_{L^\infty(\mathbb{R},\ell^2)}^2 (1+4c_1^2) \right] e^{\varepsilon(\tau-t)} \mathbb{E}(\|\varphi_nu_{\tau-t}\|_r^2)   \\
& + 32\vartheta c_0n^{-1}b_1 + 8\int_{\tau-t}^{\tau} e^{\varepsilon s} \sum_{|i|\ge n}|\psi_{1,i}(s)|ds + \frac{16}{\lambda} \int_{\tau-t}^{\tau} e^{\varepsilon s} \sum_{|i|\ge n}|F_{0,i}(s)|^2ds   \\
& + \frac{16}{\lambda} \int_{\tau-t}^{\tau} e^{\varepsilon s} \sum_{|i|\ge n}|g_i(s)|^2ds + 8(1+4c_1^2) \int_{\tau-t}^{\tau} e^{\varepsilon s} \sum_{|i|\ge n}|\kappa_i(s)|^2ds.
\end{aligned}
\]

For $t\ge T_1$, we further find that
\be\label{e16}
\begin{aligned}
&\mathbb{E}\left( \sup_{\tau-\rho\le\varrho\le\tau} \|\varphi_nu(\varrho)\|^2 \right)
\le  e^{-\varepsilon(\tau-\rho)} \mathbb{E}\left( \sup_{\tau-t\le\varrho\le\tau} e^{\varepsilon\varrho} \|\varphi_nu(\varrho)\|^2 \right)  \\
\le & 2\left[ 2+ \frac{16\nu^{(2r)}}{\lambda(2r-\varepsilon)} \|L_F\|_{L^\infty(\mathbb{R},\ell^2)}^2 + \frac{12\nu^{(2r)}}{2r-\varepsilon} \|\chi\|_{L^\infty(\mathbb{R},\ell^2)}^2 (1+4c_1^2) \right] e^{\varepsilon(\rho-t)} \mathbb{E}(\|u_{\tau-t}\|_r^2)   \\
& + 32e^{-\varepsilon(\tau-\rho)} \vartheta c_0n^{-1}b_1 + 8e^{\varepsilon\rho} \int_{-\infty}^{\tau} e^{\varepsilon(s-\tau)} \sum_{|i|\ge n}|\psi_{1,i}(s)|ds + \frac{16}{\lambda} e^{\varepsilon\rho} \int_{-\infty}^{\tau} e^{\varepsilon(s-\tau)} \sum_{|i|\ge n}|F_{0,i}(s)|^2ds   \\
& + \frac{16}{\lambda}e^{\varepsilon\rho} \int_{-\infty}^{\tau} e^{\varepsilon(s-\tau)} \sum_{|i|\ge n}|g_i(s)|^2ds  +  8e^{\varepsilon\rho}(1+4c_1^2) \int_{-\infty}^{\tau} e^{\varepsilon(s-\tau)}  \sum_{|i|\ge n}|\kappa_i(s)|^2ds.
\end{aligned}
\ee

For the first term on the right-hand side of \eqref{e16}, by $\mathcal{L}_{u_{\tau-t}}\in D(\tau-t)$ and  $D\in\mathcal{D}_0$, we get
\[
\begin{aligned}
e^{\varepsilon(\rho-t)}  \mathbb{E}(\|u_{\tau-t}\|_r^2)
& \le  e^{\varepsilon(\rho-\tau)}  \left[ e^{\varepsilon(\tau-t)} \|D(\tau-t)\|_{\mathcal{P}_2(\mathcal{C}_r)}^2   \right]  \to 0
\end{aligned}
\]
as $t\to\infty$. So we can choose $T_2=T_2(\delta,\rho,\tau,D)\ge T_1$ so that for $t\ge T_2$,
\[
\begin{aligned}
& 2\left[ 2+ \frac{16\nu^{(2r)}}{\lambda(2r-\varepsilon)} \|L_F\|_{L^\infty(\mathbb{R},\ell^2)}^2  + \frac{12\nu^{(2r)}}{2r-\varepsilon} \|\chi\|_{L^\infty(\mathbb{R},\ell^2)}^2 (1+4c_1^2) \right]  e^{\varepsilon(\rho-t)} \mathbb{E}(\|u_{\tau-t}\|_r^2)
<   \frac{\delta}{4}.
\end{aligned}
\]

For the second term on the right-hand side of \eqref{e16}, there exists $N_1=N_1(\delta,\rho,\tau)\in\mathbb{N}^+$  such that for all $n\ge N_1$,
\[
32e^{-\varepsilon(\tau-\rho)} \vartheta c_0n^{-1}b_1 <  \frac{\delta}{4}. 
\]

For the third and fifth terms on the right-hand side of \eqref{e16}, by \eqref{g1} we notice that
\[
\begin{aligned}
8e^{\varepsilon\rho} \int_{-\infty}^{\tau} e^{\varepsilon(s-\tau)} \sum_{|i|\ge n}|\psi_{1,i}(s)|ds
\le 8e^{\varepsilon\rho} \int_{-\infty}^{\tau} e^{\varepsilon(s-\tau)}  \|\psi_1(s)\|_1ds
<  \infty,
\end{aligned}
\]
and
\[
\begin{aligned}
\frac{16}{\lambda}e^{\varepsilon\rho} \int_{-\infty}^{\tau} e^{\varepsilon(s-\tau)} \sum_{|i|\ge n}|g_i(s)|^2ds
\le  \frac{16}{\lambda}e^{\varepsilon\rho} \int_{-\infty}^{\tau} e^{\varepsilon(s-\tau)} \|g(s)\|^2ds
<  \infty.
\end{aligned}
\]

Dominated convergence theorem allows us to choose $N_2=N_2(\delta,\rho,\tau)\ge N_1$ so that, for $n\ge N_2$,
\[
\begin{aligned}
8e^{\varepsilon\rho} \int_{-\infty}^{\tau} e^{\varepsilon(s-\tau)} \sum_{|i|\ge n}|\psi_{1,i}(s)|ds  +  \frac{16}{\lambda}e^{\varepsilon\rho} \int_{-\infty}^{\tau} e^{\varepsilon(s-\tau)}  \sum_{|i|\ge n}|g_i(s)|^2ds
<  \frac{\delta}{4}.
\end{aligned}
\]

For the fourth and last terms on the right-hand side of  \eqref{e16},  we have
$
\sum_{|i|\ge n}|F_{0,i}(s)|^2 \to 0 $  and
$
\sum_{|i|\ge n}|\kappa_i(s)|^2 \to 0
$
as $n\to\infty$  for every fixed $s\in\mathbb{R}$ since $F_0,\kappa\in L^\infty(\mathbb{R},\ell^2)$.  In addition,
\[
\begin{aligned}
\frac{16}{\lambda}e^{\varepsilon\rho} \int_{-\infty}^{\tau} e^{\varepsilon(s-\tau)} \sum_{|i|\ge n}|F_{0,i}(s)|^2ds
& \le \frac{16}{\lambda\varepsilon} e^{\varepsilon\rho} \|F_0\|_{L^\infty(\mathbb{R},\ell^2)}^2,
\end{aligned}
\]
and
\[
\begin{aligned}
8e^{\varepsilon\rho}(1+4c_1^2) \int_{-\infty}^{\tau} e^{\varepsilon(s-\tau)} \sum_{|i|\ge n}|\kappa_i(s)|^2ds
& \le 8\varepsilon^{-1} e^{\varepsilon\rho} (1+4c_1^2) \|\kappa\|_{L^\infty(\mathbb{R},\ell^2)}^2.
\end{aligned}
\]

Applying dominated convergence theorem, there exists $N_3=N_3(\delta,\rho,\tau)\ge N_2$ such that for all $n\ge N_3$,
\[
\begin{aligned}
\frac{16}{\lambda}e^{\varepsilon\rho} \int_{-\infty}^{\tau} e^{\varepsilon(s-\tau)} \sum_{|i|\ge n}|F_{0,i}(s)|^2ds  +  8e^{\varepsilon\rho}(1+4c_1^2) \int_{-\infty}^{\tau} e^{\varepsilon(s-\tau)} \sum_{|i|\ge n}|\kappa_i(s)|^2ds
<  \frac{\delta}{4}.
\end{aligned}
\]

Combining the above estimates, we obtain for all $t\ge T_2$ and $n\ge N_3$ that
\[
\mathbb{E}\left( \sup_{\tau-\rho\le\varrho\le\tau} \|\varphi_nu(\varrho)\|^2 \right)
<  \delta.
\]

Since
$ \varphi\left(\frac{i}{n}\right)=1 $  for $|i|\ge2n, $
we further have
\[
\begin{aligned}
\mathbb{E}\left( \sup_{\tau-\rho\le\varrho\le\tau} \sum_{|i|\ge2n}|u_i(\varrho)|^2 \right)
\le  \mathbb{E}\left( \sup_{\tau-\rho\le\varrho\le\tau} \|\varphi_nu(\varrho)\|^2 \right)
< \delta.
\end{aligned}
\]
This completes the proof of Lemma \ref{ue3}.
\end{proof}

Next, we derive the uniform estimates of segments of  solutions of \eqref{eu3}-\eqref{eu4} in $L^4(\Omega,\mathcal{C}_r)$.

\begin{lem} \label{ue4}
Assume that \textbf{\textup{(H1)-(H4)}}, \eqref{L1} and \eqref{g2} hold. For each $\tau\in\mathbb{R}$ and $D=\{D(t):t\in\mathbb{R}\}\in\mathcal{D}$, there is a time $T=T(\tau,D)>r$ such that for all $t\ge T$, the solution $u_\tau$ of \eqref{eu3}--\eqref{eu4} satisfies 
\be\label{e17}
\begin{aligned}
\mathbb{E}\left( \|u_\tau(\cdot,\tau-t,u_{\tau-t})\|_r^4 \right)
\le M_3 + M_3\int_{-\infty}^{\tau} e^{2\varepsilon(s-\tau)} \left( \|g(s)\|^4+\|\psi_1(s)\|_1^2 \right)ds,
\end{aligned}
\ee
where $u_{\tau-t}\in L^4(\Omega,\mathcal{F}_{\tau-t},\mathcal{C}_r)$ with $\mathcal{L}_{u_{\tau-t}}\in D(\tau-t), \varepsilon>0$ is the same number as in \eqref{L2}, and the constant $M_3>0$ is independent of $\tau$ and $D$.
\end{lem}

\begin{proof}
Let $u(t)=u(t,\tau-t,u_{\tau-t})$ be the solution of \eqref{eu3}-\eqref{eu4} with initial data $u_{\tau-t}$ at initial time $\tau-t$.

By the It\^{o} formula, Remark \ref{remark2}, taking the supremum and expectation, we obtain for all $\varrho \ge \tau-t$,
\be\label{e18}
\begin{aligned}
&\mathbb{E}\left( \sup_{\tau-t\le\varrho\le\tau} e^{2\varepsilon\varrho}\|u(\varrho)\|^4
\right) + 2(2\lambda-\varepsilon) \mathbb{E}\left(\int_{\tau-t}^{\tau} e^{2\varepsilon s}\|u(s)\|^4ds \right) \\
\le\ & 2e^{2\varepsilon(\tau-t)} \mathbb{E}(\|u_{\tau-t}(0)\|^4) + 8\mathbb{E} \left(\sup_{\tau-t\le\varrho\le\tau} \int_{\tau-t}^{\varrho} e^{2\varepsilon s}\|u(s)\|^2 \big( f(s,u(s),\mathcal{L}_{u(s)}),u(s) \big)ds \right)  \\
& + 8\mathbb{E} \left(\sup_{\tau-t\le\varrho\le\tau} \int_{\tau-t}^{\varrho} e^{2\varepsilon s} \|u(s)\|^2 \big( F(s,u_s,\mathcal{L}_{u(s)}),u(s) \big)ds \right) \\
& + 8\mathbb{E} \left(\sup_{\tau-t\le\varrho\le\tau} \int_{\tau-t}^{\varrho} e^{2\varepsilon s} \|u(s)\|^2  (g(s),u(s))ds  \right) \\
& + 4\mathbb{E} \left(\sup_{\tau-t\le\varrho\le\tau} \int_{\tau-t}^{\varrho} e^{2\varepsilon s} \|u(s)\|^2 \big\|  \widetilde{\sigma}(s,u(s),u_s,\mathcal{L}_{u(s)}) \big\|_{L_2(\ell^2,\ell^2)}^2ds \right)  \\
& + 8\mathbb{E} \left(\sup_{\tau-t\le\varrho\le\tau} \int_{\tau-t}^{\varrho} e^{2\varepsilon s} \operatorname{tr}\left\{(u(s)\otimes u(s)) \widetilde{\sigma}(s,u(s),u_s,\mathcal{L}_{u(s)}) 
\cdot
\widetilde{\sigma}(s,u(s),u_s,\mathcal{L}_{u(s)})^* \right\}ds  \right) \\
& + 8\mathbb{E} \left(\sup_{\tau-t\le\varrho\le\tau} \left| \int_{\tau-t}^{\varrho} e^{2\varepsilon s}\|u(s)\|^2 \big(u(s),\widetilde{\sigma}(s,u(s),u_s,\mathcal{L}_{u(s)})dW(s) \big) \right| \right),
\end{aligned}
\ee
where  $u(s)\otimes u(s)=u(s)(u(s),\cdot)$.

Next, we estimate each term on the right-hand side of \eqref{e18} individually. For the second term on the right-hand side of \eqref{e18}, \eqref{f5} yields
\be\label{er27}
\begin{aligned}
& 8\mathbb{E} \left(\sup_{\tau-t\le\varrho\le\tau} \int_{\tau-t}^{\varrho} e^{2\varepsilon s}\|u(s)\|^2 \big(f(s,u(s),\mathcal{L}_{u(s)}),u(s) \big)ds \right)  \\
\le\ & \frac{32}{\lambda} \int_{\tau-t}^{\tau} e^{2\varepsilon s}\|\psi_1(s)\|_1^2ds + \left( \frac{\lambda}{2} + 16\|\psi_1\|_{L^\infty(\mathbb{R},\ell^2)} \right) \int_{\tau-t}^{\tau} e^{2\varepsilon s} \mathbb{E}\|u(s)\|^4ds.
\end{aligned}
\ee

Before estimating the third term on the right-hand side of \eqref{e18}, we establish the following delay estimate:
\[
\begin{aligned}
&\int_{\tau-t}^{\tau}e^{2\varepsilon s}
\mathbb{E}\left(\|u(s)\|^2
\int_{-\infty}^0\|u(s+\theta)\|^2\nu(d\theta)\right)ds\\
\le\ &\nu^{(2r)}\int_{\tau-t}^{\tau}e^{2\varepsilon s+2r(\tau-t-s)}
\mathbb{E}\left(\|u(s)\|^2\|u_{\tau-t}\|_r^2\right)ds\\
&+\int_{\tau-t}^{\tau}\int_{\tau-t-s}^0
e^{2\varepsilon s}\mathbb{E}\left(\|u(s)\|^2\|u(s+\theta)\|^2\right)
\nu(d\theta)ds\\
\le\ &\frac12\int_{\tau-t}^{\tau}e^{2\varepsilon s}
\mathbb{E}\|u(s)\|^4ds  + \frac{(\nu^{(2r)})^2}{2}\mathbb{E}\|u_{\tau-t}\|_r^4
\int_{\tau-t}^{\tau}e^{2\varepsilon s+4r(\tau-t-s)}ds\\
&+\frac12\int_{\tau-t}^{\tau}\int_{\tau-t-s}^0e^{-\varepsilon\theta}
\left(e^{2\varepsilon s}\mathbb{E}\|u(s)\|^4
+e^{2\varepsilon(s+\theta)}\mathbb{E}\|u(s+\theta)\|^4\right)
\nu(d\theta)ds\\
\le\ &\left(\frac12+\nu^{(\varepsilon)}\right)
\int_{\tau-t}^{\tau}e^{2\varepsilon s}\mathbb{E}\|u(s)\|^4ds + \frac{(\nu^{(2r)})^2}{4(2r-\varepsilon)}
e^{2\varepsilon(\tau-t)}\mathbb{E}(\|u_{\tau-t}\|_r^4).
\end{aligned}
\]

For the third term on the right-hand side of \eqref{e18},
by \eqref{F4}, \eqref{r}, Young's inequality and the preceding
delay estimate, we obtain
\be\label{er28}
&8\mathbb{E}\left(\sup_{\tau-t\le\varrho\le\tau}
\int_{\tau-t}^{\varrho}e^{2\varepsilon s}\|u(s)\|^2
\big(F(s,u_s,\mathcal{L}_{u(s)}),u(s)\big)ds\right)\\
\le\ &\frac{\lambda}{2}\int_{\tau-t}^{\tau}e^{2\varepsilon s}
\mathbb{E}\|u(s)\|^4ds
+\frac{32}{\lambda}\mathbb{E}\int_{\tau-t}^{\tau}
e^{2\varepsilon s}\|u(s)\|^2\|F(s,u_s,\mathcal{L}_{u(s)})\|^2ds\\
\le\ &\frac{32}{\lambda}\int_{\tau-t}^{\tau}
e^{2\varepsilon s}\|F_0(s)\|^4ds\\
&+\frac{32(\nu^{(2r)})^2}{\lambda(2r-\varepsilon)}
\|L_F\|_{L^\infty(\mathbb{R},\ell^2)}^2
e^{2\varepsilon(\tau-t)}\mathbb{E}\|u_{\tau-t}\|_r^4\\
&+\left[\frac{\lambda}{2}+\frac{32}{\lambda}
+\frac{128}{\lambda}\|L_F\|_{L^\infty(\mathbb{R},\ell^2)}^2
\left(\frac32+\nu^{(\varepsilon)}\right)\right]
\int_{\tau-t}^{\tau}e^{2\varepsilon s}\mathbb{E}\|u(s)\|^4ds.
\ee

For the fourth term on the right-hand side of \eqref{e18}, we have
\be\label{er29}
& 8\mathbb{E}\left(\sup_{\tau-t\le\varrho\le\tau}
\int_{\tau-t}^{\varrho}e^{2\varepsilon s}
\|u(s)\|^2(g(s),u(s))ds\right)\\
\le\ &2\lambda\int_{\tau-t}^{\tau}e^{2\varepsilon s}
\mathbb{E}\|u(s)\|^4ds
+ \frac{54}{\lambda^3}\int_{\tau-t}^{\tau}  e^{2\varepsilon s}\|g(s)\|^4ds.
\ee

For the fifth and sixth terms on the right-hand side of  \eqref{e18}, by \eqref{s4} we have
\be\label{er30}
\begin{aligned}
& 4\mathbb{E} \left(\sup_{\tau-t\le\varrho\le\tau} \int_{\tau-t}^{\varrho} e^{2\varepsilon s} \|u(s)\|^2 \big\| \widetilde{\sigma}(s,u(s),u_s,\mathcal{L}_{u(s)}) \big\|_{L_2(\ell^2,\ell^2)}^2ds \right) \\
& + 8\mathbb{E} \left(\sup_{\tau-t\le\varrho\le\tau} \int_{\tau-t}^{\varrho} e^{2\varepsilon s} \operatorname{tr} \left\{ (u(s)\otimes u(s))\widetilde{\sigma}(s,u(s),u_s,\mathcal{L}_{u(s)})
\widetilde{\sigma}(s,u(s),u_s,\mathcal{L}_{u(s)})^* \right\}ds \right)  \\
\le\ & 12\mathbb{E} \left(\int_{\tau-t}^{\tau} e^{2\varepsilon s} \|u(s)\|^2 \big\| \widetilde{\sigma}(s,u(s),u_s,\mathcal{L}_{u(s)}) \big\|_{L_2(\ell^2,\ell^2)}^2ds \right) \\
\le\ &\left[72\|\chi\|_{L^\infty(\mathbb{R},\ell^2)}^2
\left(\frac52+\nu^{(\varepsilon)}\right)
+12\|\kappa\|_{L^\infty(\mathbb{R},\ell^2)}^2\right]
\int_{\tau-t}^{\tau}e^{2\varepsilon s}\mathbb{E}\|u(s)\|^4ds\\
&+\frac{18(\nu^{(2r)})^2}{2r-\varepsilon}
\|\chi\|_{L^\infty(\mathbb{R},\ell^2)}^2
e^{2\varepsilon(\tau-t)}\mathbb{E}(\|u_{\tau-t}\|_r^4)
+ \frac{6}{\varepsilon}\|\kappa\|_{L^\infty(\mathbb{R},\ell^2)}^2
e^{2\varepsilon\tau}.
\end{aligned}
\ee

For the last term on the right-hand side of \eqref{e18}, by \eqref{er30} we have
\be\label{er31}
& 8 \mathbb{E}\left(\sup_{\tau-t\le\varrho\le\tau}
\left|\int_{\tau-t}^{\varrho}e^{2\varepsilon s}\|u(s)\|^2
\big(u(s),\widetilde{\sigma}(s,u(s),u_s,\mathcal{L}_{u(s)})dW(s)\big)
\right|\right)\\
\le\ &8c_1\mathbb{E}\left[
\left(\sup_{\tau-t\le\varrho\le\tau}
e^{2\varepsilon\varrho}\|u(\varrho)\|^4\right)^{\frac12}
\left(\int_{\tau-t}^{\tau}e^{2\varepsilon s}\|u(s)\|^2
\big\|\widetilde{\sigma}(s,u(s),u_s,\mathcal{L}_{u(s)})\big\|_{L_2(\ell^2,\ell^2)}^2ds
\right)^{\frac12}\right]\\
\le\ &\frac12\mathbb{E}\left(\sup_{\tau-t\le\varrho\le\tau}
e^{2\varepsilon\varrho}\|u(\varrho)\|^4\right)
+ 32c_1^2\mathbb{E}\int_{\tau-t}^{\tau}e^{2\varepsilon s}\|u(s)\|^2
\big\|\widetilde{\sigma}(s,u(s),u_s,\mathcal{L}_{u(s)})\big\|_{L_2(\ell^2,\ell^2)}^2ds\\
\le\ &\frac12\mathbb{E}\left(\sup_{\tau-t\le\varrho\le\tau}
e^{2\varepsilon\varrho}\|u(\varrho)\|^4\right)\\
&+\left[192c_1^2\|\chi\|_{L^\infty(\mathbb{R},\ell^2)}^2
\left(\frac52+\nu^{(\varepsilon)}\right)
+32c_1^2\|\kappa\|_{L^\infty(\mathbb{R},\ell^2)}^2\right]
\int_{\tau-t}^{\tau}e^{2\varepsilon s}\mathbb{E}\|u(s)\|^4ds\\
&+\frac{48c_1^2(\nu^{(2r)})^2}{2r-\varepsilon}
\|\chi\|_{L^\infty(\mathbb{R},\ell^2)}^2
e^{2\varepsilon(\tau-t)}\mathbb{E}(\|u_{\tau-t}\|_r^4)\\
&+\frac{16c_1^2}{\varepsilon}
\|\kappa\|_{L^\infty(\mathbb{R},\ell^2)}^2e^{2\varepsilon\tau}.
\ee

Combining \eqref{e18}--\eqref{er31}, we obtain
\be\label{e19}
& \mathbb{E}\left(\sup_{\tau-t\le\varrho\le\tau}
e^{2\varepsilon\varrho}\|u(\varrho)\|^4\right)
+ 2(2\lambda-\varepsilon)
\int_{\tau-t}^{\tau}e^{2\varepsilon s}\mathbb{E}\|u(s)\|^4ds\\
\le\ &\frac12\mathbb{E}\left(\sup_{\tau-t\le\varrho\le\tau}
e^{2\varepsilon\varrho}\|u(\varrho)\|^4\right)
+\frac{32}{\lambda}\int_{\tau-t}^{\tau}e^{2\varepsilon s}
\left(\|\psi_1(s)\|_1^2+\|F_0(s)\|^4\right)ds\\
&+\left[2+\frac{32(\nu^{(2r)})^2}{\lambda(2r-\varepsilon)}
\|L_F\|_{L^\infty(\mathbb{R},\ell^2)}^2
+\frac{6(\nu^{(2r)})^2}{2r-\varepsilon}
\|\chi\|_{L^\infty(\mathbb{R},\ell^2)}^2
(3+8c_1^2)\right]
e^{2\varepsilon(\tau-t)}\mathbb{E}(\|u_{\tau-t}\|_r^4)\\
&+\left[3\lambda+16\|\psi_1\|_{L^\infty(\mathbb{R},\ell^2)}
+\frac{32}{\lambda}
+\frac{128}{\lambda}\|L_F\|_{L^\infty(\mathbb{R},\ell^2)}^2
\left(\frac32+\nu^{(\varepsilon)}\right)\right.\\
&\qquad\left.
+\left(24\|\chi\|_{L^\infty(\mathbb{R},\ell^2)}^2
\left(\frac52+\nu^{(\varepsilon)}\right)
+4\|\kappa\|_{L^\infty(\mathbb{R},\ell^2)}^2\right)
(3+8c_1^2)\right] \int_{\tau-t}^{\tau} e^{2\varepsilon s}\mathbb{E}\|u(s)\|^4ds\\
&+\frac{54}{\lambda^3}\int_{\tau-t}^{\tau}
e^{2\varepsilon s}\|g(s)\|^4ds
+\frac{2}{\varepsilon}\|\kappa\|_{L^\infty(\mathbb{R},\ell^2)}^2
e^{2\varepsilon\tau}(3+8c_1^2).
\ee

For $t>r$, we can insert  \eqref{L1} into \eqref{e19} to obtain
\be\label{e20}
&e^{-2\varepsilon\tau}\mathbb{E}\left(
\sup_{\tau-t\le\varrho\le\tau}
e^{2\varepsilon\varrho}\|u(\varrho)\|^4\right)\\
\le\ &2\left[2+\frac{32(\nu^{(2r)})^2}{\lambda(2r-\varepsilon)}
\|L_F\|_{L^\infty(\mathbb{R},\ell^2)}^2
+\frac{6(\nu^{(2r)})^2}{2r-\varepsilon}
\|\chi\|_{L^\infty(\mathbb{R},\ell^2)}^2
(3+8c_1^2)\right]
e^{-2\varepsilon t}\mathbb{E}(\|u_{\tau-t}\|_r^4)\\
&+\frac{64}{\lambda}\int_{\tau-t}^{\tau}
e^{2\varepsilon(s-\tau)}\|\psi_1(s)\|_1^2ds
+\frac{64}{\lambda}\int_{\tau-t}^{\tau}
e^{2\varepsilon(s-\tau)}\|F_0(s)\|^4ds\\
&+\frac{108}{\lambda^3}\int_{\tau-t}^{\tau}
e^{2\varepsilon(s-\tau)}\|g(s)\|^4ds
+\frac{4}{\varepsilon}\|\kappa\|_{L^\infty(\mathbb{R},\ell^2)}^2
(3+8c_1^2).
\ee

Since $\mathcal{L}_{u_{\tau-t}}\in D(\tau-t)$ and $D\in\mathcal{D}$, we have
$
e^{2\varepsilon(\tau-t)}  \|D(\tau-t)\|_{\mathcal{P}_4(\mathcal{C}_r)}^4  \to 0
$
as $t\to\infty$. Then we have
$
e^{-2\varepsilon t} \mathbb{E}(\|u_{\tau-t}\|_r^4)
=  e^{-2\varepsilon\tau} \left[ e^{2\varepsilon(\tau-t)} \mathbb{E}\|u_{\tau-t}\|_r^4 \right]   \to 0
$
as $t\to\infty$.

Therefore, there exists $T=T(\tau,D)>r$ such that for all  $t\ge T$,
$
e^{-2\varepsilon t} \mathbb{E}(\|u_{\tau-t}\|_r^4)  \le 1.
$
Inserting this into \eqref{e20} and applying \eqref{g2} yields
\[
\begin{aligned}
&e^{-2\varepsilon\tau}\mathbb{E}\left(
\sup_{\tau-t\le\varrho\le\tau}
e^{2\varepsilon\varrho}\|u(\varrho)\|^4\right)\\
\le\ &2\left[2+\frac{32(\nu^{(2r)})^2}{\lambda(2r-\varepsilon)}
\|L_F\|_{L^\infty(\mathbb{R},\ell^2)}^2
+\frac{6(\nu^{(2r)})^2}{2r-\varepsilon}
\|\chi\|_{L^\infty(\mathbb{R},\ell^2)}^2
(3+8c_1^2)\right]\\
&+\frac{32}{\lambda\varepsilon}
\|F_0\|_{L^\infty(\mathbb{R},\ell^2)}^4
+\frac{4}{\varepsilon}
\|\kappa\|_{L^\infty(\mathbb{R},\ell^2)}^2(3+8c_1^2)\\
&+\frac{64}{\lambda}\int_{-\infty}^{\tau}
e^{2\varepsilon(s-\tau)}\|\psi_1(s)\|_1^2ds
+\frac{108}{\lambda^3}\int_{-\infty}^{\tau}
e^{2\varepsilon(s-\tau)}\|g(s)\|^4ds.
\end{aligned}
\]

Finally, we have
\[
\begin{aligned}
\mathbb{E}(\|u_\tau\|_r^4) 
&\le \mathbb{E}\left( \sup_{-\infty<\theta\le-t} e^{4r\theta} \|u(\tau+\theta)\|^4 \right) + \mathbb{E}\left( \sup_{-t<\theta\le0} e^{2\varepsilon\theta} \|u(\tau+\theta)\|^4 \right)  \\
& = e^{-4rt} \mathbb{E}\left( \sup_{-\infty<\theta\le0} e^{4r\theta} \|u_{\tau-t}(\theta)\|^4 \right) + e^{-2\varepsilon\tau} \mathbb{E}\left( \sup_{\tau-t\le\varrho\le\tau} e^{2\varepsilon\varrho} \|u(\varrho)\|^4 \right)  \\
& = e^{-4rt} \mathbb{E}(\|u_{\tau-t}\|_r^4) + e^{-2\varepsilon\tau} \mathbb{E}\left( \sup_{\tau-t\le\varrho\le\tau} e^{2\varepsilon\varrho} \|u(\varrho)\|^4  \right).
\end{aligned}
\]

Since $\varepsilon<2r$, for all sufficiently large $t$,
\[
\begin{aligned}
e^{-4rt} \mathbb{E}(\|u_{\tau-t}\|_r^4)
= e^{-2(2r-\varepsilon)t} \left[ e^{-2\varepsilon t} \mathbb{E}\|u_{\tau-t}\|_r^4 \right] 
\le 1.
\end{aligned}
\]

Combining the above estimates, we obtain, for all $t\ge T$,
\[
\begin{aligned}
\mathbb{E}\left(
\|u_\tau(\cdot,\tau-t,u_{\tau-t})\|_r^4\right)
\le M_3+M_3\int_{-\infty}^{\tau}
e^{2\varepsilon(s-\tau)}
\left(\|g(s)\|^4+\|\psi_1(s)\|_1^2\right)ds,
\end{aligned}
\]
where $M_3>0$ is independent of $\tau$ and $D$.
This completes the proof of Lemma \ref{ue4}.
\end{proof}

To approximate the full solution segments by their restrictions to bounded history intervals, we show that the weighted contribution of the remote past can be made arbitrarily small in mean square.

\begin{lem} \label{ue5}
Assume that \textbf{\textup{(H1)-(H4)}}, \eqref{L1} and \eqref{g1} hold. For any $\delta>0$, $\tau\in\mathbb{R}$ and $D=\{D(t):t\in\mathbb{R}\}\in\mathcal{D}_0$, there exist $T_0=T_0(\delta,\tau,D)>0$ and $T=T(\delta,\tau,D)>0$ 
such that for all $t\ge T$, the solution $u_\tau$ of \eqref{eu3}-\eqref{eu4} satisfies
\[
\mathbb{E}\left(\sup_{-\infty < \theta \le -T_0}e^{2r\theta} \|u(\tau+\theta,\tau-t,u_{\tau-t})\|^2\right)<\delta,
\]
where $u_{\tau-t}\in L^2(\Omega,\mathcal{F}_{\tau-t},\mathcal{C}_r)$ with $\mathcal{L}_{u_{\tau-t}}\in D(\tau-t)$.
\end{lem}

\begin{proof}
Denote $u(s):=u(s,\tau-t,u_{\tau-t}).$ For any $T_0>0$ and $t\ge T_0$, if $-\infty<\theta\le -T_0$, then $\theta+T_0\le0$, so
$
u(\tau+\theta) =  u_{\tau-T_0}(\theta+T_0).
$
By the definition of the $\mathcal{C}_r$-norm, we have
\[
\begin{aligned}
e^{2r\theta}\|u(\tau+\theta)\|^2
& = e^{-2rT_0} e^{2r(\theta+T_0)} \|u_{\tau-T_0}(\theta+T_0)\|^2  
 \le  e^{-2rT_0}\|u_{\tau-T_0}\|_r^2.
\end{aligned}
\]
Therefore,
\[
\mathbb{E}\left( \sup_{-\infty<\theta\le -T_0} e^{2r\theta}\|u(\tau+\theta)\|^2 \right)
\le e^{-2rT_0} \mathbb{E}(\|u_{\tau-T_0}\|_r^2).
\]

We next estimate the term on the right-hand side. Applying Lemma \ref{ue2} at the terminal time $\tau-T_0$, we obtain, whenever $t$ is sufficiently large,
\[
\begin{aligned}
\mathbb{E}(\|u_{\tau-T_0}\|_r^2)
\le M_2 + M_2 \int_{-\infty}^{\tau-T_0} e^{\varepsilon(s-\tau+T_0)} \left( \|g(s)\|^2+\|\psi_1(s)\|_1  \right)ds .
\end{aligned}
\]
Consequently,
\[
\begin{aligned}
 e^{-2rT_0} \mathbb{E}(\|u_{\tau-T_0}\|_r^2)  
\le & M_2e^{-2rT_0}  + M_2e^{-2rT_0} \int_{-\infty}^{\tau-T_0} e^{\varepsilon(s-\tau+T_0)} \left( \|g(s)\|^2+\|\psi_1(s)\|_1 \right)ds   \\
\le & M_2e^{-2rT_0} + M_2e^{-(2r-\varepsilon)T_0} \int_{-\infty}^{\tau} e^{\varepsilon(s-\tau)} \left( \|g(s)\|^2+\|\psi_1(s)\|_1 \right)ds .
\end{aligned}
\]

Since $\varepsilon<2r$ and \eqref{g1} holds, we have
\[
\begin{aligned}
M_2e^{-2rT_0} + M_2e^{-(2r-\varepsilon)T_0} \int_{-\infty}^{\tau} e^{\varepsilon(s-\tau)} \left( \|g(s)\|^2+\|\psi_1(s)\|_1 \right)ds
\longrightarrow  0, \quad \text{as} \quad T_0\to\infty.
\end{aligned} 
\]
Hence, for every $\delta>0$, we can choose $T_0=T_0(\delta,\tau,D)>0$ sufficiently large such that
\[
\begin{aligned}
M_2e^{-2rT_0} + M_2e^{-(2r-\varepsilon)T_0} \int_{-\infty}^{\tau} e^{\varepsilon(s-\tau)} \left( \|g(s)\|^2+\|\psi_1(s)\|_1 \right)ds          < \delta.
\end{aligned}
\]

After $T_0$ is fixed, choose $T=T(\delta,\tau,D)\ge T_0$ sufficiently large so that Lemma \ref{ue2} can be applied at the terminal time $\tau-T_0$ for all $t\ge T$.

Thus, for every $t\ge T$,
\[
\begin{aligned}
&\mathbb{E}\left( \sup_{-\infty<\theta\le -T_0} e^{2r\theta} \|u(\tau+\theta,\tau-t,u_{\tau-t})\|^2 \right)   
\le e^{-2rT_0} \mathbb{E}(\|u_{\tau-T_0}\|_r^2)  <  \delta.
\end{aligned}
\]
This completes the proof of Lemma \ref{ue5}.
\end{proof}

We next establish an equicontinuity estimate in probability  for solution segments on each bounded history interval.

\begin{lem} \label{ue6}
Assume that \textbf{\textup{(H1)-(H4)}}, \eqref{L1} and \eqref{g2} hold. 
Then for every $\tau \in \mathbb{R}$, $D = \{D(t): t \in \mathbb{R}\} \in \mathcal{D}$, $k \in \mathbb{N}^+$, and $\delta_1, \delta_2 > 0$, there exist
$
T = T(\delta_1, \delta_2, k, \tau, D) > k + 1
$
and
$
0 < \eta = \eta(\delta_1, \delta_2, k, \tau, D) < k
$
such that, for all $t \ge T$ and $v \in L^4(\Omega, \mathcal{F}_{\tau-t}, \mathcal{C}_r)$ with $\mathcal{L}_v \in D(\tau - t)$,
\[
\mathbb{P}\left\{ \sup_{\substack{\theta_2-\theta_1\le \eta \\ -k\le \theta_1\le \theta_2\le 0}} \|u(\tau+\theta_2,\tau-t,v)-u(\tau+\theta_1,\tau-t,v)\| \ge \delta_1  \right\} \le \delta_2. 
\]
\end{lem}

\begin{proof}
For convenience, write $u(s)=u(s,\tau-t,v).$  By Lemma \ref{ue2}, there exist $T_1=T_1(\tau,D)>k+1$ and $R_0=R_0(\tau,D)>0$ such that, for all $t\ge T_1$,
\be \label{dd1}
\mathbb{E}(\|u_\tau(\cdot,\tau-t,v)\|_r^2)
\le R_0.
\ee

For every $s\in[\tau-k,\tau]$, by the definition of the $\mathcal{C}_r$-norm,
\be\label{dd2}
\begin{aligned}
\|u_s\|_r^2 
& = \sup_{\theta\le0} e^{2r\theta}\|u(s+\theta)\|^2  
= \sup_{\xi\le s-\tau} e^{2r(\xi+\tau-s)} \|u(\tau+\xi)\|^2   \\
& \le e^{2rk} \sup_{\xi\le0} e^{2r\xi}\|u(\tau+\xi)\|^2 
= e^{2rk}\|u_\tau\|_r^2.
\end{aligned}
\ee

Hence, for all $t\ge T_1$,
$
\mathbb{E}\left( \sup_{\tau-k\le s\le\tau} \|u_s\|_r^2 \right)
\le  e^{2rk}R_0.
$
By Chebyshev's inequality, there exists $c_2=c_2(\tau,D,k,\delta_2)>0$ such that for all $t\ge T_1$,
\be\label{dd3}
\mathbb{P}\left\{ \sup_{\tau-k\le s\le\tau} \|u_s\|_r\le c_2 \right\}
>   1-\frac{\delta_2}{2}.
\ee

For every $s\in[\tau-k,\tau]$, define the stopping time
$
\varrho_s = \inf \left\{ q \ge s:\| u_q \|_r>c_2 \right\}.
$
Then, by \eqref{dd3},
\be\label{dd4}
\mathbb{P}\{\varrho_{\tau-k}<\tau\}
<  \frac{\delta_2}{2}.
\ee

It follows from \eqref{eu3} that, for $\tau-t\le s_1\le s_2\le\tau$,
\be\label{dd5}
\begin{aligned}
u(s_2)-u(s_1)
= & -\vartheta\int_{s_1}^{s_2}Au(s)ds -\lambda\int_{s_1}^{s_2}u(s)ds   \\
& + \int_{s_1}^{s_2} \left[ f(s,u(s),\mathcal{L}_{u(s)}) + F(s,u_s,\mathcal{L}_{u(s)}) + g(s) \right]ds   \\
& + \int_{s_1}^{s_2} \widetilde{\sigma} \big( s,u(s),u_s,\mathcal{L}_{u(s)} \big)dW(s).
\end{aligned}
\ee

Let $s_1\in[\tau-k,\tau]$ and $0<\eta<k\wedge1$. For $ s_2\in[s_1,(s_1+\eta)\wedge\tau],$ by \eqref{dd5}, we have
\[
\begin{aligned}
&\mathbb{E}\left(
  \sup_{s_2\in[s_1,(s_1+\eta)\wedge\tau]}
  \|u(s_2\wedge\varrho_{s_1})-u(s_1)\|^4
\right)\\
\le &8\mathbb{E}\Biggl(
  \sup_{s_2\in[s_1,(s_1+\eta)\wedge\tau]}
  \biggl\|\int_{s_1}^{s_2\wedge\varrho_{s_1}}
  \bigl[-\vartheta Au(s)-\lambda u(s)+f(s,u(s),\mathcal{L}_{u(s)})\\
&\qquad \qquad\qquad\qquad\qquad\qquad +F(s,u_s,\mathcal{L}_{u(s)})+g(s)\bigr]\,ds \biggr\|^4\Biggr)\\
& +8\mathbb{E}\left(
  \sup_{s_2\in[s_1,(s_1+\eta)\wedge\tau]}
  \left\|\int_{s_1}^{s_2\wedge\varrho_{s_1}}
  \widetilde{\sigma}\big(s,u(s),u_s,\mathcal{L}_{u(s)}\big)dW(s)
  \right\|^4
\right).
\end{aligned}
\]

On the set $ \{\varrho_{s_1}> s_1\}\bigcap \{\varrho_{s_1}\ge s\}$, we have for all $t\ge T_1$,
$
\|u_s\|_r\le c_2.
$
Thus,
\be\label{dd6}
\|u(s)\|\le c_2
\quad \text{and} \quad
\int_{-\infty}^0 \|u(s+\theta)\|^2\nu(d\theta)   \le  \nu^{(2r)}c_2^2.
\ee

Moreover, by \eqref{dd1}-\eqref{dd2}, we have
\be\label{dd7}
\rho( \mathcal{L}_{u(s)},\widehat{\delta}_0 )^2
\le  \mathbb{E}(\|u(s)\|^2)
\le  e^{2rk}R_0,
\qquad
s\in[\tau-k,\tau].
\ee

Using \eqref{f8}, \eqref{F4}, \eqref{s4}, \eqref{dd6} and \eqref{dd7}, there exists $c_3=c_3(\tau,D,k,\delta_2)>0 $ such that, for all $s\in[\tau-k,\tau]$ satisfying $s_1\le  s\le\varrho_{s_1}$,
\be\label{dd8}
\begin{aligned}
\left\| -\vartheta Au(s) -\lambda u(s) + f(s,u(s),\mathcal{L}_{u(s)}) + F(s,u_s,\mathcal{L}_{u(s)}) \right\|  \le c_3,
\end{aligned}
\ee
and
\be\label{dd9}
\left\|
\widetilde{\sigma}\big(s,u(s),u_s,\mathcal{L}_{u(s)}\big) \right\|_{\mathcal{L}_2(\ell^2,\ell^2)}
\le c_3.
\ee

By the BDG inequality, H\"older's inequality, and \eqref{dd8}-\eqref{dd9}, for $0 < \eta < k\wedge 1$, we obtain
for all $t\ge T_1$,
\[
\begin{aligned}
& \mathbb{E}\left( \sup_{s_2\in[s_1,(s_1+\eta)\wedge\tau]} \|u(s_2\wedge\varrho_{s_1})-u(s_1)\|^4 \right)  \\
\le & 8\mathbb{E} \left( \int_{s_1}^{(s_1+\eta)\wedge\tau} \mathbf{1}_{\{\varrho_{s_1}\ge s\}} \big[c_3+\|g(s)\|\big]ds \right)^4  \\
& + 8c_1\mathbb{E} \left( \int_{s_1}^{(s_1+\eta)\wedge\tau} \mathbf{1}_{\{\varrho_{s_1}\ge s\}} \left\| \widetilde{\sigma}(s,u(s),u_s,\mathcal{L}_{u(s)}) \right\|_{\mathcal{L}_2(\ell^2,\ell^2)}^2ds \right)^2   \\
\le & 8\left( 2^3c_3^4\eta^4 + 2^3\eta^3 \int_{s_1}^{(s_1+\eta)\wedge\tau} \|g(s)\|^4ds \right) + 8c_1c_3^4\eta^2.
\end{aligned}
\]

Since $g\in L^4_{\mathrm{loc}}(\mathbb{R},\ell^2)$ and $s_1\in[\tau-k,\tau]$, there exists $c_4=c_4(\tau,D,k,\delta_2)>0$ such that for all $t\ge T_1$,
\be\label{dd10}
\mathbb{E}\left( \sup_{s_2\in[s_1,(s_1+\eta)\wedge\tau]} \|u(s_2\wedge\varrho_{s_1})-u(s_1)\|^4  \right)
\le   c_4\eta^2.
\ee
 
We further derive that for all $t\ge T_1$ and $v \in L^4(\Omega, \mathcal{F}_{\tau-t}, \mathcal{C}_r)$ with $\mathcal{L}_v \in D(\tau - t)$,
\be\label{dd11}
\begin{aligned}
&\mathbb{P}\left\{ \varrho_{\tau-k}\ge\tau,\quad \sup_{\substack{ s_2\in[s_1,(s_1+\eta)\wedge\tau] \\ \tau-k\le s_1\le\tau}} \|u(s_2)-u(s_1)\| \ge\delta_1  \right\}  \\
\le & \mathbb{P}\left\{ \varrho_{\tau-k}\ge\tau,\quad 3\max_{0\le m\le\lfloor k/\eta\rfloor} \sup_{ s\in[ \tau-k+m\eta,\, (\tau-k+(m+1)\eta)\wedge\tau ]} \|u(s)-u(\tau-k+m\eta)\| \ge\delta_1  \right\}   \\
\le & \sum_{m=0}^{\lfloor k/\eta\rfloor} \mathbb{P}\left\{ \varrho_{\tau-k+m\eta}\ge\tau,\quad \sup_{ s\in[ \tau-k+m\eta,\, (\tau-k+(m+1)\eta)\wedge\tau]} \|u(s)-u(\tau-k+m\eta)\| \ge \frac{\delta_1}{3} \right\}   \\
\le & \left( 1+\left\lfloor\frac{k}{\eta}\right\rfloor \right) \frac{81c_4\eta^2}{\delta_1^4}.
\end{aligned}
\ee
The last inequality follows from Chebyshev's inequality and  \eqref{dd10}.

Let
$
\eta_1 = \min\left\{ \frac{k}{2},1,\frac{\delta_1^4\delta_2}{162c_4(k+1)} \right\}.
$
 Therefore,
\be\label{dd12}
\begin{aligned}
\left( 1+ \left\lfloor\frac{k}{\eta_1}\right\rfloor \right) \frac{81c_4\eta_1^2}{\delta_1^4}
 \le \frac{k+1}{\eta_1} \frac{81c_4\eta_1^2}{\delta_1^4}  
 = \frac{81c_4(k+1)\eta_1}{\delta_1^4}
\le \frac{\delta_2}{2}.
\end{aligned}
\ee

Combining \eqref{dd4}, \eqref{dd11} and \eqref{dd12}, we obtain
for all $t\ge T_1$ and $v \in L^4(\Omega, \mathcal{F}_{\tau-t}, \mathcal{C}_r)$ with $\mathcal{L}_v \in D(\tau - t)$,
\[
\begin{aligned}
& \mathbb{P}\left\{ \sup_{\substack{ s_2-s_1\le\eta_1\\ \tau-k\le s_1\le s_2\le\tau}} \|u(s_2)-u(s_1)\| \ge \delta_1 \right\}  \\
\le & \mathbb{P}\{\varrho_{\tau-k}<\tau\}   
 +  \mathbb{P}\left\{ \varrho_{\tau-k}\ge\tau,\quad \sup_{\substack{ s_2\in[s_1,(s_1+\eta_1)\wedge\tau]\\ \tau-k\le s_1\le\tau}} \|u(s_2)-u(s_1)\| \ge\delta_1\right\}  \\
\le & \frac{\delta_2}{2} + \frac{\delta_2}{2} 
= \delta_2.
\end{aligned}
\]

Taking $ \eta=\eta_1 $ and replacing $s_1,s_2$ by  $\tau+\theta_1,\tau+\theta_2$, respectively, we obtain
for all $t\ge T_1$ and $v \in L^4(\Omega, \mathcal{F}_{\tau-t}, \mathcal{C}_r)$ with $\mathcal{L}_v \in D(\tau - t)$,
\[
\mathbb{P}\left\{ \sup_{\substack{ \theta_2-\theta_1\le\eta\\ -k\le\theta_1\le\theta_2\le0}} \left\| u(\tau+\theta_2,\tau-t,v) - u(\tau+\theta_1,\tau-t,v) \right\| \ge\delta_1 \right\}
\le  \delta_2.
\]
This completes the proof of Lemma \ref{ue6}.
\end{proof}

\section{Existence of Pullback Measure Attractors}
\setcounter{equation}{0}
To establish the existence of pullback measure attractors, we construct the law evolution on the weighted history space and verify the absorption and compactness conditions for its pullback attractor.

Fix $\tau\in\mathbb{R}$ and an $\mathcal{F}_\tau$-measurable initial history $\xi\in L^4(\Omega,\mathcal{C}_r)$. Under \textbf{\textup{(H1)-(H4)}},  Proposition \ref{prop2} and Remark \ref{remark2} give a unique strong solution $u$ of \eqref{eu3}--\eqref{eu4} in $L^4(\Omega,C((-\infty,T],\ell^2))$ for every  $T>\tau$, with $\mathcal{L}_{u_t}\in\mathcal{P}_4(\mathcal{C}_r)$.  By pathwise uniqueness, for all $t\geq a\geq\tau$, we have
\[
u(t,\tau,\xi)=u(t,a,u_a(\cdot,\tau,\xi))..
\]

For any given $\mu\in\mathcal{P}_2(\mathcal{C}_r)$, write $u(t,\tau,\mu)$ for the solution of system \eqref{eu3}--\eqref{eu4} with initial distribution $\mathcal{L}_{u_\tau}=\mu$. Weak uniqueness ensures that the law of each later solution segment depends only on the initial law. For $t\geq\tau$, we define the nonlinear operator $P^*_{\tau,t}:\mathcal{P}_2(\mathcal{C}_r) \to \mathcal{P}_2(\mathcal{C}_r)$ by

For any given $\mu\in\mathcal{P}_4(\mathcal{C}_r)$, write $u(t,\tau,\mu)$ for the solution of system  \eqref{eu3}-\eqref{eu4} with initial distribution $\mathcal{L}_{u_\tau}=\mu$. There is a bit of abuse of notation here, but it should not cause any confusion.  
The weak uniqueness of solutions make its later segment law independent of the realization of the initial history. For $t\ge\tau$ we can therefore define the nonlinear operator $P^*_{\tau,t}$ from $\mathcal{P}_4(\mathcal{C}_r)$ into $\mathcal{P}_4(\mathcal{C}_r)$ by

\be \label{P1}
P^*_{\tau,t}\mu=\mathcal{L}_{u_t(\cdot,\tau,\mu)},\quad\forall t\ge \tau,
\ee
where the segment $u_t(\cdot,\tau,\mu)$ of the solution $u(t,\tau,\mu)$ is expressed as
\[
u_t(s,\tau,\mu)=u(t+s,\tau,\mu),\quad\forall s\in(-\infty,0].
\]
Besides, by Remark \ref{remark2}, the operator $P^*_{\tau,t}$ maps $\mathcal{P}_4(\mathcal{C}_r)$ into itself.

The  operator $P^*_{\tau,t}$ satisfy the semigroup property 
\be\label{P2}
P^*_{\tau,t}=P^*_{a,t}\circ P^*_{\tau,a}, \quad\forall t\geq a\geq\tau,\ \tau\in\mathbb{R}.
\ee

For every $t\geq0$ and $\tau\in\mathbb{R}$, define $\Phi(t,\tau):\mathcal{P}_2(\mathcal{C}_r) \to \mathcal{P}_2(\mathcal{C}_r)$ by
\[
\Phi(t,\tau)\mu=P^*_{\tau,\tau+t}\mu,
\quad\forall\mu\in\mathcal{P}_2(\mathcal{C}_r).
\]
Its restriction to $\mathcal{P}_4(\mathcal{C}_r)$ maps $\mathcal{P}_4(\mathcal{C}_r)$ into itself.

The composition rule \eqref{P2} then yields, for $t,s\in\mathbb{R}^+$, $\tau\in\mathbb{R}$ and $\mu\in\mathcal{P}_4(\mathcal{C}_r)$,
\[
\Phi(t+s,\tau)\mu=\Phi(t,s+\tau)(\Phi(s,\tau)\mu).
\]

Thus $\Phi$ defines a non-autonomous dynamical system on $(\mathcal{P}_4(\mathcal{C}_r),d_{\mathcal{P}(\mathcal{C}_r)})$.
To establish continuity of $\Phi$ on bounded sets $S$ in $\mathcal{P}_4(\mathcal{C}_r)$, we first estimate the distance between two evolved segment laws.

\begin{lem}\label{lem2}
Assume that \textbf{\textup{(H1)-(H4)}} hold. 
The  following  estimate holds for any  $\mu,\varpi\in\mathcal{P}_2(\mathcal{C}_r)$ and $t\ge\tau$:
\[
\mathbb{W}_2 \left( P^*_{\tau,t}\mu, P^*_{\tau,t}\varpi \right)
\le \widetilde{c}_1 \mathbb{W}_2(\mu,\varpi) e^{\widetilde{c}_2(t-\tau)},
\]
where
$
\widetilde{c}_1
= \left[ 3 + \frac{2\nu^{(2r)}}{r} \|L_F\|_{L^\infty(\mathbb{R},\ell^2)}^2 + \frac{3\nu^{(2r)}}{r} \|\chi\|_{L^\infty(\mathbb{R},\ell^2)}^2 (1+2c_1^2) \right]^{\frac12}
$
and
$
\widetilde{c}_2 = 2 + 8\|\psi_4\|_{L^\infty(\mathbb{R},\ell^1)} + 8\|L_F\|_{L^\infty(\mathbb{R},\ell^2)}^2 + 18\|\chi\|_{L^\infty(\mathbb{R},\ell^2)}^2 (1+2c_1^2).
$
\end{lem}

\begin{proof}
Let $u(t):=u(t,\tau,\mu) $ and $v(t):=u(t,\tau,\varpi)$ be two solutions of \eqref{eu3}-\eqref{eu4}. Choose a coupling of the initial histories $u_\tau$ and $v_\tau$ with $ \mathcal{L}_{u_\tau}=\mu, \mathcal{L}_{v_\tau}=\varpi $  and
$ \mathbb{W}_2(\mu,\varpi)^2 = \mathbb{E}(\|u_\tau-v_\tau\|_r^2). $

Apply It\^{o} formula and discard the nonnegative terms from the lattice operator and the linear damping term. For each $t\ge\tau$, the result is
\be\label{e21}
\begin{aligned}
&\mathbb{E}
\left( \sup_{\tau\le\varrho\le t} \|u(\varrho)-v(\varrho)\|^2 \right)  
\le  \mathbb{E}(\|u_\tau(0)-v_\tau(0)\|^2)  \\
& + 2\mathbb{E} \left( \sup_{\tau\le\varrho\le t} \int_\tau^\varrho \Big(u(s)-v(s), f(s,u(s),\mathcal{L}_{u(s)})-f(s,v(s),\mathcal{L}_{v(s)})\Big)ds \right)  \\
& + 2\mathbb{E} \left(\sup_{\tau\le\varrho\le t} \int_\tau^\varrho \Big( u(s)-v(s), F(s,u_s,\mathcal{L}_{u(s)}) -F(s,v_s,\mathcal{L}_{v(s)}) \Big)ds  \right)\\
& + \mathbb{E} \left(\sup_{\tau\le\varrho\le t} \int_\tau^\varrho \Big\| \widetilde{\sigma}(s,u(s),u_s,\mathcal{L}_{u(s)}) - \widetilde{\sigma}(s,v(s),v_s,\mathcal{L}_{v(s)}) \Big\|_{L_2(\ell^2,\ell^2)}^2ds \right) \\
& + 2\mathbb{E} \left(\sup_{\tau\le\varrho\le t} \left| \int_\tau^\varrho \Big( u(s)-v(s), \big[ \widetilde{\sigma} (s,u(s),u_s,\mathcal{L}_{u(s)}) -\widetilde{\sigma} (s,v(s),v_s,\mathcal{L}_{v(s)}) \big]dW(s) \Big) \right| \right).
\end{aligned}
\ee

We estimate the terms on the right-hand side of \eqref{e21} separately. For the second term, by using \eqref{r} and \eqref{f7},  we have
\be\label{er32}
\begin{aligned}
& 2\mathbb{E} \left(\sup_{\tau\le\varrho\le t} \int_\tau^\varrho \Big( u(s)-v(s), f(s,u(s),\mathcal{L}_{u(s)}) - f(s,v(s),\mathcal{L}_{v(s)})  \Big)ds \right) \\
\le & 4\|\psi_4\|_{L^\infty(\mathbb{R},\ell^1)} \int_\tau^t \mathbb{E}\|u(s)-v(s)\|^2ds.
\end{aligned}
\ee
For the third term, by using \eqref{r} and \eqref{F3},  we have that
\be\label{er33}
\begin{aligned}
&2\mathbb{E} \left(
\sup_{\tau\le\varrho\le t} \int_\tau^\varrho \Big( u(s)-v(s), F(s,u_s,\mathcal{L}_{u(s)}) - F(s,v_s,\mathcal{L}_{v(s)}) \Big)ds \right) \\
\le& \left( 1+ 4\|L_F\|_{L^\infty(\mathbb{R},\ell^2)}^2 \right) \int_\tau^t \mathbb{E}\|u(s)-v(s)\|^2ds 
+ \frac{\nu^{(2r)}}{r} \|L_F\|_{L^\infty(\mathbb{R},\ell^2)}^2 \mathbb{E} (\|u_\tau-v_\tau\|_r^2) .
\end{aligned}
\ee
For the fourth term on the right-hand side of \eqref{e21}, by \eqref{r} and \eqref{s3}, we have
\be\label{er34}
\begin{aligned}
&\mathbb{E} \left(\int_\tau^t \Big\| \widetilde{\sigma}(s,u(s),u_s,\mathcal{L}_{u(s)}) - \widetilde{\sigma} (s,v(s),v_s,\mathcal{L}_{v(s)}) \Big\|_{L_2(\ell^2,\ell^2)}^2ds \right) \\
\le & 9\|\chi\|_{L^\infty(\mathbb{R},\ell^2)}^2 \int_\tau^t \mathbb{E}\|u(s)-v(s)\|^2ds + \frac{3\nu^{(2r)}}{2r} \|\chi\|_{L^\infty(\mathbb{R},\ell^2)}^2 \mathbb{E} (\|u_\tau-v_\tau\|_r^2) .
\end{aligned}
\ee
For the last term, by the BDG inequality and \eqref{er34},
\be\label{er35}
\begin{aligned}
& 2\mathbb{E} \left(\sup_{\tau\le\varrho\le t} \left| \int_\tau^\varrho \Big( u(s)-v(s), \big[ \widetilde{\sigma}(s,u(s),u_s,\mathcal{L}_{u(s)}) -\widetilde{\sigma}(s,v(s),v_s,\mathcal{L}_{v(s)}) \big]dW(s) \Big) \right| \right) \\
\le & 2c_1\mathbb{E} \Bigg[ \sup_{\tau\le\varrho\le t} \|u(\varrho)-v(\varrho)\| \left( \int_\tau^t \Big\| \widetilde{\sigma}(s,u(s),u_s,\mathcal{L}_{u(s)}) - \widetilde{\sigma}(s,v(s),v_s,\mathcal{L}_{v(s)}) \Big\|_{L_2(\ell^2,\ell^2)}^2ds \right)^{\frac12} \Bigg]  \\
\le & \frac{1}{2} \mathbb{E} \left( \sup_{\tau\le\varrho\le t} \|u(\varrho)-v(\varrho)\|^2 \right)  \\
& + 18c_1^2 \|\chi\|_{L^\infty(\mathbb{R},\ell^2)}^2 \int_\tau^t \mathbb{E}\|u(s)-v(s)\|^2ds + \frac{3c_1^2\nu^{(2r)}}{r} \|\chi\|_{L^\infty(\mathbb{R},\ell^2)}^2 \mathbb{E}(\|u_\tau-v_\tau\|_r^2) .
\end{aligned}
\ee

Combining \eqref{e21}--\eqref{er35}, we obtain
\[
\begin{aligned}
& \mathbb{E} \left( \sup_{\tau\le\varrho\le t} \|u(\varrho)-v(\varrho)\|^2 \right)  \\
\le & \frac{1}{2}  \mathbb{E} \left( \sup_{\tau\le\varrho\le t} \|u(\varrho)-v(\varrho)\|^2 \right)  \\
& + \Big[ 1 + 4\|\psi_4\|_{L^\infty(\mathbb{R},\ell^1)} + 4\|L_F\|_{L^\infty(\mathbb{R},\ell^2)}^2 + 9\|\chi\|_{L^\infty(\mathbb{R},\ell^2)}^2 (1+2c_1^2) \Big] \int_\tau^t  \mathbb{E}\|u(s)-v(s)\|^2ds  \\
& + \Big[ 1 + \frac{\nu^{(2r)}}{r} \|L_F\|_{L^\infty(\mathbb{R},\ell^2)}^2 + \frac{3\nu^{(2r)}}{2r} \|\chi\|_{L^\infty(\mathbb{R},\ell^2)}^2 (1+2c_1^2) \Big] \mathbb{E} (\|u_\tau-v_\tau\|_r^2) .
\end{aligned}
\]

Then we obtain that for all $t\ge \tau$,
\[
\begin{aligned}
&\mathbb{E} \left( \sup_{\tau\le\varrho\le t} \|u(\varrho)-v(\varrho)\|^2 \right)  \\
\le & \widetilde{c}_2 \int_\tau^t \mathbb{E}\|u(s)-v(s)\|^2ds   \\
& + \left[ 2 + \frac{2\nu^{(2r)}}{r} \|L_F\|_{L^\infty(\mathbb{R},\ell^2)}^2 + \frac{3\nu^{(2r)}}{r} \|\chi\|_{L^\infty(\mathbb{R},\ell^2)}^2 (1+2c_1^2) \right] \mathbb{E} (\|u_\tau-v_\tau\|_r^2) .
\end{aligned}
\]

Observing that
\[
\begin{aligned}
\|u_t-v_t\|_r^2
 \le \|u_\tau-v_\tau\|_r^2 + \sup_{\tau\le\varrho\le t}  \|u(\varrho)-v(\varrho)\|^2,
\end{aligned}
\]
so we have that
\[
\begin{aligned}
\mathbb{E} (\|u_t-v_t\|_r^2)
\le & \widetilde{c}_1^2 \mathbb{E}(\|u_\tau-v_\tau\|_r^2) + \widetilde{c}_2 \int_\tau^t \mathbb{E}\|u_s-v_s\|_r^2ds .
\end{aligned}
\]
Applying Gronwall's inequality gives Lemma \ref{lem2}.
\end{proof}

This stability estimate yields continuity for the weak topology as follows.

\begin{cor}\label{cor1}
Assume that \textbf{\textup{(H1)-(H4)}} hold. For every bounded subset $S$ of $\mathcal{P}_4(\mathcal{C}_r)$, 
the mapping $\Phi(t,\tau)$ is continuous from $(S,d_{\mathcal{P}(\mathcal{C}_r)})$ 
to $(\mathcal{P}_4(\mathcal{C}_r), d_{\mathcal{P}(\mathcal{C}_r)})$ 
for every fixed $t\in\mathbb{R}^+$ and $\tau\in\mathbb{R}$.
\end{cor}

\begin{proof}
First, by Remark \ref{remark2}, for every $\mu\in\mathcal{P}_4(\mathcal{C}_r)$, the corresponding solution segment has a finite fourth moment. Hence, $\Phi(t,\tau)\mu\in\mathcal{P}_4(\mathcal{C}_r),$ so $\Phi(t,\tau)$ is well defined on $\mathcal{P}_4(\mathcal{C}_r)$.

Take $\{\mu_n\}_{n=1}^{\infty}\subset S$ and $\mu\in S$ with 
$d_{\mathcal{P}(\mathcal{C}_r)}(\mu_n,\mu) \to 0  $ as $ n\to\infty.$ 
Since $d_{\mathcal{P}(\mathcal{C}_r)}$ metrizes weak topology on $\mathcal{P}(\mathcal{C}_r)$, this means $ \mu_n \to \mu  $
weakly in $ \mathcal{P}(\mathcal{C}_r).$

Lemma \ref{lem2} gives, for every $n\in\mathbb{N}^+, t\in\mathbb{R}^+$ and $\tau\in\mathbb{R}$,
\be\label{w1}
\mathbb{W}_2 \left( P^*_{\tau,\tau+t}\mu_n, P^*_{\tau,\tau+t}\mu \right)
\le  \widetilde{c}_1 \mathbb{W}_2(\mu_n,\mu) e^{\widetilde{c}_2t}.
\ee

On the other hand, since $\mu_n\to\mu$ weakly, the Skorokhod representation theorem supplies a probability space $(\widetilde{\Omega}, \widetilde{\mathcal{F}}, \widetilde{\mathbb{P}})$ and $\mathcal{C}_r$-valued random variables $u_0$ and $u_{0,n}$ defined on this probability space with $\mathcal{L}_{u_0}=\mu, \mathcal{L}_{u_{0,n}}=\mu_n, $ and
\be\label{lim1}
\lim_{n\to\infty} \|u_{0,n}-u_0\|_r  =0,
\qquad
\widetilde{\mathbb{P}}\text{-a.s.}
\ee

Since $S$ is bounded in $\mathcal{P}_4(\mathcal{C}_r)$, there exists a constant $R>0$ such that
\[
\sup_{n\in\mathbb{N}^+} \widetilde{\mathbb{E}} (\|u_{0,n}\|_r^4)  \le R
\quad \text{and} \quad
\widetilde{\mathbb{E}} (\|u_0\|_r^4)  \le R,
\]
where we write $\widetilde{\mathbb{E}}$ for expectation under $\widetilde{\mathbb{P}}$. Consequently,
\[
\begin{aligned}
\sup_{n\in\mathbb{N}^+} \widetilde{\mathbb{E}}  (\|u_{0,n}-u_0\|_r^4)
 \le  8\sup_{n\in\mathbb{N}^+}  \widetilde{\mathbb{E}} \left( \|u_{0,n}\|_r^4+\|u_0\|_r^4 \right)  
 \le  16R.
\end{aligned}
\]

Therefore, the sequence $\left\{ \|u_{0,n}-u_0\|_r^2 \right\}_{n=1}^{\infty} $ is uniformly integrable. By \eqref{lim1} and the Vitali convergence theorem, we obtain
$ \widetilde{\mathbb{E}} (\|u_{0,n}-u_0\|_r^2)  \to 0  $  as $ n \to \infty. $
The coupling thus satisfies
\[
\mathbb{W}_2(\mu_n,\mu)
\le  \left( \widetilde{\mathbb{E}}  \|u_{0,n}-u_0\|_r^2  \right)^{\frac{1}{2}} \to   0
\quad \text{as }n\to\infty.
\]

Combining \eqref{w1} with the definition of $\Phi(t,\tau)$ gives that
\[
\begin{aligned}
\mathbb{W}_2 \left(\Phi(t,\tau)\mu_n,\Phi(t,\tau)\mu\right)
& = \mathbb{W}_2 \left(P^*_{\tau,\tau+t}\mu_n,P^*_{\tau,\tau+t}\mu\right)  \\
&\le \widetilde{c}_1 \mathbb{W}_2(\mu_n,\mu) e^{\widetilde{c}_2t}   \to  0 
\quad \text{as }n\to\infty.
\end{aligned}
\]

In particular, $\Phi(t,\tau)\mu_n  \to  \Phi(t,\tau)\mu$ weakly in $\mathcal{P}(\mathcal{C}_r)$. Since $d_{\mathcal{P}(\mathcal{C}_r)}$ induces the weak topology, we obtain
\[
d_{\mathcal{P}(\mathcal{C}_r)} \left(\Phi(t,\tau)\mu_n,\Phi(t,\tau)\mu\right)  \to 0 \quad\text{as }n\to\infty.
\]
Hence $\Phi(t,\tau)$ is continuous from $(S,d_{\mathcal{P}(\mathcal{C}_r)})$ to $(\mathcal{P}_4(\mathcal{C}_r), d_{\mathcal{P}(\mathcal{C}_r)})$.
This completes the proof.
\end{proof}

Based on Lemma \ref{lem2}, we conclude that the mapping $\Phi$ defines a non-autonomous dynamical system on $(\mathcal{P}_4(\mathcal{C}_r),d_{\mathcal{P}(\mathcal{C}_r)})$, which is continuous on bounded subsets of $\mathcal{P}_4(\mathcal{C}_r)$. We now construct a $\mathcal{D}$-pullback absorbing family for $\Phi$.

\begin{lem}\label{lem3}
Assume that \textbf{\textup{(H1)-(H4)}}, \eqref{L1} and \eqref{g2} hold. Then $\Phi$ has a closed $\mathcal{D}$-pullback absorbing set $K=\{K(\tau):\tau\in\mathbb{R}\}\in\mathcal{D}$ which is given by, for each $\tau\in\mathbb{R}$,
\be\label{K1}
K(\tau) = \left\{ \mu\in\mathcal{P}_4(\mathcal{C}_r): \int_{\mathcal{C}_r}\|\xi\|_r^4\mu(d\xi)
\le  M_4(\tau) \right\},
\ee
where
\[
M_4(\tau) = M_3 + M_3 \int_{-\infty}^{\tau} e^{2\varepsilon(s-\tau)} \left( \|g(s)\|^4+\|\psi_1(s)\|_1^2 \right)ds,
\]
The constant $\varepsilon>0$ is as in \eqref{L2}, and $M_3>0$ is the constant in Lemma \ref{ue4}.
\end{lem}

\begin{proof}
We first check closedness of $K(\tau)$ in $\bigl(\mathcal{P}_4(\mathcal{C}_r), d_{\mathcal{P}(\mathcal{C}_r)}\bigr)$. Let $\{\mu_n\}_{n=1}^{\infty}\subset K(\tau)$ with $\mu_n\to\mu $ in $ \bigl(\mathcal{P}_4(\mathcal{C}_r), d_{\mathcal{P}(\mathcal{C}_r)}\bigr).$  Thus $\mu_n\to\mu$ weakly in $\mathcal{P}(\mathcal{C}_r)$. Since the map $\xi  \mapsto  \|\xi\|_r^4 $  is nonnegative and lower semicontinuous on $\mathcal{C}_r$,  the Portmanteau theorem gives
\[
\int_{\mathcal{C}_r} \|\xi\|_r^4\mu(d\xi)
\le  \liminf_{n\to\infty} \int_{\mathcal{C}_r}  \|\xi\|_r^4\mu_n(d\xi).
\]
Each $\mu_n\in K(\tau)$ for $n\in\mathbb{N}^+$, and \eqref{K1} gives $\int_{\mathcal{C}_r}  \|\xi\|_r^4\mu_n(d\xi)  \le M_4(\tau).$ Consequently,
\[
\int_{\mathcal{C}_r}  \|\xi\|_r^4\mu(d\xi)  \le M_4(\tau),
\]
which implies that $\mu\in K(\tau)$. Hence $K(\tau)$ is closed.

To check that $K$ is a $\mathcal{D}$-pullback absorbing set for $\Phi$. Let $\tau\in\mathbb{R}$ and $D\in\mathcal{D}$. Lemma \ref{ue4} supplies a $T=T(\tau,D)>0$ such that for $t\ge T$ and every $\mu\in D(\tau-t)$,
\[
\int_{\mathcal{C}_r} \|\xi\|_r^4 \Phi(t,\tau-t)\mu(d\xi)
\le M_3 + M_3 \int_{-\infty}^{\tau} e^{2\varepsilon(s-\tau)} \left( \|g(s)\|^4+\|\psi_1(s)\|_1^2 \right)ds
=  M_4(\tau).
\]
Therefore,
\be\label{K2}
\Phi(t,\tau-t)D(\tau-t) \subseteq K(\tau),
\qquad  \forall t \ge T.
\ee

It remains to verify that $K=\{K(\tau):\tau\in\mathbb{R}\}$ belongs to $\mathcal{D}$. At each $\tau\in\mathbb{R}$, $K(\tau)$ is nonempty and bounded in $\mathcal{P}_4(\mathcal{C}_r)$. Moreover, \eqref{K1} yields $\|K(\tau)\|_{\mathcal{P}_4(\mathcal{C}_r)}^4 \le M_4(\tau).$ Hence,
\[
\begin{aligned}
e^{2\varepsilon\tau} \|K(\tau)\|_{\mathcal{P}_4(\mathcal{C}_r)}^4
 \le e^{2\varepsilon\tau}M_4(\tau)  
 = M_3e^{2\varepsilon\tau} + M_3 \int_{-\infty}^{\tau} e^{2\varepsilon s} \left( \|g(s)\|^4+\|\psi_1(s)\|_1^2\right)ds.
\end{aligned}
\]
The  condition \eqref{g2} gives
\[
\int_{-\infty}^{\tau} e^{2\varepsilon s} \left(\|g(s)\|^4+\|\psi_1(s)\|_1^2\right)ds
\to  0  \quad\text{as }\tau\to-\infty.
\]
Consequently,
\[
\lim_{\tau\to-\infty} e^{2\varepsilon\tau} \|K(\tau)\|_{\mathcal{P}_4(\mathcal{C}_r)}^4 = 0.
\]
Thus,
\[
K=\{K(\tau):\tau\in\mathbb{R}\}\in\mathcal{D}.
\]

Together with \eqref{K2}, this proves that the family $K$ in \eqref{K1} is a closed $\mathcal{D}$-pullback absorbing set for $\Phi$. 
This completes the proof.
\end{proof}

We next verify $\mathcal{D}$-pullback asymptotic compactness of $\Phi$ .

\begin{lem}\label{lem4}
Assume that \textbf{\textup{(H1)-(H4)}}, \eqref{L1} and \eqref{g2} hold. Then the system $\Phi$ is $\mathcal{D}$-pullback asymptotically compact in $(\mathcal{P}_4(\mathcal{C}_r), d_{\mathcal{P}(\mathcal{C}_r)})$.
\end{lem}

\begin{proof}
Fix $\tau\in\mathbb{R}$ and choose $D\in\mathcal{D}, t_n\to\infty$ and $\mu_n\in D(\tau-t_n)$ for $n\in\mathbb{N}^+$. It suffices to extract a subsequence of $\left\{ \Phi(t_n,\tau-t_n)\mu_n \right\}_{n=1}^{\infty}$
converging in $(\mathcal{P}_4(\mathcal{C}_r), d_{\mathcal{P}(\mathcal{C}_r)})$.

For each $n\in\mathbb{N}^+$, choose $v_n \in L^4(\Omega,\mathcal{F}_{\tau-t_n},\mathcal{C}_r)$ such that $\mathcal{L}_{v_n}=\mu_n.$ Use $u(\cdot,\tau-t_n,v_n)$ for the solution of \eqref{eu3}--\eqref{eu4} with initial data $v_n$ at the initial time $\tau-t_n$.

We first prove that, for every fixed spatial and temporal  cut-off, the distributions of the corresponding finite-dimensional parts of the solution segments are tight on the corresponding bounded history intervals.

Take the smooth cutoff function $\varphi:\mathbb{R}\to[0,1]$ from \eqref{jie}. For $m\in\mathbb{N}^+$, define $\varphi_m = \left( \varphi\left(\frac{i}{m}\right) \right)_{i\in\mathbb{Z}}.$ Then we have
\[
\begin{aligned}
u_\tau(\cdot,\tau-t_n,v_n) = \varphi_m u_\tau(\cdot,\tau-t_n,v_n) + (1-\varphi_m) u_\tau(\cdot,\tau-t_n,v_n).
\end{aligned}
\]

Since $\mathcal{D}\subseteq\mathcal{D}_0$, the estimate in Lemma \ref{ue2} gives a $N_1=N_1(\tau,D)\in\mathbb{N}^+$ for which the following holds for every $m \in \mathbb{N}^+$ and $n\ge N_1$:
\be\label{e23}
\begin{aligned}
\mathbb{E} (\left\| (1-\varphi_m) u_\tau(\cdot,\tau-t_n,v_n) \right\|_r^2)
\le  \mathbb{E} (\left\| u_\tau(\cdot,\tau-t_n,v_n) \right\|_r^2)
\le  C_1,
\end{aligned}
\ee
where $C_1=C_1(\tau)>0$ is independent of $n$ and $m$. Given $\delta>0$, by Chebyshev's inequality,  there exists $R=R(\delta,\tau)>0$ such that
\be\label{P3}
\mathbb{P} \left\{ \left\| (1-\varphi_m) u_\tau(\cdot,\tau-t_n,v_n) \right\|_r
>  R(\delta,\tau) \right\} < \frac{\delta}{2}
\ee
for every $m\in\mathbb{N}^+$ and $n\ge N_1$.
By Lemma \ref{ue5}, we infer that for each  $\delta>0$, there exists an integer $k_1=k_1(\tau,\delta,D)$ and $N_2=N_2(\tau,\delta,D)>N_1$ such that for all $n \geq N_2$,
\begin{align} \label{aat4}
\E\left( {\mathop {\sup }\limits_{ - \infty  < \theta  \leq  - k_1} e^{r \theta } \| {u\left( {\tau + \theta,\tau-t_n, v_n }
 \right)} \| } \right) < \frac{\delta }{{10 }}.
\end{align}

On the other hand, for every fixed $k\in\mathbb{N}^+$ and every $\delta_1,\delta_2>0$, 
by Lemma \ref{ue6}, there exist $\eta>0$ and $N_3=N_3(\delta_1,\delta_2,k,\tau,D)>N_2$ such that for all  $n\ge N_3$,
\[
\begin{aligned}
\mathbb{P} \Bigg\{ \sup_{\substack{-k\le\varrho_1\le\varrho_2\le0 \\ \varrho_2-\varrho_1\le\eta}}
& \left\| (1-\varphi_m) u(\tau+\varrho_2,\tau-t_n,v_n)
- (1-\varphi_m) u(\tau+\varrho_1,\tau-t_n,v_n) \right\| > \delta_1 \Bigg\}
\leq  \delta_2.
\end{aligned}
\]
Since the finitely many solution paths with $N_1\le n<N_3$ are almost surely uniformly continuous on $[-k,0]$,  we may decrease $\eta$ if necessary so that the preceding  estimate holds for all $n\ge N_1$.

For each fixed $m$ and $s\in (-\infty,0]$, the truncated value $(1-\varphi_m) u_\tau(s,\tau-t_n,v_n)$ lies in the finite-dimensional space $\left\{ x=(x_i)_{i\in\mathbb{Z}}\in\ell^2: x_i=0\text{ for }|i|>2m \right\}.$ The probability bound \eqref{P3} and the preceding equicontinuity estimate, together with the Arzel\`a--Ascoli theorem and a diagonal argument, imply that for every fixed $k,m\in\mathbb{N}^+$, the family  $\left\{\mathcal{L}_{(1-\varphi_m)u_\tau(\cdot,\tau-t_n,v_n)|_{[-k,0]}}\right\}_{n=N_1}^{\infty}$  is tight in $C([-k,0],\R^{4m+1})$. 

In particular, taking $k=k_1$, for the given $\delta>0$ and fixed $m\in\mathbb{N}^+$, there exists a compact subset $Z_{\delta,m}$ of $C_r([-k_1,0],\R^{4{m}+1})$ satisfying
\be\label{P4}
\mathbb{P} \left\{ (1-\varphi_m) u_\tau(\cdot,\tau-t_n,v_n)|[-k_1,0] \in Z_{\delta,m} \right\}
> 1-\delta,  \qquad   n \ge N_1.
\ee

Since the finitely many probability measures corresponding to $n<N_1$ are tight individually, it follows that, for every  fixed $m\in\mathbb{N}^+$,
\be\label{fe1}
\left\{ \mathcal{L}_{(1-\varphi_m) u_\tau(\cdot,\tau-t_n,v_n)|[-k_1,0]}  \right\}_{n=1}^{\infty} \quad  \text{is tight in }C([-k_1,0],\R^{4{m}+1}).
\ee

We next use the uniform spatial and temporal tail estimates to pass from the finite-dimensional parts to the full solution segments.
For any $h\in C([-k_1,0],\R^{4m+1})$, identifying $\R^{4m+1}$ with the corresponding coordinate subspace of $\ell^2$, we extend $h$ to $(-\infty,0]$ by setting its value equal to $h(-k_1)$ for $\theta<-k_1$. Thus the extended path is
$h(\max\{\cdot,-k_1\})$, which is continuous on $(-\infty,0]$ and belongs to $\mathcal{C}_r$ since $e^{r\theta}h(-k_1)\to0$ as $\theta\to-\infty$.
Moreover, for any $h_1,h_2\in C([-k_1,0],\R^{4m+1})$,
\[
\begin{aligned}
&\|h_1(\max\{\cdot,-k_1\})-h_2(\max\{\cdot,-k_1\})\|_r
=\sup_{-k_1\le\theta\le0}e^{r\theta}\|h_1(\theta)-h_2(\theta)\|
\le\sup_{-k_1\le\theta\le0}\|h_1(\theta)-h_2(\theta)\|.
\end{aligned}
\]
Therefore, the extension map is continuous from $C([-k_1,0],\R^{4m+1})$ into $\mathcal{C}_r$.

For the fixed $k_1$, by Lemma \ref{ue3}, there exist $m_0=m_0(\delta,\tau,D,k_1) \in \mathbb{N}^+$ and $N_4=N_4(\delta,\tau,D,k_1)\ge N_3$ such that for all  $n\ge N_4$,
\be\label{e25}
&\mathbb{E} \left\| \varphi_{m_0} u_\tau(\cdot,\tau-t_n,v_n)|[-k_1,0] \right\|_r^2
\leq  \mathbb{E}  \left( \sup_{-k_1\le\varrho\le0} \sum_{|i|\ge m_0} \left| u_i(\tau+\varrho,\tau-t_n,v_n) \right|^2 \right)
<  \frac{1}{25}\delta^2.
\ee

Consequently, by the Cauchy--Schwarz inequality,
\be\label{ae25}
\mathbb{E} \left\| \varphi_{m_0} u_\tau(\cdot,\tau-t_n,v_n)|[-k_1,0] \right\|_r
<  \frac{\delta}{5},  \qquad   n\ge N_4.
\ee

By \eqref{fe1} and the continuity of the extension map, the family
$\left\{\mathcal{L}_{(1-\varphi_{m_0})u_\tau(\max\{\cdot,-k_1\},\tau-t_n,v_n)}\right\}_{n=N_4}^{\infty}$  is tight in $\mathcal{C}_r$. Since the space $\mathcal{C}_r$ is Polish, Prokhorov's theorem implies that this family is relatively compact in $(\mathcal{P}(\mathcal{C}_r), d_{\mathcal{P}(\mathcal{C}_r)})$. Hence it is totally bounded. Therefore, there exist $n_1,\ldots,n_l\ge N_4$ such that
\be\label{fe2}
\begin{aligned}
&\left\{\mathcal{L}_{(1-\varphi_{m_0})u_\tau(\max\{\cdot,-k_1\},\tau-t_n,v_n)}\right\}_{n=N_4}^{\infty}
\subset \bigcup_{j=1}^{l} B\left(\mathcal{L}_{(1-\varphi_{m_0})u_\tau(\max\{\cdot,-k_1\},\tau-t_{n_j},v_{n_j})},\frac{\delta}{5}\right),
\end{aligned}
\ee
where the balls are taken in $(\mathcal{P}(\mathcal{C}_r), d_{\mathcal{P}(\mathcal{C}_r)})$.

We claim that
\be\label{fe3}
\begin{aligned}
\left\{ \mathcal{L}_{u_\tau(\cdot,\tau-t_n,v_n)} \right\}_{n=N_4}^{\infty}
\subset  \bigcup_{j=1}^{l} B\left( \mathcal{L}_{u_\tau(\cdot,\tau-t_{n_j},v_{n_j})}, \delta \right).
\end{aligned}
\ee

Indeed, for every $n\ge N_4$, by \eqref{fe2} there exists $j_0 \in \{1,\ldots,l\}$ such that
\be\label{fe4}
\begin{aligned}
&d_{\mathcal{P}(\mathcal{C}_r)}\Big(\mathcal{L}_{(1-\varphi_{m_0})u_\tau(\max\{\cdot,-k_1\},\tau-t_n,v_n)},
\mathcal{L}_{(1-\varphi_{m_0})u_\tau(\max\{\cdot,-k_1\},\tau-t_{n_{j_0}},v_{n_{j_0}})}\Big)
< \frac{\delta}{5}.
\end{aligned}
\ee

For every $n\ge N_4$ and $\theta<-k_1$, we have
\[
\begin{aligned}
&e^{r\theta}\|u(\tau+\theta,\tau-t_n,v_n)
-(1-\varphi_{m_0})u(\tau-k_1,\tau-t_n,v_n)\|\\
\le\ &e^{r\theta}\|u(\tau+\theta,\tau-t_n,v_n)\|
+e^{-rk_1}\|u(\tau-k_1,\tau-t_n,v_n)\|\\
\le\ &2\sup_{-\infty<\varrho\le-k_1}e^{r\varrho}\|u(\tau+\varrho,\tau-t_n,v_n)\|.
\end{aligned}
\]
For $-k_1\le\theta\le0$, the difference is $\varphi_{m_0}u(\tau+\theta,\tau-t_n,v_n)$. Hence, by \eqref{aat4} and \eqref{ae25}, for every $n\ge N_4$,
\[
\begin{aligned}
&\mathbb{E}\Big\|u_\tau(\cdot,\tau-t_n,v_n)
-(1-\varphi_{m_0})u_\tau(\max\{\cdot,-k_1\},\tau-t_n,v_n)\Big\|_r\\
\le\ &2\mathbb{E}\left(\sup_{-\infty<\theta\le-k_1}e^{r\theta}
\|u(\tau+\theta,\tau-t_n,v_n)\|\right)
+\mathbb{E}\left\|\varphi_{m_0}u_\tau(\cdot,\tau-t_n,v_n)|_{[-k_1,0]}\right\|_r\\
<\ &\frac{\delta}{5}+\frac{\delta}{5}=\frac{2\delta}{5}.
\end{aligned}
\]

Thus, by the definition of $d_{\mathcal{P}(\mathcal{C}_r)}$, applying \eqref{fe4} and the preceding estimate, for $n\ge N_4$, we get
\[
\begin{aligned}
&d_{\mathcal{P}(\mathcal{C}_r)}
\left(\mathcal{L}_{u_\tau(\cdot,\tau-t_n,v_n)},
\mathcal{L}_{u_\tau(\cdot,\tau-t_{n_{j_0}},v_{n_{j_0}})}\right)\\
\le\ &d_{\mathcal{P}(\mathcal{C}_r)}\Big(
\mathcal{L}_{(1-\varphi_{m_0})u_\tau(\max\{\cdot,-k_1\},\tau-t_n,v_n)},
\mathcal{L}_{(1-\varphi_{m_0})u_\tau(\max\{\cdot,-k_1\},\tau-t_{n_{j_0}},v_{n_{j_0}})}\Big)\\
& +\mathbb{E}\Big\|u_\tau(\cdot,\tau-t_n,v_n)
-(1-\varphi_{m_0})u_\tau(\max\{\cdot,-k_1\},\tau-t_n,v_n)\Big\|_r\\
& +\mathbb{E}\Big\|u_\tau(\cdot,\tau-t_{n_{j_0}},v_{n_{j_0}})
-(1-\varphi_{m_0})u_\tau(\max\{\cdot,-k_1\},\tau-t_{n_{j_0}},v_{n_{j_0}})\Big\|_r\\
<\ &\frac{\delta}{5}+\frac{2\delta}{5}+\frac{2\delta}{5}=\delta.
\end{aligned}
\]
This proves \eqref{fe3}.

Adding the finitely many terms with $n<N_4$ to the finite covering in \eqref{fe3} gives a finite covering of the entire family by balls of radius $\delta$. Since $\delta>0$ is arbitrary, $\left\{ \mathcal{L}_{u_\tau(\cdot,\tau-t_n,v_n)} \right\}_{n=1}^{\infty}$ is totally bounded in $(\mathcal{P}(\mathcal{C}_r), d_{\mathcal{P}(\mathcal{C}_r)})$. Since $(\mathcal{P}(\mathcal{C}_r), d_{\mathcal{P}(\mathcal{C}_r)})$ is a complete metric space, the sequence is relatively compact. Therefore, passing to a subsequence if necessary (not relabeled), there exists $\varpi\in\mathcal{P}(\mathcal{C}_r)$ such that
\be\label{fe5}
\mathcal{L}_{u_\tau(\cdot,\tau-t_n,v_n)}
\to \varpi \quad\text{in } (\mathcal{P}(\mathcal{C}_r), d_{\mathcal{P}(\mathcal{C}_r)}).
\ee
Equivalently, we have 
$\mathcal{L}_{u_\tau(\cdot,\tau-t_n,v_n)}  \rightharpoonup  \varpi$  
weakly in $ \mathcal{P}(\mathcal{C}_r).$

We still need to prove that $\varpi\in\mathcal{P}_4(\mathcal{C}_r)$. Let $K=\{K(\tau):\tau\in\mathbb{R}\}$ be the $\mathcal{D}$-pullback absorbing set from Lemma \ref{lem3}. Since $t_n\to\infty$, there exists a $N_5=N_5(\tau,D)\in\mathbb{N}^+$ such that, for all $n\ge N_5$,
\be\label{fe6}
\mathcal{L}_{u_\tau(\cdot,\tau-t_n,v_n)} = \Phi(t_n,\tau-t_n)\mu_n  \in K(\tau).
\ee

The definition \eqref{K1} then gives
\[
\int_{\mathcal{C}_r} \|\xi\|_r^4 \mathcal{L}_{u_\tau(\cdot,\tau-t_n,v_n)}(d\xi) 
\le  M_4(\tau),   \qquad  n \ge N_5.
\]
Since the mapping $\xi\mapsto\|\xi\|_r^4$ is nonnegative and continuous on $\mathcal{C}_r$, by  \eqref{fe5} and the Portmanteau theorem,
\[
\begin{aligned}
\int_{\mathcal{C}_r}  \|\xi\|_r^4\varpi(d\xi)
 \le \liminf_{n\to\infty}  \int_{\mathcal{C}_r}  \|\xi\|_r^4  \mathcal{L}_{u_\tau(\cdot,\tau-t_n,v_n)}(d\xi)   
 \le   M_4(\tau).
\end{aligned}
\]
Therefore,
\[
\varpi \in K(\tau)  \subseteq  \mathcal{P}_4(\mathcal{C}_r).
\]

Finally, by the definition of $\Phi$, we have
\[
\mathcal{L}_{u_\tau(\cdot,\tau-t_n,v_n)}=\Phi(t_n,\tau-t_n)\mu_n.
\]
Thus the sequence $\left\{ \Phi(t_n,\tau-t_n)\mu_n \right\}_{n=1}^{\infty}$ has a subsequence converging to $\varpi$ in $(\mathcal{P}_4(\mathcal{C}_r), d_{\mathcal{P}(\mathcal{C}_r)})$.  Hence $\Phi$ is $\mathcal{D}$-pullback asymptotically compact in $(\mathcal{P}_4(\mathcal{C}_r), d_{\mathcal{P}(\mathcal{C}_r)})$. This completes the proof.
\end{proof}

The continuity, absorption and compactness properties give the existence and uniqueness of
the $\mathcal{D}$-pullback measure attractor of $\Phi$.

\begin{theorem} \label{thm1}
Assume that \textbf{\textup{(H1)-(H4)}}, \eqref{L1} and \eqref{g2} hold. Then the system $\Phi$ has a unique $\mathcal{D}$-pullback measure attractor $\mathcal{A}=\{\mathcal{A}(\tau):\tau\in\mathbb{R}\}\in\mathcal{D}$.
\end{theorem}

\begin{proof}
Apply the criterion in Proposition \ref{prop1}, using Lemmas \ref{lem2}, \ref{lem3} and \ref{lem4}. We can get the existence and uniqueness of the measure attractor $\mathcal{A}$.
\end{proof}

\section{Singleton Attractors and Exponential Mixing of Invariant Measures}
We want to know when the pullback measure attractor of \eqref{eu3}--\eqref{eu4} only has a single measure at each time. In the autonomous case, the same contraction estimate yields a unique invariant measure and exponential mixing.

In the following, in addition to \eqref{L1} for $\lambda$, impose the following condition:
\be \label{L3}
\begin{aligned}
\lambda > & 8\|\psi_4\|_{L^\infty(\mathbb{R},\ell^1)} + \frac{8}{\lambda} \bigl(1+\nu^{(2r)}\bigr) \|L_F\|_{L^\infty(\mathbb{R},\ell^2)}^2  
+ 6\bigl(2+\nu^{(2r)}\bigr) \bigl(1+4c_1^2\bigr)  \|\chi\|_{L^\infty(\mathbb{R},\ell^2)}^2 .
\end{aligned}
\ee

Conditions \eqref{L1} and \eqref{L3} allow a sufficiently small choice of $\varepsilon\in(0,1) \cap (0,2r)$ for which \eqref{L2} and the following inequality both hold:
\be \label{L4}
\begin{aligned}
\lambda-\varepsilon  > & 8\|\psi_4\|_{L^\infty(\mathbb{R},\ell^1)} + \frac{8}{\lambda} \bigl(1+\nu^{(2r)}\bigr) \|L_F\|_{L^\infty(\mathbb{R},\ell^2)}^2  
 + 6\bigl(2+\nu^{(2r)}\bigr) \bigl(1+4c_1^2\bigr) \|\chi\|_{L^\infty(\mathbb{R},\ell^2)}^2 .
\end{aligned}
\ee

The extra  condition \eqref{L3} gives the following  estimate.

\begin{lem}\label{lem5}
Assume that \textbf{\textup{(H1)-(H4)}} and \eqref{L3} hold. For every $\tau\in\mathbb{R}, t\in\mathbb{R}^+$ and $\mu,\widetilde{\mu}\in\mathcal{P}_2(\mathcal{C}_r)$,  we have
\[
\mathbb{E} \left( \left\| u_\tau(\cdot,\tau-t,\mu) - u_\tau(\cdot,\tau-t,\widetilde{\mu}) \right\|_r^2 \right)
\le \widetilde{c}_3 \mathbb{W}_2(\mu,\widetilde{\mu})^2 e^{-\varepsilon t},
\]
where $\varepsilon>0$ is taken from \eqref{L4} and
\[
\widetilde{c}_3
= 5 + \frac{8\nu^{(2r)}}{2r-\varepsilon} \|L_F\|_{L^\infty(\mathbb{R},\ell^2)}^2 + \frac{12\nu^{(2r)}}{2r-\varepsilon} \bigl(1+4c_1^2\bigr) \|\chi\|_{L^\infty(\mathbb{R},\ell^2)}^2 .
\]
\end{lem}

\begin{proof}
Choose $\mathcal{C}_r$-valued initial histories $u_{\tau-t}$ and $v_{\tau-t}$ such that $\mathcal{L}_{u_{\tau-t}}=\mu, \mathcal{L}_{v_{\tau-t}}=\widetilde{\mu},$ with $\mathbb{E} (\|u_{\tau-t}-v_{\tau-t}\|_r^2) = \mathbb{W}_2(\mu,\widetilde{\mu})^2.$ Let $u(\varrho) := u(\varrho,\tau-t,u_{\tau-t}), v(\varrho) := u(\varrho,\tau-t,v_{\tau-t}) $ be the corresponding solutions of \eqref{eu3}-\eqref{eu4}, driven by the same Wiener process.

Applying the It\^{o} formula, we obtain for all $\varrho \ge \tau-t,$
\be\label{e27}
\begin{aligned}
& \mathbb{E} \left( \sup_{\tau-t\le\varrho\le\tau} e^{\varepsilon\varrho} \|u(\varrho)-v(\varrho)\|^2 \right) + (2\lambda-\varepsilon) \mathbb{E} \int_{\tau-t}^{\tau} e^{\varepsilon s} \|u(s)-v(s)\|^2ds   \\
\le& 2e^{\varepsilon(\tau-t)} \mathbb{E} (\|u_{\tau-t}(0)-v_{\tau-t}(0)\|^2)  \\
&+ 4\mathbb{E} \left( \sup_{\tau-t\le\varrho\le\tau} \int_{\tau-t}^{\varrho} e^{\varepsilon s} \Big( u(s)-v(s), f(s,u(s),\mathcal{L}_{u(s)}) - f(s,v(s),\mathcal{L}_{v(s)}) \Big)ds \right) \\
&+ 4\mathbb{E} \left(\sup_{\tau-t\le\varrho\le\tau} \int_{\tau-t}^{\varrho} e^{\varepsilon s} \Big( u(s)-v(s), F(s,u_s,\mathcal{L}_{u(s)}) - F(s,v_s,\mathcal{L}_{v(s)}) \Big)ds\right) \\
&+ 2\mathbb{E} \left(\sup_{\tau-t\le\varrho\le\tau} \int_{\tau-t}^{\varrho} e^{\varepsilon s} \Big\| \widetilde{\sigma} (s,u(s),u_s,\mathcal{L}_{u(s)}) - \widetilde{\sigma} (s,v(s),v_s,\mathcal{L}_{v(s)}) \Big\|_{L_2(\ell^2,\ell^2)}^2ds \right)\\
&+ 4\mathbb{E} \left(\sup_{\tau-t\le\varrho\le\tau} \left| \int_{\tau-t}^{\varrho} e^{\varepsilon s} \Big( u(s)-v(s), \big[ \widetilde{\sigma}(s,u(s),u_s,\mathcal{L}_{u(s)}) - \widetilde{\sigma}(s,v(s),v_s,\mathcal{L}_{v(s)}) \big]dW(s) \Big) \right| \right).
\end{aligned}
\ee

We first record the following estimate. Since $0<\varepsilon<2r$, the calculation in Lemma \ref{ue2} gives
\[
\begin{aligned}
& \int_{\tau-t}^{\tau} e^{\varepsilon s} \mathbb{E} \int_{-\infty}^{0} \|u(s+\theta)-v(s+\theta)\|^2 \nu(d\theta)ds \\
\le & \frac{\nu^{(2r)}}{2r-\varepsilon} e^{\varepsilon(\tau-t)} \mathbb{E} (\|u_{\tau-t}-v_{\tau-t}\|_r^2)  + \nu^{(\varepsilon)} \int_{\tau-t}^{\tau} e^{\varepsilon s} \mathbb{E} \|u(s)-v(s)\|^2ds.
\end{aligned}
\]

We now estimate the terms on the right-hand side of \eqref{e27} separately. For the second term , by \eqref{r} and \eqref{f7}, we obtain
\be \label{er36}
\begin{aligned}
& 4\mathbb{E} \left(\sup_{\tau-t\le\varrho\le\tau} \int_{\tau-t}^{\varrho} e^{\varepsilon s} \Big( u(s)-v(s), f(s,u(s),\mathcal{L}_{u(s)}) - f(s,v(s),\mathcal{L}_{v(s)}) \Big)ds  \right)\\
\le&  8 \|\psi_4\|_{L^\infty(\mathbb{R},\ell^1)} \int_{\tau-t}^{\tau} e^{\varepsilon s} \mathbb{E}  \|u(s)-v(s)\|^2ds.
\end{aligned}
\ee

For the third term , by \eqref{r} and \eqref{F3} , we have
\be \label{er37}
\begin{aligned}
& 4\mathbb{E} \left(\sup_{\tau-t\le\varrho\le\tau} \int_{\tau-t}^{\varrho} e^{\varepsilon s}  \Big( u(s)-v(s), F(s,u_s,\mathcal{L}_{u(s)}) - F(s,v_s,\mathcal{L}_{v(s)}) \Big)ds \right) \\
\le & \left[ \lambda + \frac{8}{\lambda} \|L_F\|_{L^\infty(\mathbb{R},\ell^2)}^2 \bigl(1+\nu^{(\varepsilon)}\bigr) \right] \int_{\tau-t}^{\tau} e^{\varepsilon s} \mathbb{E}\|u(s)-v(s)\|^2ds  \\
&+  \frac{8\nu^{(2r)}}{\lambda(2r-\varepsilon)} \|L_F\|_{L^\infty(\mathbb{R},\ell^2)}^2 e^{\varepsilon(\tau-t)} \mathbb{E} (\|u_{\tau-t}-v_{\tau-t}\|_r^2).
\end{aligned}
\ee

For the fourth term , by \eqref{r} and \eqref{s3} , we get
\be \label{er38}
\begin{aligned}
&2\mathbb{E} \left(\sup_{\tau-t\le\varrho\le\tau}\int_{\tau-t}^\varrho e^{\varepsilon s}\|\tilde{\sigma}(s,u(s),u_s,\mathcal{L}_{u(s)})-\tilde{\sigma}(s,v(s),v_s,\mathcal{L}_{v(s)})\|_{L_2(\ell^2,\ell^2)}^2ds  \right)\\
\le& 6(2+\nu^{(\varepsilon)}) \|\chi\|_{L^\infty(\mathbb{R},\ell^2)}^2\int_{\tau-t}^\tau\mathbb{E}\left(e^{\varepsilon s}\|u(s)-v(s)\|^2\right)ds \\
& + \frac{6\nu^{(2r)}}{2r-\varepsilon} e^{\varepsilon(\tau-t)} \|\chi\|_{L^\infty(\mathbb{R},\ell^2)}^2 \mathbb{E} (\|u_{\tau-t}-v_{\tau-t}\|_r^2).
\end{aligned}
\ee

For the last term , by the BDG inequality, \eqref{r}, \eqref{s3} and \eqref{er38}, we have
\be \label{er39}
\begin{aligned}
& 4\mathbb{E} \left(\sup_{\tau-t\le\varrho\le\tau}\left|\int_{\tau-t}^\varrho e^{\varepsilon s}(u(s)-v(s)),[\tilde{\sigma}(s,u(s),u_s,\mathcal{L}_{u(s)})-\tilde{\sigma}(s,v(s),v_s,\mathcal{L}_{v(s)})]dW(s)\right| \right)\\
\le & 4c_1\mathbb{E}\left\{\sup_{\tau-t\le\varrho\le\tau}e^{\frac{\varepsilon\varrho}{2}} \|u(\varrho)-v(\varrho)\|  \cdot  \left(\int_{\tau-t}^\tau e^{\varepsilon s}\|\tilde{\sigma}(s,u(s),u_s,\mathcal{L}_{u(s)})-\tilde{\sigma}(s,v(s),v_s,\mathcal{L}_{v(s)})\|_{L_2(\ell^2,\ell^2)}^2ds\right)^{\frac{1}{2}}\right\}\\
\le & \frac{1}{2}\mathbb{E}\left(\sup_{\tau-t\le\varrho\le\tau}e^{\varepsilon\varrho}\|u(\varrho)-v(\varrho)\|^2\right)\\
& + 8c_1^2\int_{\tau-t}^\tau\mathbb{E} \left(e^{\varepsilon s}\|\tilde{\sigma}(s,u(s),u_s,\mathcal{L}_{u(s)})-\tilde{\sigma}(s,v(s),v_s,\mathcal{L}_{v(s)})\|_{L_2(\ell^2,\ell^2)}^2 \right)ds\\
\le&\frac{1}{2}\mathbb{E}\left(\sup_{\tau-t\le\varrho\le\tau}e^{\varepsilon\varrho}\|u(\varrho)-v(\varrho)\|^2\right)+24c_1^2 (2+\nu^{(\varepsilon)})\|\chi\|_{L^\infty(\mathbb{R},\ell^2)}^2\int_{\tau-t}^\tau\mathbb{E}\left(e^{\varepsilon s}\|u(s)-v(s)\|^2\right)ds\\
&+\frac{24c_1^2\nu^{(2r)}}{2r-\varepsilon} e^{\varepsilon(\tau-t)} \|\chi\|_{L^\infty(\mathbb{R},\ell^2)}^2 \mathbb{E} (\|u_{\tau-t}-v_{\tau-t}\|_r^2).
\end{aligned}
\ee

Combining  \eqref{e27} - \eqref{er39}, we obtain
\be\label{e28}
\begin{aligned}
&\mathbb{E} \left( \sup_{\tau-t\le\varrho\le\tau} e^{\varepsilon\varrho} \|u(\varrho)-v(\varrho)\|^2 \right) + (2\lambda-\varepsilon) \int_{\tau-t}^{\tau} e^{\varepsilon s} \mathbb{E} \|u(s)-v(s)\|^2ds  \\
\le & \frac{1}{2} \mathbb{E} \left( \sup_{\tau-t\le\varrho\le\tau} e^{\varepsilon\varrho} \|u(\varrho)-v(\varrho)\|^2 \right)  \\
&+ \Bigg[ 8\|\psi_4\|_{L^\infty(\mathbb{R},\ell^1)} + \lambda + \frac{8}{\lambda} \|L_F\|_{L^\infty(\mathbb{R},\ell^2)}^2 \bigl(1+\nu^{(\varepsilon)}\bigr) + 6\bigl(2+\nu^{(\varepsilon)}\bigr) \bigl(1+4c_1^2\bigr) \|\chi\|_{L^\infty(\mathbb{R},\ell^2)}^2 \Bigg]  \\
&\qquad \times  \int_{\tau-t}^{\tau} e^{\varepsilon s} \mathbb{E} \|u(s)-v(s)\|^2ds  \\
&+  \Bigg[ 2 + \frac{8\nu^{(2r)}} {\lambda(2r-\varepsilon)} \|L_F\|_{L^\infty(\mathbb{R},\ell^2)}^2 + \frac{6\nu^{(2r)}}{2r-\varepsilon} \bigl(1+4c_1^2\bigr) \|\chi\|_{L^\infty(\mathbb{R},\ell^2)}^2 \Bigg] e^{\varepsilon(\tau-t)} \mathbb{E} (\|u_{\tau-t}-v_{\tau-t}\|_r^2).
\end{aligned}
\ee

Because $0<\varepsilon<2r$, we have $\nu^{(\varepsilon)} \le \nu^{(2r)}. $ Then \eqref{L4}  gives
\be\label{e29}
\begin{aligned}
& \mathbb{E} \left( \sup_{\tau-t\le\varrho\le\tau} e^{\varepsilon\varrho} \|u(\varrho)-v(\varrho)\|^2 \right)  \\
\le & \Bigg[ 4 + \frac{16\nu^{(2r)}} {\lambda(2r-\varepsilon)} \|L_F\|_{L^\infty(\mathbb{R},\ell^2)}^2 + \frac{12\nu^{(2r)}}{2r-\varepsilon} \bigl(1+4c_1^2\bigr) \|\chi\|_{L^\infty(\mathbb{R},\ell^2)}^2 \Bigg]  
e^{\varepsilon(\tau-t)}
\mathbb{E} (\|u_{\tau-t}-v_{\tau-t}\|_r^2).
\end{aligned}
\ee

Finally, by the definition of the $\mathcal{C}_r$-norm,
\[
\begin{aligned}
\|u_\tau-v_\tau\|_r^2
&\le e^{-2rt}  \|u_{\tau-t}-v_{\tau-t}\|_r^2 + \sup_{\tau-t\le s\le\tau} e^{2r(s-\tau)} \|u(s)-v(s)\|^2   \\
&\le  e^{-2rt}  \|u_{\tau-t}-v_{\tau-t}\|_r^2  + e^{-\varepsilon\tau} \sup_{\tau-t\le s\le\tau} e^{\varepsilon s} \|u(s)-v(s)\|^2.
\end{aligned}
\]
Since $\varepsilon<2r$, by \eqref{e29} we obtain
\[
\begin{aligned}
\mathbb{E} (\|u_\tau-v_\tau\|_r^2)
\le & \Bigg[ 5 + \frac{8\nu^{(2r)}}{2r-\varepsilon} \|L_F\|_{L^\infty(\mathbb{R},\ell^2)}^2  + \frac{12\nu^{(2r)}}{2r-\varepsilon} \bigl(1+4c_1^2\bigr) \|\chi\|_{L^\infty(\mathbb{R},\ell^2)}^2 \Bigg]  \\
&\quad \cdot e^{-\varepsilon t}
  \mathbb{E}(\|u_{\tau-t}-v_{\tau-t}\|_r^2).
\end{aligned}
\]
Using
$
\mathbb{E} (\|u_{\tau-t}-v_{\tau-t}\|_r^2)
=  \mathbb{W}_2(\mu,\widetilde{\mu})^2,
$
we finally obtain
\[
\begin{aligned}
\mathbb{E} \left( \left\|  u_\tau(\cdot,\tau-t,\mu) -  u_\tau(\cdot,\tau-t,\widetilde{\mu}) \right\|_r^2 \right)
\le  \widetilde{c}_3  e^{-\varepsilon t} \mathbb{W}_2(\mu,\widetilde{\mu})^2.
\end{aligned}
\]
This completes the proof.
\end{proof}

As an immediate consequence of Lemma \ref{lem5}, we obtain the following result.

\begin{cor}\label{cor2}
Assume that \textbf{\textup{(H1)-(H4)}} and \eqref{L3} hold. Then for every $\tau\in\mathbb{R}$, $t\in\mathbb{R}^{+}$ and $\mu,\widetilde{\mu}\in\mathcal{P}_2(\mathcal{C}_r)$, we have
\[
\mathbb{W}_2  \left( P^*_{\tau-t,\tau}\mu, P^*_{\tau-t,\tau}\widetilde{\mu} \right)
\le  \widetilde{c}_3^{\frac12} e^{-\frac12\varepsilon t} \mathbb{W}_2(\mu,\widetilde{\mu}),
\]
where $\varepsilon>0$ is chosen as in \eqref{L4}, and $\widetilde{c}_3$ is the constant given in  Lemma \ref{lem5}.
\end{cor}

With the preparations above, we now apply Lemma \ref{lem5} to prove the main results of this section.

\begin{theorem}\label{thm2}
Assume that \textbf{\textup{(H1)-(H4)}}, \eqref{L1}, \eqref{g2} and \eqref{L3} hold. Then the following results hold:
\begin{itemize}
\item[(i)]
The $\mathcal{D}$-pullback measure attractor $\mathcal{A}$ of $\Phi$ is a singleton at every time; that is, for every $\tau\in\mathbb{R}$, $\mathcal{A}(\tau)=\{\mu(\tau)\}$ for some $\mu(\tau)\in\mathcal{P}_4(\mathcal{C}_r)$.

\item[(ii)]
If $f$, $F$, $g$ and $\sigma$ are time independent, then  the infinite-delay equation \eqref{eu3} has a unique invariant measure $\mu\in\mathcal{P}_4(\mathcal{C}_r)$. Moreover, $\mu$ is exponentially mixing in the sense that for every $\varpi\in\mathcal{P}_2(\mathcal{C}_r)$,
\be\label{w2}
\mathbb{W}_2 \left(P^*_{0,t}\varpi,\mu \right)
\le  \widetilde{c}_3^{\frac12} e^{-\frac12\varepsilon t} \mathbb{W}_2(\varpi,\mu),
\quad \forall t \ge 0,
\ee
where $\varepsilon>0$ is from \eqref{L4} and the constant $\widetilde{c}_3$ from Lemma \ref{lem5}.
\end{itemize}
\end{theorem}

\begin{proof}
(i)  Theorem \ref{thm1} gives the unique $\mathcal{D}$-pullback measure attractor $\mathcal{A} =  \{\mathcal{A}(\tau):\tau\in\mathbb{R}\}$ of $\Phi$. We show that $\mathcal{A}(\tau)$ consists of a  single point for every $\tau\in\mathbb{R}$.

Fix $\tau\in\mathbb{R}$ and take $\mu,\widetilde{\mu}\in\mathcal{A}(\tau)$. Choose a positive sequence $\{t_n\}_{n=1}^{\infty}$ with $t_n\to\infty$. By the invariance of $\mathcal{A}$, for every $n\in\mathbb{N}^+$, there exist $ \mu_{\tau-t_n}, \widetilde{\mu}_{\tau-t_n} \in \mathcal{A}(\tau-t_n)$ such that
\[
\mu = \Phi(t_n,\tau-t_n)\mu_{\tau-t_n} =  P^*_{\tau-t_n,\tau}\mu_{\tau-t_n}
\]
and
\[
\widetilde{\mu} = \Phi(t_n,\tau-t_n)\widetilde{\mu}_{\tau-t_n} 
=  P^*_{\tau-t_n,\tau}\widetilde{\mu}_{\tau-t_n}.
\]

Since $d_{\mathcal{P}(\mathcal{C}_r)}$ is defined by bounded Lipschitz test functions, we have
\[
d_{\mathcal{P}(\mathcal{C}_r)} (\mu,\widetilde{\mu})
\le  \mathbb{W}_2(\mu,\widetilde{\mu}).
\]

Therefore, by Corollary \ref{cor2},
\be\label{dp1}
\begin{aligned}
d_{\mathcal{P}(\mathcal{C}_r)} (\mu,\widetilde{\mu})
& \le \mathbb{W}_2 \left(P^*_{\tau-t_n,\tau}\mu_{\tau-t_n},P^*_{\tau-t_n,\tau} \widetilde{\mu}_{\tau-t_n}  \right)  \\
& \le \widetilde{c}_3^{\frac{1}{2}} e^{-\frac{1}{2}\varepsilon t_n} \mathbb{W}_2 \left(\mu_{\tau-t_n},\widetilde{\mu}_{\tau-t_n} \right)  \\
& \le 2\widetilde{c}_3^{\frac{1}{2}} e^{-\frac{1}{2}\varepsilon t_n} \|\mathcal{A}(\tau-t_n)\|_{\mathcal{P}_2(\mathcal{C}_r)}  \\
& \le 2\widetilde{c}_3^{\frac{1}{2}} e^{-\frac{1}{2}\varepsilon t_n} \|\mathcal{A}(\tau-t_n)\|_{\mathcal{P}_4(\mathcal{C}_r)}  \\
& = 2\widetilde{c}_3^{\frac{1}{2}} e^{-\frac{1}{2}\varepsilon\tau} \left[ e^{2\varepsilon(\tau-t_n)} \|\mathcal{A}(\tau-t_n)\|_{\mathcal{P}_4(\mathcal{C}_r)}^4 \right]^{\frac{1}{4}}.
\end{aligned}
\ee

The  condition $\mathcal{A}\in\mathcal{D}$ gives 
$ \lim_{t\to\infty} e^{2\varepsilon(\tau-t)} \|\mathcal{A}(\tau-t)\|_{\mathcal{P}_4(\mathcal{C}_r)}^4  = 0. $ 
Letting $n\to\infty$ in \eqref{dp1} yields 
$ d_{\mathcal{P}(\mathcal{C}_r)} (\mu,\widetilde{\mu})=0. $ 
Thus  $\mu=\widetilde{\mu}.$ 
We conclude  that $\mathcal{A}(\tau)$ is a singleton at each $\tau\in\mathbb{R}$.

(ii)  Assume that $f$, $F$, $g$ and $\sigma$ are time independent, so system \eqref{eu3} is autonomous. Since the $\mathcal{D}$-pullback measure attractor is unique, its sections are independent of time. Hence there exists a  $\mu\in\mathcal{P}_4(\mathcal{C}_r)$ satisfies
\[
\mathcal{A}(\tau)=\{\mu\},  \qquad  \tau\in\mathbb{R}.
\]
Invariance of $\mathcal{A}$ gives that
\[
P^*_{0,t}\mu=\mu,  \qquad  t\ge0.
\]
Therefore, $\mu$ is an invariant measure of \eqref{eu3}.

For a given $\varpi\in\mathcal{P}_2(\mathcal{C}_r)$, Corollary \ref{cor2} with $\tau=t$ gives
\[
\mathbb{W}_2 \left(P^*_{0,t}\varpi,P^*_{0,t}\mu \right)
\le  \widetilde{c}_3^{\frac{1}{2}} e^{-\frac{1}{2}\varepsilon t} \mathbb{W}_2(\varpi,\mu),
\qquad  t\ge 0.
\]

Using $P^*_{0,t}\mu=\mu$ in this estimate yields
\[
\mathbb{W}_2 \left( P^*_{0,t}\varpi,\mu \right)
\le \widetilde{c}_3^{\frac12} e^{-\frac12\varepsilon t} \mathbb{W}_2(\varpi,\mu),
\qquad  t\ge0.
\]
This proves \eqref{w2}.

It remains to prove the uniqueness of the invariant measure. Suppose that $\mu_1,\mu_2\in\mathcal{P}_4(\mathcal{C}_r)$ are two invariant measures. Then, by Corollary \ref{cor2},
\[
\begin{aligned} \mathbb{W}_2(\mu_1,\mu_2)
& = \mathbb{W}_2 \left(P^*_{0,t}\mu_1,P^*_{0,t}\mu_2 \right)  
 \le \widetilde{c}_3^{\frac12} e^{-\frac12\varepsilon t} \mathbb{W}_2(\mu_1,\mu_2),  
\qquad t\ge0.
\end{aligned}
\]
Letting $t\to\infty$, we obtain
$
\mathbb{W}_2(\mu_1,\mu_2)=0,
$
and hence $\mu_1=\mu_2.$ This completes the proof.
\end{proof}

\section{Upper Semicontinuity of Pullback Measure Attractors}

In this section, we study the limiting behavior of pullback measure attractors for the distribution-dependent non-autonomous stochastic lattice system with infinite delay.
To this end, Compare \eqref{eu5} with \eqref{eu6} on the integer set $\mathbb{Z}$. Unless otherwise stated, for each $\epsilon\in(0,1)$ the functions $f^\epsilon=(f_i^\epsilon)_{i\in\mathbb{Z}}$, $F^\epsilon=(F_i^\epsilon)_{i\in\mathbb{Z}}$ and $\sigma^\epsilon=(\sigma_i^\epsilon)_{i\in\mathbb{Z}}$ in \eqref{eu5} satisfy \textbf{\textup{(H1)-(H3)}} uniformly in $\epsilon\in(0,1)$.
The limit functions $f$, $F$ and $\sigma$ in \eqref{eu6} satisfy the versions of \textbf{\textup{(H1)-(H3)}} without the terms involving the distributions $\mu,\mu_1$ or $\mu_2$. We also assume that \textbf{\textup{(H4)}}, \eqref{L1} and \eqref{g2} hold.

Furthermore, we assume that for every $i\in\mathbb{Z}$, $\epsilon\in(0,1)$, $t,u\in\mathbb{R}$, $\phi\in C_r$ and $\mu\in\mathcal{P}_2(\mathbb{R})$,
\be\label{f9}
\begin{aligned}
\left| f_i^\epsilon(t,u,\mu)-f_i(t,u) \right|
\le \epsilon\widetilde{\varphi}_i(t) \left(|u|+ \mathbb{W}_2^{\mathbb{R}}(\mu,\delta_0) \right),
\end{aligned}
\ee
\be\label{F5}
\begin{aligned}
\left|F_i^\epsilon(t,\phi,\mu)-F_i(t,\phi)\right|
\le \epsilon\widetilde{\phi}_i(t) \left[\left(\int_{-\infty}^{0}|\phi(\theta)|^2\nu(d\theta) \right)^{\frac{1}{2}} + \mathbb{W}_2^{\mathbb{R}}(\mu,\delta_0) \right],
\end{aligned}
\ee
and
\be\label{s5}
\begin{aligned}
\left| \sigma_i^\epsilon(t,u,\phi,\mu) - \sigma_i(t,u,\phi) \right|
\le \epsilon\widetilde{\psi}_i(t) \left[ |u| + \left( \int_{-\infty}^{0} |\phi(\theta)|^2\nu(d\theta) \right)^{\frac12} + \mathbb{W}_2^{\mathbb{R}}(\mu,\delta_0) \right],
\end{aligned}
\ee
where $\widetilde{\varphi} = (\widetilde{\varphi}_i)_{i\in\mathbb{Z}}, \widetilde{\phi} = (\widetilde{\phi}_i)_{i\in\mathbb{Z}}, \widetilde{\psi} = (\widetilde{\psi}_i)_{i\in\mathbb{Z}} \in L^\infty(\mathbb{R},\ell^2).$

Applying the operator formulation of Section 2 to \eqref{eu5} and \eqref{eu6} gives
\be\label{eu12}
\begin{aligned}
& du^\epsilon(t) +\vartheta Au^\epsilon(t)dt +\lambda u^\epsilon(t)dt  \\
= & \Big( f^\epsilon (t,u^\epsilon(t),\mathcal{L}_{u^\epsilon(t)}) + F^\epsilon (t,u_t^\epsilon,\mathcal{L}_{u^\epsilon(t)}) + g(t) \Big)dt \\ 
& + \widetilde{\sigma}^\epsilon (t,u^\epsilon(t),u_t^\epsilon, \mathcal{L}_{u^\epsilon(t)})dW(t),   \quad \forall t>\tau,
\end{aligned}
\ee
and
\be\label{eu13}
\begin{aligned}
& du(t) +\vartheta Au(t)dt +\lambda u(t)dt   \\
= & \Big( f(t,u(t)) + F(t,u_t) + g(t) \Big)dt + \widetilde{\sigma} (t,u(t),u_t)dW(t),   \quad  \forall t>\tau,
\end{aligned}
\ee
where the operator $\widetilde{\sigma}^\epsilon: \mathbb{R} \times \ell^2 \times \mathcal{C}_r \times\mathcal{L}^2 \longrightarrow L(\ell^2,\ell^2)$ is defined by
\[
\widetilde{\sigma}^\epsilon(t,u,\phi,\mu)w  
=  \left( \sigma_i^\epsilon (t,u_i,\phi_i,\mu_i)w_i \right)_{i\in\mathbb{Z}},
\]
and the operator $\widetilde{\sigma}: \mathbb{R}\times\ell^2\times\mathcal{C}_r \longrightarrow L(\ell^2,\ell^2)$ is defined by
\[
\widetilde{\sigma}(t,u,\phi)w
= \left( \sigma_i(t,u_i,\phi_i)w_i \right)_{i\in\mathbb{Z}}.
\]

The  estimate \eqref{s5} gives the following inequality for $t\in\mathbb{R}$, $u\in\ell^2$, $\phi\in\mathcal{C}_r$ and $\mu\in\mathcal{L}^2$:
\be\label{s6}
\begin{aligned}
& \left\| \widetilde{\sigma}^\epsilon(t,u,\phi,\mu) - \widetilde{\sigma}(t,u,\phi) \right\|_{L_2(\ell^2,\ell^2)}^2  
\le  3\epsilon^2 \|\widetilde{\psi}(t)\|^2 \left[ \|u\|^2 + \int_{-\infty}^{0} \|\phi(\theta)\|^2\nu(d\theta) + \rho(\mu,\widehat{\delta}_0)^2 \right],
\end{aligned}
\ee
where $\rho(\mu,\hat{\delta}_0)^2=\sum_{i\in\mathbb{Z}}  \bigl(\mathbb{W}_2^{\mathbb{R}}(\mu_i,\delta_0)\bigr)^2$.

Write $u^\epsilon(t,\tau,u_\tau)$ for the solution of \eqref{eu12} with the initial history $u^\epsilon_\tau=u_\tau$. The next lemma concerns the convergence of the solutions of \eqref{eu12} as $\epsilon\to0^+$.

\begin{lem}\label{lem6}
Assume that \eqref{f9}, \eqref{F5} and \eqref{s5} hold. Then for every $T\in\mathbb{R}^+$, $\tau\in\mathbb{R}$ and $R>0$, the solutions of \eqref{eu12} and \eqref{eu13} satisfy
\[
\lim_{\epsilon\to0^+} \sup_{\|u_\tau\|_{L^2(\Omega,\mathcal{C}_r)}\le R} \mathbb{E} \left( \left\| u_{\tau+T}^\epsilon(\cdot,\tau,u_\tau) - u_{\tau+T}(\cdot,\tau,u_\tau) \right\|_r^2 \right) = 0.
\]
\end{lem}

\begin{proof}
Set $u^\epsilon(t)=u^\epsilon(t,\tau,u_\tau), u(t)=u(t,\tau,u_\tau),$ and $w(t)=u^\epsilon(t)-u(t).$ The common initial history gives $w_\tau=0.$ By \eqref{eu12} and \eqref{eu13}, for all $t>\tau$,
\[
\begin{aligned}
& dw(t)+\vartheta Aw(t)dt+\lambda w(t)dt \\
= & \Big[ f^\epsilon \bigl(t,u^\epsilon(t),\mathcal{L}_{u^\epsilon(t)}\bigr) - f\bigl(t,u(t) \bigr) \Big]dt + \Big[ F^\epsilon \bigl(t,u_t^\epsilon,\mathcal{L}_{u^\epsilon(t)}\bigr) - F\bigl(t,u_t\bigr) \Big]dt  \\
& + \Big[ \widetilde{\sigma}^\epsilon  \bigl(t,u^\epsilon(t),u_t^\epsilon, \mathcal{L}_{u^\epsilon(t)}\bigr)  -  \widetilde{\sigma} \bigl(t,u(t),u_t\bigr)  \Big]dW(t).
\end{aligned}
\]

Applying the It\^{o} formula, taking the supremum and expectation, we get
\be\label{e30}
\begin{aligned}
& \mathbb{E} \left( \sup_{\tau\le\varrho\le\tau+T} \|w(\varrho)\|^2 \right)  \\
\le & 2 \mathbb{E} \left( \sup_{\tau\le\varrho\le\tau+T} \int_\tau^\varrho \Big( f^\epsilon(s,u^\epsilon(s),\mathcal{L}_{u^\epsilon(s)}) - f(s,u(s)), w(s) \Big)ds \right) \\
&+ 2\mathbb{E} \left(\sup_{\tau\le\varrho\le\tau+T} \int_\tau^\varrho \Big( F^\epsilon(s,u_s^\epsilon,\mathcal{L}_{u^\epsilon(s)}) - F(s,u_s), w(s) \Big)ds \right)\\
& + \mathbb{E} \left(\sup_{\tau\le\varrho\le\tau+T} \int_\tau^\varrho \Big\|\widetilde{\sigma}^\epsilon(s,u^\epsilon(s),u_s^\epsilon,\mathcal{L}_{u^\epsilon(s)}) -\widetilde{\sigma}(s,u(s),u_s) \Big\|_{L_2(\ell^2,\ell^2)}^2ds \right)  \\
& + 2\mathbb{E} \left(\sup_{\tau\le\varrho\le\tau+T} \left|\int_\tau^\varrho \Big(w(s), \big[ \widetilde{\sigma}^\epsilon(s,u^\epsilon(s),u_s^\epsilon, \mathcal{L}_{u^\epsilon(s)}) - \widetilde{\sigma}(s,u(s),u_s) \big]dW(s) \Big)  \right| \right).
\end{aligned}
\ee

We first control the history integrals. Since $w_\tau=0$, Fubini's theorem and the fact that $\nu$ is a probability measure on $(-\infty,0]$ give
\[
\begin{aligned}
\int_\tau^{\tau+T} \mathbb{E} \int_{-\infty}^0 \|w(s+\theta)\|^2\nu(d\theta)ds
\le \int_\tau^{\tau+T} \mathbb{E}\|w(s)\|^2ds.
\end{aligned}
\]
Moreover, by the same calculation as in Lemma \ref{ue2},
\[
\begin{aligned}
& \int_\tau^{\tau+T} \mathbb{E} \int_{-\infty}^0 \|u(s+\theta)\|^2\nu(d\theta)ds  
\le  \frac{\nu^{(2r)}}{2r} \mathbb{E}(\|u_\tau\|_r^2) + \int_\tau^{\tau+T} \mathbb{E}\|u(s)\|^2ds.
\end{aligned}
\]

We now estimate each term on the right-hand side of \eqref{e30} separately. For the first term, we notice that
\[
\begin{aligned}
& f^\epsilon(s,u^\epsilon(s),\mathcal{L}_{u^\epsilon(s)}) - f(s,u(s))  \\
= & f^\epsilon(s,u^\epsilon(s),\mathcal{L}_{u^\epsilon(s)}) - f^\epsilon(s,u(s),\mathcal{L}_{u(s)})  + f^\epsilon(s,u(s),\mathcal{L}_{u(s)}) - f(s,u(s)).
\end{aligned}
\]
Using the uniform version of \eqref{f7} for $f^\epsilon$, together with \eqref{r}, \eqref{f9} , we obtain
\be\label{er40}
\begin{aligned}
& 2\mathbb{E} \left(\sup_{\tau\le\varrho\le\tau+T} \int_\tau^\varrho \Big( f^\epsilon (s,u^\epsilon(s),\mathcal{L}_{u^\epsilon(s)}) -f(s,u(s)), w(s) \Big)ds \right) \\
\le & \left[ 4\|\psi_4\|_{L^\infty(\mathbb{R},\ell^1)} + 2\epsilon \|\widetilde{\varphi}\|_{L^\infty(\mathbb{R},\ell^2)} \right] \int_\tau^{\tau+T} \mathbb{E}\|w(s)\|^2ds  
+ 2\epsilon \|\widetilde{\varphi}\|_{L^\infty(\mathbb{R},\ell^2)} \int_\tau^{\tau+T}  \mathbb{E}\|u(s)\|^2ds.
\end{aligned}
\ee
For the second term on the right-hand side of \eqref{e30}, we write
\[
\begin{aligned}
& F^\epsilon(s,u_s^\epsilon,\mathcal{L}_{u^\epsilon(s)}) - F(s,u_s)  
=  F^\epsilon(s,u_s^\epsilon,\mathcal{L}_{u^\epsilon(s)}) - F^\epsilon(s,u_s,\mathcal{L}_{u(s)}) + F^\epsilon(s,u_s,\mathcal{L}_{u(s)}) - F(s,u_s).
\end{aligned}
\]
By  \eqref{F3}, together with \eqref{r}, \eqref{F5}, Young's inequality and the two delay estimates above, we get
\be\label{er41}
\begin{aligned}
& 2\mathbb{E} \left(\sup_{\tau\le\varrho\le\tau+T} \int_\tau^\varrho \Big( F^\epsilon(s,u_s^\epsilon,\mathcal{L}_{u^\epsilon(s)}) - F(s,u_s), w(s) \Big)ds \right) \\
\le & \left[ 1 + 4\|L_F\|_{L^\infty(\mathbb{R},\ell^2)}^2 + 2\epsilon \|\widetilde{\phi}\|_{L^\infty(\mathbb{R},\ell^2)} \right] \int_\tau^{\tau+T} \mathbb{E}\|w(s)\|^2ds   \\
& + 2\epsilon \|\widetilde{\phi}\|_{L^\infty(\mathbb{R},\ell^2)} \int_\tau^{\tau+T} \mathbb{E}\|u(s)\|^2ds + \frac{\epsilon\nu^{(2r)}}{2r} \|\widetilde{\phi}\|_{L^\infty(\mathbb{R},\ell^2)} \mathbb{E}(\|u_\tau\|_r^2).
\end{aligned}
\ee
For the third term on the right-hand side of \eqref{e30}, we write
\[
\begin{aligned}
& \widetilde{\sigma}^\epsilon(s,u^\epsilon(s),u_s^\epsilon, \mathcal{L}_{u^\epsilon(s)}) - \widetilde{\sigma}(s,u(s),u_s)  \\
= & \widetilde{\sigma}^\epsilon(s,u^\epsilon(s),u_s^\epsilon, \mathcal{L}_{u^\epsilon(s)}) - \widetilde{\sigma}^\epsilon(s,u(s),u_s,\mathcal{L}_{u(s)}) 
+ \widetilde{\sigma}^\epsilon (s,u(s),u_s,\mathcal{L}_{u(s)}) - \widetilde{\sigma}(s,u(s),u_s).
\end{aligned}
\]
By \eqref{s3}, \eqref{s6} and \eqref{r}, we obtain
\be\label{er42}
\begin{aligned}
& \mathbb{E} \left(\sup_{\tau\le\varrho\le\tau+T} \int_\tau^\varrho \Big\| \widetilde{\sigma}^\epsilon(s,u^\epsilon(s),u_s^\epsilon, \mathcal{L}_{u^\epsilon(s)}) - \widetilde{\sigma}(s,u(s),u_s) \Big\|_{L_2(\ell^2,\ell^2)}^2ds \right) \\
\le & 18 \|\chi\|_{L^\infty(\mathbb{R},\ell^2)}^2 \int_\tau^{\tau+T} \mathbb{E}\|w(s)\|^2ds  + 18\epsilon^2 \|\widetilde{\psi}\|_{L^\infty(\mathbb{R},\ell^2)}^2 \int_\tau^{\tau+T} \mathbb{E}\|u(s)\|^2ds  \\
& + \frac{6\epsilon^2\nu^{(2r)}}{2r} \|\widetilde{\psi}\|_{L^\infty(\mathbb{R},\ell^2)}^2 \mathbb{E}(\|u_\tau\|_r^2).
\end{aligned}
\ee
For the last term on the right-hand side of \eqref{e30}, by the BDG inequality and \eqref{er42}, we have
\be\label{er43}
\begin{aligned}
& 2\mathbb{E} \left(\sup_{\tau\le\varrho\le\tau+T} \left| \int_\tau^\varrho \Big( w(s), \big[ \widetilde{\sigma}^\epsilon(s,u^\epsilon(s),u_s^\epsilon, \mathcal{L}_{u^\epsilon(s)}) - \widetilde{\sigma}(s,u(s),u_s) \big]dW(s) \Big)  \right| \right) \\
\le & \frac12 \mathbb{E} \left( \sup_{\tau\le\varrho\le\tau+T} \|w(\varrho)\|^2 \right)  
+ 36c_1^2 \|\chi\|_{L^\infty(\mathbb{R},\ell^2)}^2 \int_\tau^{\tau+T} \mathbb{E}\|w(s)\|^2ds  \\
& + 36c_1^2\epsilon^2 \|\widetilde{\psi}\|_{L^\infty(\mathbb{R},\ell^2)}^2 \int_\tau^{\tau+T} \mathbb{E}\|u(s)\|^2ds   + \frac{12c_1^2\epsilon^2\nu^{(2r)}}{2r} \|\widetilde{\psi}\|_{L^\infty(\mathbb{R},\ell^2)}^2 \mathbb{E}(\|u_\tau\|_r^2).
\end{aligned}
\ee

Combining \eqref{e30} and \eqref{er40}-\eqref{er43}, we obtain
\[
\begin{aligned}
& \mathbb{E} \left( \sup_{\tau\le\varrho\le\tau+T} \|w(\varrho)\|^2 \right)  \\
\le & \frac{1}{2} \mathbb{E} \left( \sup_{\tau\le\varrho\le\tau+T} \|w(\varrho)\|^2 \right)  \\
& + \Big[ 4\|\psi_4\|_{L^\infty(\mathbb{R},\ell^1)} + 1 + 4\|L_F\|_{L^\infty(\mathbb{R},\ell^2)}^2 + 2\epsilon \big( \|\widetilde{\varphi}\|_{L^\infty(\mathbb{R},\ell^2)} + \|\widetilde{\phi}\|_{L^\infty(\mathbb{R},\ell^2)} \big)  \\
& \qquad + 18 \bigl(1+2c_1^2\bigr) \|\chi\|_{L^\infty(\mathbb{R},\ell^2)}^2 \Big] \int_\tau^{\tau+T} \mathbb{E}\|w(s)\|^2ds   \\
& + \Big[ 2\epsilon \big( \|\widetilde{\varphi}\|_{L^\infty(\mathbb{R},\ell^2)} + \|\widetilde{\phi}\|_{L^\infty(\mathbb{R},\ell^2)} \big)   
+ 18\epsilon^2 \bigl(1+2c_1^2\bigr) \|\widetilde{\psi}\|_{L^\infty(\mathbb{R},\ell^2)}^2 \Big] \int_\tau^{\tau+T} \mathbb{E}\|u(s)\|^2ds  \\
& + \frac{\epsilon\nu^{(2r)}}{2r} \Big[\|\widetilde{\phi}\|_{L^\infty(\mathbb{R},\ell^2)} + 6\epsilon \bigl(1+2c_1^2\bigr) \|\widetilde{\psi}\|_{L^\infty(\mathbb{R},\ell^2)}^2 \Big] \mathbb{E}(\|u_\tau\|_r^2).
\end{aligned}
\]

Since $\epsilon\in(0,1)$, there exist constants $C_2,C_3>0$, independent of $\epsilon$ and $u_\tau$, such that
\[
\begin{aligned}
& \mathbb{E} \left(\sup_{\tau\le\varrho\le\tau+T}\|w(\varrho)\|^2 \right)  
\le C_2 \int_\tau^{\tau+T} \mathbb{E}\|w(s)\|^2ds  + \epsilon C_3 \left( \mathbb{E}(\|u_\tau\|_r^2) + \int_\tau^{\tau+T} \mathbb{E}\|u(s)\|^2ds \right).
\end{aligned}
\]
For every $t\in[\tau,\tau+T]$, repeating the above estimate  on the interval $[\tau,t]$, we obtain
\[
\begin{aligned}
& \mathbb{E} \left(\sup_{\tau\le\varrho\le t}\|w(\varrho)\|^2 \right)
\le C_2 \int_\tau^t \mathbb{E}\|w(s)\|^2ds + \epsilon C_3 \left( \mathbb{E}(\|u_\tau\|_r^2) + \int_\tau^t \mathbb{E}\|u(s)\|^2ds  \right).
\end{aligned}
\]
Hence,
\[
\begin{aligned}
\mathbb{E} \left( \sup_{\tau\le\varrho\le t} \|w(\varrho)\|^2 \right)
\le C_2 \int_\tau^t \mathbb{E} \left( \sup_{\tau\le\varrho\le s} \|w(\varrho)\|^2 \right)ds + \epsilon C_3 \left( \mathbb{E}(\|u_\tau\|_r^2) +\int_\tau^{\tau+T} \mathbb{E}\|u(s)\|^2ds \right).
\end{aligned}
\]
By Gronwall's inequality, we obtain that
\[
\begin{aligned}
\mathbb{E} \left( \sup_{\tau\le\varrho\le\tau+T} \|w(\varrho)\|^2 \right) 
\le  \epsilon C_3 \left( \mathbb{E}(\|u_\tau\|_r^2) + \int_\tau^{\tau+T} \mathbb{E}\|u(s)\|^2ds \right) e^{C_2T}.
\end{aligned}
\]

If $\|u_\tau\|_{L^2(\Omega,\mathcal{C}_r)}\le R$, then
$\mathbb{E}(\|u_\tau\|_r^2)\le R^2$. By \eqref{es} applied to \eqref{eu13},
$\int_\tau^{\tau+T}\mathbb{E}(\|u(s)\|^2)ds$ is uniformly bounded over
all such initial histories. Consequently,
\[
\lim_{\epsilon\to0^+} \sup_{\|u_\tau\|_{L^2(\Omega,\mathcal{C}_r)}\le R}
\mathbb{E} \left( \sup_{\tau\le\varrho\le\tau+T} \|w(\varrho)\|^2 \right)  = 0.
\]

The identity $w_\tau=0$ gives $w(\tau+T+\theta)=0$  for $  \theta \le -T.$  Thus we have
\[
\begin{aligned}
\|w_{\tau+T}\|_r^2
& = \sup_{\theta\le0} e^{2r\theta} \|w(\tau+T+\theta)\|^2  
 = \sup_{-T\le\theta\le0} e^{2r\theta} \|w(\tau+T+\theta)\|^2  
 \le \sup_{\tau\le\varrho\le\tau+T}  \|w(\varrho)\|^2.
\end{aligned}
\]
Hence,
\[
\lim_{\epsilon\to0^+} \sup_{\|u_\tau\|_{L^2(\Omega,\mathcal{C}_r)}\le R}
\mathbb{E} \left(\left\|u_{\tau+T}^\epsilon(\cdot,\tau,u_\tau) - u_{\tau+T}(\cdot,\tau,u_\tau) \right\|_r^2 \right) =0.
\]
This completes the proof.
\end{proof}

We now write the non-autonomous dynamical system associated with \eqref{eu5} as $\Phi^\epsilon$ to highlight its dependence on $\epsilon$, and use $\Phi$ for the dynamical system associated with \eqref{eu6}. The $\mathcal{D}$-pullback measure attractors of $\Phi^\epsilon$ and $\Phi$ are denoted by $\mathcal{A}^\epsilon$ and $\mathcal{A}$ respectively.

Lemma \ref{lem6} gives the following convergence statement for $\Phi^\epsilon$.

\begin{cor}\label{cor3}
Assume that \eqref{f9}, \eqref{F5} and \eqref{s5} hold. Then, for every $t\in\mathbb{R}^+$, $\tau\in\mathbb{R}$ and $R>0$, we have
\[
\lim_{\epsilon\to0^+} \sup_{\mu(\|\cdot\|_r^2)\le R^2}
\mathbb{W}_2 \left(\Phi^\epsilon(t,\tau)\mu,\Phi(t,\tau)\mu \right) = 0,
\]
and hence
\[
\lim_{\epsilon\to0^+} \sup_{\mu(\|\cdot\|_r^2)\le R^2} d_{\mathcal{P}(\mathcal{C}_r)}
\left( \Phi^\epsilon(t,\tau)\mu,\Phi(t,\tau)\mu \right)  = 0.
\]
\end{cor}

At the end of this section, we prove the upper semi-continuity of $\mathcal{D}$-pullback measure attractors of \eqref{eu12} as $\epsilon\to0^+$.

\begin{theorem}\label{thm3}
Assume that \eqref{f9}, \eqref{F5} and \eqref{s5} hold. Then, for every $\tau\in\mathbb{R}$, the attractors satisfy
\[
\lim_{\epsilon\to0^+} d_{\mathcal{P}_4(\mathcal{C}_r)}
\left( \mathcal{A}^\epsilon(\tau), \mathcal{A}(\tau) \right) = 0,
\]
where $d_{\mathcal{P}_4(\mathcal{C}_r)}(\cdot,\cdot)$ denotes the Hausdorff semi-distance between subsets of $\mathcal{P}_4(\mathcal{C}_r)$ with respect to the metric $d_{\mathcal{P}(\mathcal{C}_r)}$.
\end{theorem}

\begin{proof}
The functions $f^\epsilon$, $F^\epsilon$ and $\sigma^\epsilon$ satisfy \textbf{\textup{(H1)-(H3)}} uniformly in $\epsilon\in(0,1)$, while  $f$, $F$ and $\sigma$ obey the corresponding distribution-independent bounds, and both systems have the same forcing $g$.  Therefore, the estimates leading to Lemma \ref{lem3} hold uniformly with respect to $\epsilon\in(0,1)$. We may take the family $ K=\{K(\tau):\tau\in\mathbb{R}\}$ of Lemma \ref{lem3} as a common closed $\mathcal{D}$-pullback  absorbing set for $\Phi$ and $\Phi^\epsilon$ for all $\epsilon\in(0,1)$. Thus, for every $\tau \in \mathbb{R}$,
\[
\mathcal{A}(\tau)\subseteq K(\tau),
\qquad
\mathcal{A}^\epsilon(\tau)\subseteq K(\tau),
\quad
\epsilon \in (0,1).
\]

Since $\mathcal{A}$ is the $\mathcal{D}$-pullback measure attractor of $\Phi$ in $\bigl( \mathcal{P}_4(\mathcal{C}_r), d_{\mathcal{P}(\mathcal{C}_r)} \bigr),$ for every $\delta>0$, there exists a $T=T(\delta,\tau,K)>0$ such that
\be\label{dp2}
d_{\mathcal{P}_4(\mathcal{C}_r)} \left(\Phi(T,\tau-T)K(\tau-T),\mathcal{A}(\tau) \right)
<  \frac{\delta}{2}.
\ee

Since $K(\tau-T)$ is bounded in $\mathcal{P}_4(\mathcal{C}_r)$, it is also bounded in $\mathcal{P}_2(\mathcal{C}_r)$. More precisely, by \eqref{K1}, for every $\mu\in K(\tau-T)$,
\[
\begin{aligned}
\mu(\|\cdot\|_r^2)
=  \int_{\mathcal{C}_r} \|\xi\|_r^2\mu(d\xi)
\le  \left( \int_{\mathcal{C}_r}\|\xi\|_r^4\mu(d\xi) \right)^{\frac12}
\le  M_4(\tau-T)^{\frac12}.
\end{aligned}
\]
Therefore, Corollary \ref{cor3} gives that
\[
\lim_{\epsilon\to0^+} \sup_{\mu\in K(\tau-T)} d_{\mathcal{P}(\mathcal{C}_r)}
\left( \Phi^\epsilon(T,\tau-T)\mu, \Phi(T,\tau-T)\mu \right)  = 0.
\]
Hence, there exists $\epsilon_1\in(0,1)$ such that, for every $\epsilon\in(0,\epsilon_1)$,
\be\label{dp3}
\sup_{\mu\in K(\tau-T)} d_{\mathcal{P}(\mathcal{C}_r)}
\left(\Phi^\epsilon(T,\tau-T)\mu, \Phi(T,\tau-T)\mu \right)
<  \frac{\delta}{2}.
\ee
Since $\mathcal{A}^\epsilon(\tau-T) \subseteq  K(\tau-T),$ it follows from \eqref{dp2} that
\be\label{dp4}
d_{\mathcal{P}_4(\mathcal{C}_r)}
\left( \Phi(T,\tau-T) \mathcal{A}^\epsilon(\tau-T), \mathcal{A}(\tau) \right)
<  \frac{\delta}{2}.
\ee
From \eqref{dp3}, we also have
\be\label{dp5}
\sup_{\mu\in\mathcal{A}^\epsilon(\tau-T)} d_{\mathcal{P}(\mathcal{C}_r)}
\left(\Phi^\epsilon(T,\tau-T)\mu,\Phi(T,\tau-T)\mu \right)
<  \frac{\delta}{2}.
\ee

By the triangle inequality, \eqref{dp4} and \eqref{dp5}, we have
\[
\begin{aligned}
& d_{\mathcal{P}_4(\mathcal{C}_r)} \left(\Phi^\epsilon(T,\tau-T)\mathcal{A}^\epsilon(\tau-T), \mathcal{A}(\tau) \right)  \\
\le & \sup_{\mu\in\mathcal{A}^\epsilon(\tau-T)} d_{\mathcal{P}(\mathcal{C}_r)}
\left(\Phi^\epsilon(T,\tau-T)\mu,\Phi(T,\tau-T)\mu \right)  
 + d_{\mathcal{P}_4(\mathcal{C}_r)} \left(\Phi(T,\tau-T)\mathcal{A}^\epsilon(\tau-T), \mathcal{A}(\tau) \right)  \\
< & \frac{\delta}{2} + \frac{\delta}{2} = \delta.
\end{aligned}
\]
This yields 
\be\label{dp6}
d_{\mathcal{P}_4(\mathcal{C}_r)} \left( \Phi^\epsilon(T,\tau-T) \mathcal{A}^\epsilon(\tau-T),  \mathcal{A}(\tau) \right) < \delta.
\ee

By the invariance of $\mathcal{A}^\epsilon$, we have $\Phi^\epsilon(T,\tau-T) \mathcal{A}^\epsilon(\tau-T) = \mathcal{A}^\epsilon(\tau).$ 
Thus, for every $\epsilon\in(0,\epsilon_1)$,
\[
d_{\mathcal{P}_4(\mathcal{C}_r)} \left( \mathcal{A}^\epsilon(\tau), \mathcal{A}(\tau) \right)
<  \delta.
\]
Since $\delta>0$ is arbitrary, we conclude that
\[
\lim_{\epsilon\to0^+} d_{\mathcal{P}_4(\mathcal{C}_r)} \left( \mathcal{A}^\epsilon(\tau), \mathcal{A}(\tau) \right)  = 0.
\]
This completes the proof.
\end{proof}

Based on Theorems \ref{thm2} and \ref{thm3}, we immediately obtain the convergence of invariant measures for \eqref{eu5} as $\epsilon\to0^+$.

\begin{cor}\label{cor4}
Under the hypotheses of Theorems \ref{thm2} and \ref{thm3}, suppose that $f^\epsilon$, $F^\epsilon$, $\sigma^\epsilon$, $f$, $F$, $\sigma$ and $g$ are all time independent. Let $\mu^\epsilon$ and $\mu$ denote the unique invariant measures of \eqref{eu5} and \eqref{eu6}, respectively. Then
\[
\lim_{\epsilon\to0^+} d_{\mathcal{P}(\mathcal{C}_r)} \left( \mu^\epsilon,\mu \right) =0.
\]
In particular, $\mu^\epsilon$ converges weakly to $\mu$
in $\mathcal{P}(\mathcal{C}_r)$ as $\epsilon\to0^+$.
\end{cor}

\smallskip
   
\section*{Acknowledgments}  
D. Li  is partially funded by NSFC Grant 12371178  and  12531017.

\end{document}